\RequirePackage{fix-cm}
\documentclass[aop]{imsart}
\usepackage{amsthm,mathtools,amssymb,enumitem,aliascnt,microtype}
\usepackage[numbers,sort&compress]{natbib}
\usepackage{tikz}
\usetikzlibrary{arrows.meta,decorations.pathreplacing,patterns,calc}
\usepackage[hidelinks]{hyperref}
\usepackage{bookmark}

\startlocaldefs
\theoremstyle{plain}
\newtheorem{theorem}{Theorem}[section]
\newaliascnt{corollary}{theorem}
\newtheorem{corollary}[corollary]{Corollary}
\aliascntresetthe{corollary}
\newaliascnt{lemma}{theorem}
\newtheorem{lemma}[lemma]{Lemma}
\aliascntresetthe{lemma}
\newaliascnt{proposition}{theorem}
\newtheorem{proposition}[proposition]{Proposition}
\aliascntresetthe{proposition}
\theoremstyle{definition}
\newaliascnt{definition}{theorem}
\newtheorem{definition}[definition]{Definition}
\aliascntresetthe{definition}
\newaliascnt{remark}{theorem}

\aliascntresetthe{remark}
\usepackage[capitalise,nameinlink,noabbrev]{cleveref}
\numberwithin{equation}{section}
\newcommand{\R}{\mathbb R}
\newcommand{\N}{\mathbb N}
\newcommand{\Z}{\mathbb Z}
\newcommand{\1}{\mathbf 1}
\newcommand{\lo}{\underline{\sigma}}
\newcommand{\up}{\overline{\sigma}}
\newcommand{\Pp}{\mathbb P}
\newcommand{\Ee}{\mathbb E}
\newcommand{\F}{\mathcal F}
\newcommand{\cC}{\mathcal C}
\newcommand{\state}{\mathsf E}
\newcommand{\adm}{\mathsf R_\alpha}
\newcommand{\Sst}{\mathrm S}
\newcommand{\Ist}{\mathrm I}
\newcommand{\Rst}{\mathrm R}
\newcommand{\lc}{\lambda_c}
\endlocaldefs

\microtypesetup{protrusion=false}
\makeatletter\def\journal@name{}\makeatother
\hypersetup{pdfauthor={Amir Sepehri and Mehdi Afshar},
  pdftitle={Pathwise well-posedness and strong Markov dynamics of Brownian SIR epidemics},
  pdfkeywords={Interacting particle systems, Brownian motion, continuum percolation, strong Markov property}}

\begin{document}
\begin{frontmatter}
\title{Pathwise well-posedness and strong Markov dynamics of Brownian SIR epidemics}
\runtitle{Pathwise well-posedness of Brownian SIR epidemics}
\begin{aug}
\author[A]{\fnms{Amir}~\snm{Sepehri}\ead[label=e1]{sepehri@alumni.stanford.edu}}
\author[B]{\fnms{Mehdi}~\snm{Afshar}\ead[label=e2]{mehdi.afshar@iau.ac.ir}}
\address[A]{\printead{e1}}
\address[B]{Department of Mathematics and Statistics, IAUZ\printead[presep={,\ }]{e2}}
\end{aug}
\begin{abstract}
In the Brownian SIR epidemic of Grimmett and Li, initially susceptible Poisson particles and an infectious particle at the origin move as independent Brownian motions. Transmission is instantaneous within a fixed distance, and each infected particle is removed at the next ring of its own Poisson clock. A single contact can produce infinitely many simultaneous infections, and at positive removal rates adding particles can prevent an infection.

For \(d\geq2\), below the percolation threshold of the Gilbert graph and at all sufficiently high densities, we prove that, at every removal rate, the paths and clocks almost surely determine a unique causal epidemic history. This history is finitely determined: the infection and removal times of any finitely many particles up to any finite horizon are reproduced exactly in every finite subpopulation containing a suitable finite determining set. The process of positions and statuses is strong Markov on an invariant Borel class of states.

At high density, the cumulative infection count can first become infinite only through a simultaneous outbreak, with finitely many prior infections. Thereafter, particles not yet infected at the outbreak time form finite components in short-window contact graphs, each interacting with only finitely many particles infected by the outbreak time. Infinitely many members of the outbreak remain infectious at every subsequent finite time.
\end{abstract}
\end{frontmatter}

\section{Introduction}\label{sec:intro}

Grimmett and Li~\cite{GrimmettLi} introduced the following model of an epidemic in a moving population. Particles are placed at the points of a Poisson process of intensity $\lambda$ in $\R^d$, and one further particle, the root, is placed at the origin. All particles move as independent Brownian motions. At time zero the root is infectious and every other particle is susceptible. Whenever an infectious particle is within distance $r$ of a susceptible one, the susceptible particle becomes infectious at that instant, and may itself transmit at once. Each particle carries a Poisson clock of rate $\alpha\ge0$, and an infected particle is removed at the first ring of its clock after its infection. Removed particles keep moving, but they neither transmit nor become infected again.

In a finite population this description defines a process without ambiguity: there are finitely many changes of status, and they can be carried out in the order in which they occur. This paper is concerned with the infinite population. Fix one realization of the initial positions, the Brownian paths and the clocks. Does it determine the epidemic? More precisely: is there exactly one assignment of infection times that obeys the transmission rule and is caused by the root; is the fate of a particle up to a finite time decided by finitely many particles; and is the resulting process of positions and statuses strong Markov? Grimmett and Li describe the epidemic through trajectories and Poisson marks and leave its construction as a strong Markov process aside~\cite[Section~2.4]{GrimmettLi}.

That the driving randomness determines an infinite system with instantaneous interactions is not a formality. For frozen percolation on the $3$-regular tree, R\'ath, Swart and Terpai~\cite[Theorem~3]{RathSwartTerpai} show that the frozen edge set is not measurable with respect to the edge activation times. In the Brownian SIR epidemic two features of the dynamics stand in the way of the usual constructions.

\subsection{Two obstructions}\label{sec:obstructions}

The contact graph at time zero, in which two particles are joined when they are within distance \(r\), is the Gilbert graph of the Poisson process with the root added. Above the percolation threshold \(\lambda_c=\lambda_c(d,r)\), the root lies in an infinite component with positive probability, and the entire component is infected at time zero.

Infinite simultaneous outbreaks can also occur at positive times. At any given time, consider the contact graph on the particles that have not been removed. Every susceptible particle in a connected component containing an infectious particle becomes infected immediately. If such a component contains infinitely many susceptible particles, infinitely many infections occur at the same instant. The usual chronological construction for finite populations does not by itself explain how to continue the epidemic beyond such an outbreak.

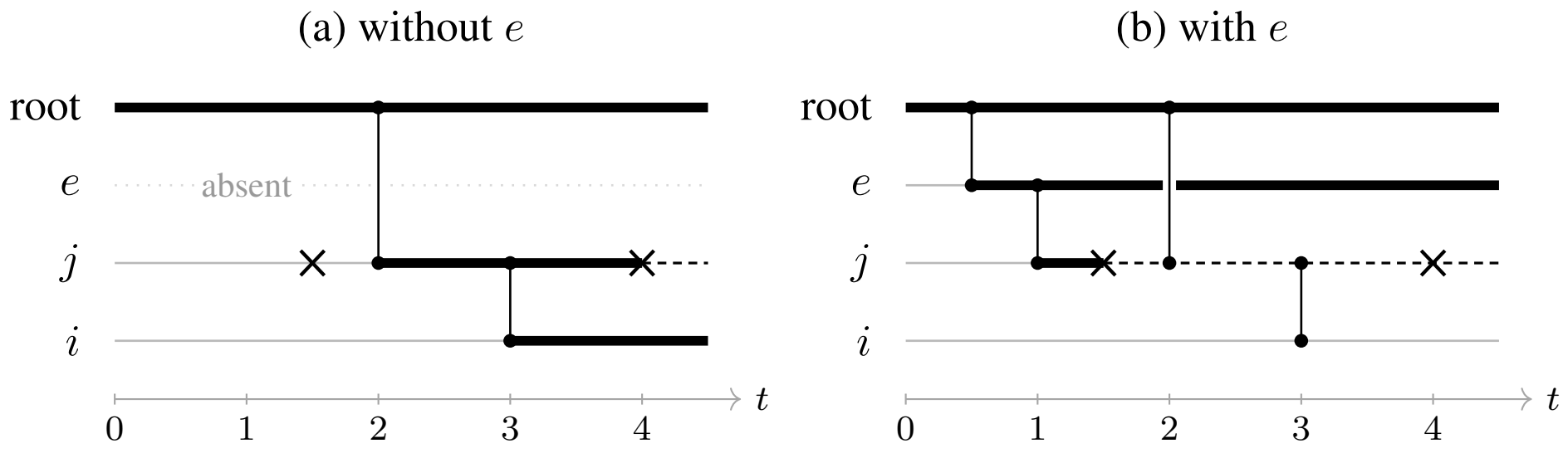
\begin{figure}[t]
\centering
\begin{tikzpicture}[x=1.05cm,y=0.62cm,
  sus/.style={gray!55,line width=0.5pt},
  inf/.style={black,line width=2.2pt},
  rem/.style={black,line width=0.6pt,dash pattern=on 2pt off 1.5pt},
  absent/.style={gray!30,line width=0.5pt,dotted},
  contact/.style={black,line width=0.5pt},
  ring/.style={black,line width=0.8pt},
  dot/.style={circle,fill=black,inner sep=1.1pt}]
\newcommand{\ringat}[2]{\draw[ring] (#1-0.09,#2-0.16)--(#1+0.09,#2+0.16) (#1-0.09,#2+0.16)--(#1+0.09,#2-0.16);}
\newcommand{\contactat}[3]{
  \draw[white,line width=3pt] (#1,#2-0.2)--(#1,#3+0.2); \draw[contact] (#1,#2)--(#1,#3); \node[dot] at (#1,#2) {}; \node[dot] at (#1,#3) {};}
\newcommand{\lanes}{%
  \foreach \y/\n in {3/{root},2/{$e$},1/{$j$},0/{$i$}} \node[anchor=east,font=\small] at (-0.15,\y) {\n};
  \draw[->,gray!70] (0,-0.75)--(4.75,-0.75);
  \foreach \t in {0,1,2,3,4} {\draw[gray!70] (\t,-0.82)--(\t,-0.68); \node[below,font=\scriptsize] at (\t,-0.8) {$\t$};}
  \node[font=\scriptsize,anchor=west] at (4.75,-0.75) {$t$};}
\begin{scope}
  \lanes
  \draw[inf] (0,3)--(4.5,3);
  \draw[absent] (0,2)--(4.5,2); \node[font=\scriptsize,gray!80,fill=white,inner sep=1pt] at (1.0,2.0) {absent};
  \draw[sus] (0,1)--(2,1); \draw[inf] (2,1)--(4,1); \draw[rem] (4,1)--(4.5,1);
  \draw[sus] (0,0)--(3,0); \draw[inf] (3,0)--(4.5,0);
  \contactat{2}{3}{1}
  \contactat{3}{1}{0}
  \ringat{1.5}{1} \ringat{4}{1}
  \node[font=\small] at (2.25,4.0) {(a) without $e$};
\end{scope}
\begin{scope}[xshift=6.3cm]
  \lanes
  \draw[inf] (0,3)--(4.5,3);
  \draw[sus] (0,2)--(0.5,2); \draw[inf] (0.5,2)--(4.5,2);
  \draw[sus] (0,1)--(1,1); \draw[inf] (1,1)--(1.5,1); \draw[rem] (1.5,1)--(4.5,1);
  \draw[sus] (0,0)--(4.5,0);
  \contactat{0.5}{3}{2}
  \contactat{1}{2}{1}
  \contactat{2}{3}{1}
  \contactat{3}{1}{0}
  \ringat{1.5}{1} \ringat{4}{1}
  \node[font=\small] at (2.25,4.0) {(b) with $e$};
\end{scope}
\end{tikzpicture}
\caption{Nonmonotonicity. The same contacts and clocks in two populations; time runs to the right. A vertical segment joins two particles (dots) at a time of contact; crosses are rings of the clock of $j$. Thin, thick and dashed lines show the susceptible, infectious and removed periods. (a)~Without $e$, the relay $j$ is infected at time $2$ and infects $i$ at time $3$. (b)~With $e$, the relay is infected at time $1$ and removed at its ring at time $3/2$, so the contact at time $3$ transmits nothing. The schedule is illustrative and asserts no probability.}
\label{fig:nonmonotone}
\end{figure}

The second feature is that removal destroys monotonicity in the population. Consider the root, a relay $j$, a target $i$ and an additional particle $e$, and suppose that their paths produce exactly the contacts shown in \cref{fig:nonmonotone}: the root meets $e$ at time $1/2$ and $j$ at time $2$, $e$ meets $j$ at time $1$, and $j$ meets $i$ at time $3$. The clock of $j$ rings at times $3/2$ and $4$, and the clocks of the root and of $e$ do not ring before time $5$. In the population $\{\text{root},j,i\}$ the relay is infected at time $2$, is infectious until time $4$, and infects $i$ at time $3$. Once $e$ is added, the relay is infected at time $1$ and removed at time $3/2$, and $i$ is never infected. The ring at time $3/2$ is harmless while $j$ is susceptible; the earlier infection makes it decisive. Thus the infection time of a particle in the epidemic restricted to a finite set of particles is not monotone in that set, and its convergence along increasing sequences of populations cannot be taken for granted. Without removal, adding particles only adds routes of transmission, and infection times can only decrease.

Each obstruction has a familiar remedy when it occurs alone. Constructions by monotone approximation rely on monotonicity in the population, which fails when $\alpha>0$. Constructions that trace an observation back to finitely many causes, such as graphical representations and clans of ancestors~\cite{PenroseSystems,SwartIPS,FerrariFernandezGarcia}, are designed for local updates at finite rates, whereas here a single contact can produce infinitely many simultaneous infections. At high density and positive removal rate the epidemic has both features.

\subsection{Results}\label{sec:results-informal}

In an infinite population, the local transmission rule must be supplemented by a condition specifying the causal origin of infections. We distinguish contact completeness, which requires transmission whenever an infectious particle encounters a susceptible particle, from exact finite ancestry, which requires every infection to be reached, at its infection time, by a finite chain of transmissions originating at the root. We call a history satisfying both conditions causal (\cref{sec:causal}). Locality is measured by \emph{determining sets}. For finitely many particles and a finite horizon $T$, a determining set is a finite set $F$ of particles such that, in the epidemic run on any finite subpopulation containing $F$, those particles have exactly the same statuses at every time in $[0,T]$ as in the infinite system.

Our main result, \cref{thm:wellposed}, concerns dimensions $d\ge2$,
where the Gilbert graph has a nontrivial percolation threshold
and the initial contact component of the root can be infinite.
It covers every removal rate $\alpha\in[0,\infty)$ in two regimes
of density: below the percolation threshold $\lc$, and at or
above a sufficiently large threshold $\lambda_*(d,r)$.
In both regimes the paths and clocks almost surely determine
a unique causal history, and every finite set of particles has
a finite determining set for every finite horizon.
The process of positions and statuses is strong Markov on
an invariant Borel class of states (\cref{thm:markov}).

The high-density threshold $\lambda_*$ arises from two geometric
properties of the moving Poisson population established in
\cref{thm:geometry}.
Consider the graph joining two particles whenever they come
within distance $r$ of each other during a given time window.
On each window of a sufficiently fine deterministic time grid,
there is an infinite connected subgraph whose edges persist
throughout the window and whose complement in the window
contact graph has only finite components.

Above the percolation threshold, the Gilbert graph at time zero
almost surely has a unique infinite component.
We show that, at sufficiently high densities, after excluding
the particles belonging to this component at time zero,
the contact graph on every sufficiently short subsequent
time window has only finite components.
Whether well-posedness holds at the critical density and
in the intermediate density regime remains open.

At sufficiently high densities, we characterize the occurrence
of the first infinite outbreak. If infinitely many particles
are infected by some finite time, there is a first such time
$\tau$, with finitely many infections strictly before $\tau$
and infinitely many at $\tau$ itself (\cref{thm:outbreak}).
Thus the cumulative infection count can first become infinite
only through simultaneous infections, rather than through
an accumulation of infection times.
At every finite time thereafter, infinitely many of the
particles infected at $\tau$ remain infectious.
Infinite outbreaks at strictly positive times occur with
positive probability (\cref{sec:main-outbreak}).

Since the root belongs to an infinite initial contact component
with positive probability, survival has positive probability
at every removal rate when $\lambda\ge\lambda_*$
(\cref{cor:survival-all-rates}).
For every positive removal rate, both below the percolation
threshold and at sufficiently high densities, we prove that
almost surely infinitely many particles are ever infected
if and only if the epidemic never dies out.
Moreover, the total number of infected particles agrees
almost surely with the infection-stopped count introduced
in~\cite{SepehriAfsharSurvival} (\cref{cor:temporal}).

The analysis after $\tau$ rests on the observation that removal, which causes the nonmonotonicity, is also permanent. Once a particle has been infected, its own clock fixes its entire infectious period, although the particle continues to move. After the first infinite outbreak, the infinite set of particles infected by time $\tau$ therefore acts on the remaining particles only through infectious periods that are fixed by their infection times and their own clocks, although the later rings are not yet observed at time $\tau$. If, on every short time window, the remaining particles form only finite clusters of possible contacts, each with finitely many neighbours in the infected set, then each cluster evolves as a finite epidemic with prescribed input, and the construction proceeds window by window. That such finite clusters exist is a property of the moving Poisson population alone, with no reference to infection (\cref{thm:geometry}): at high density, if the particles of the infinite contact component at time zero are set aside, the particles that come within distance $r$ of one another during a short window form only finite clusters, for every later window simultaneously and with the same particles set aside. \Cref{sec:strategy} explains how this is transferred to the random time $\tau$ and how the epidemic before $\tau$ is controlled.

\subsection{Related work}\label{sec:related}

The model is due to Grimmett and Li~\cite{GrimmettLi}.
Hartarsky and Lichev~\cite{HartarskyLichev} prove extinction
in dimension one and establish a linear upper bound on the
spread of infection without removal below the percolation
threshold.
For moving particles on a lattice, Kesten and
Sidoravicius~\cite[Section~2, Propositions~3--4]{KestenSidoravicius}
construct a process without removal in which only finitely
many particles are infected by each finite time.
Dauvergne and Sly~\cite{DauvergneSly} study propagation and
herd immunity for SIR in a moving population on a lattice.

A related well-posedness problem arises in D\"urre's lattice
forest-fire model~\cite{DurreUniqueness}, in which ignition
destroys an entire occupied cluster instantaneously.
Starting from the vacant configuration at sufficiently high
ignition rates, D\"urre establishes pathwise uniqueness and
eventual agreement with finite-volume processes on every
finite set of sites over every bounded time
interval~\cite[Theorem~1]{DurreUniqueness}.
His comparison argument exploits vacant boundaries to isolate
finite regions~\cite[Lemma~1]{DurreUniqueness}.
In our setting, localization is achieved instead through
particles that have already been infected, whose subsequent
infectious periods are determined by their own clocks.

Finite determination is related to the clan-of-ancestors
construction of~\cite[Section~3.2.4]{FerrariFernandezGarcia},
where local dynamics are determined by a finite set of
potential ancestors identified by backward exploration.
Our determining sets arise instead from geometric
localization and pathwise comparison.
The resulting notion of locality also differs from
stabilization in stochastic geometry
\cite[Definition~2.2]{Penrose2007Measures}:
we establish exact agreement across finite subpopulations
of the original population containing a determining set,
rather than invariance under arbitrary marked additions
outside a random radius.

The geometric inputs in both regimes come from dynamic Boolean models. Below the Gilbert threshold we use the result of van den Berg, Meester and White~\cite[Proposition~3.1]{DynamicBoolean} that a Boolean model whose radii are enlarged by the displacements over a short time interval still does not percolate. At high density we build on their construction~\cite[proof of Theorem~1.4]{DynamicBoolean}, which obtains a persistent infinite subgraph of a dynamic Boolean model by shrinking the range and thinning by displacement. Our high-density argument requires two additional properties:
finiteness of the short-window contact components after excluding
the persistent infinite subgraph, and finiteness of these
components after excluding the particles belonging to the
infinite component at time zero.

In~\cite{SepehriAfsharSurvival}, we study survival, propagation and herd
immunity for the same model. The survival theorem there is
formulated through infection-stopped explorations, without
presupposing the existence of a complete epidemic history.
Below the percolation threshold, a complete locally finite
history and finite-horizon stabilization are obtained using
a linear upper bound on the spread of infection without removal.

The present paper develops a different construction based on
short-window contact geometry. This approach establishes
well-posedness at sufficiently high densities, including
the continuation of the epidemic beyond infinite simultaneous
outbreaks, and provides a unified treatment of causal restarts
and strong Markov dynamics in both density regimes.
The proofs do not rely on the results of~\cite{SepehriAfsharSurvival}.

\subsection{Organization}\label{sec:organization}

\Cref{sec:model} defines the model and causal histories, \cref{sec:main} states the results, and \cref{sec:strategy} describes the proofs. \cref{sec:comparison} contains basic properties of the moving population and the deterministic comparison of causal histories. \cref{sec:subcritical} treats densities below the Gilbert threshold. \cref{sec:limits} studies limits of finite subpopulations, \cref{sec:geometry} proves the contact geometry, and \cref{sec:outbreak} constructs the epidemic through and after the first infinite outbreak. \cref{sec:markov} proves the strong Markov property and the survival statements. The appendices contain the facts about paths and clocks at boundary contacts used for limits of finite subpopulations, the counting estimate behind the contact geometry, and the correspondence with the formal verification: the conventions under which the labelled formulation used there gives the same results, and a guide to the verification repository.

\section{The model and causal histories}\label{sec:model}

\subsection{The environment}\label{sec:environment}

Fix $d\ge2$, $r>0$, $\lambda>0$ and $\alpha\in[0,\infty)$. Let $\Xi$ be a Poisson process of intensity $\lambda$ on $\R^d$. Its points almost surely have distinct Euclidean norms. We list them as $x_1,x_2,\ldots$ in order of increasing norm, using the lexicographic order of coordinates to break ties on the exceptional null event, and put $x_0=0$ for the root. Particles are thus indexed by $\N_0=\{0,1,2,\ldots\}$, with $0$ the root. The indexing is bookkeeping, and none of our results depends on it.

Particle $i$ follows the path $X_i(t)=x_i+B_i(t)$, $t\ge0$, where $B_0,B_1,\ldots$ are independent standard Brownian motions in $\R^d$, independent of $\Xi$. Every particle moves for all time, whatever its status. Particles $i$ and $j$ are \emph{in contact} at time $t$, written $i\sim_t j$, if $|X_i(t)-X_j(t)|\le r$. Since the paths are continuous, the set of times at which two particles are in contact is closed.

Each particle carries a clock $Q_i$, a Poisson process of rate $\alpha$ on $(0,\infty)$; the clocks are independent of one another and of the paths and initial positions, and they are empty when $\alpha=0$. We call the points of $Q_i$ the \emph{rings} of particle $i$. The first ring of $i$ strictly after time $s$ is
\[
 \rho_i(s)=\inf\{u\in Q_i:u>s\},\qquad \inf\varnothing=\infty,\qquad \rho_i(\infty)=\infty .
\]
The initial positions, paths and clocks together form the \emph{environment}. Let $(\F_t)_{t\ge0}$ be the filtration generated by the initial positions and by the paths and rings of all particles observed up to time $t$, completed and made right-continuous. It observes the whole population, not only the epidemic. Stopping times refer to this filtration.

The clocks run in ordinary time and belong to particles, not to infections. A particle infected at time $s$ is removed at its first ring after $s$; before its infection its clock has no effect. In the epidemic restricted to a fixed finite population, as in \cref{sec:finite}, a particle's infection time therefore does not depend on its own clock; when $\alpha>0$ its infectious period is then exponential with rate $\alpha$ and independent of its infection time, and when $\alpha=0$ it is infinite. This is the usual description of SIR, in which each infected individual is removed after an independent exponential time. The clock representation has the advantage that all populations and all candidate histories are driven by the same randomness and can be compared on one realization. It is also the source of nonmonotonicity, since whether a ring removes a particle depends on when the particle was infected.

\subsection{Histories}\label{sec:histories}

A \emph{history} is a family $\sigma=(\sigma_i)_{i\in\N_0}$ in $[0,\infty]^{\N_0}$ with $\sigma_0=0$. The number $\sigma_i$ is the infection time of particle $i$, and $\sigma_i=\infty$ means that $i$ is never infected. Given $\sigma$, particle $i$ is removed at time $\rho_i(\sigma_i)$, and its status at time $t$ is
\[
 \Sst\ \text{for } t<\sigma_i,\qquad \Ist\ \text{for } \sigma_i\le t<\rho_i(\sigma_i),\qquad \Rst\ \text{for } t\ge\rho_i(\sigma_i).
\]
We say that $i$ is susceptible, infectious or removed accordingly. Since $\rho_i(s)>s$, a particle with a finite infection time is infectious on a nonempty interval, and a ring at the infection time itself does not remove it.

Infection is irreversible, and the whole status trajectory of a particle is determined by its infection time and its own clock. In particular two histories that give $i$ the same infection time give it the same removal time. For $T\ge0$, the status trajectory of $i$ on $[0,T]$ determines and is determined by the two numbers $\sigma_i$ and $\rho_i(\sigma_i)$, each replaced by $\infty$ if it exceeds $T$. Agreement of status trajectories on $[0,T]$ therefore includes agreement at time $T$ itself, and agreement that no infection or removal has occurred by time $T$.

\subsection{Finite subpopulations}\label{sec:finite}

Let $D\subset\N_0$ be finite with $0\in D$. The epidemic restricted to $D$ uses the paths and clocks of the particles of $D$ only, and is defined chronologically. At time zero the root is infectious; every particle of $D$ in contact with an infectious particle at time zero is infected, and this is repeated with the newly infected particles until no susceptible particle of $D$ is in contact with an infectious one. From then on, the next event time is the earliest of two kinds of time after the current one: the removal time of an infectious particle, and the first time at which an infectious particle is in contact with a susceptible particle of $D$ before the former's removal. When such a contact exists, a first one exists, because contact sets are closed. At an event time we first remove the infectious particles whose removal time it is, and then infect, repeatedly as at time zero, every susceptible particle of $D$ in contact with an infectious particle; the newly infected particles are infectious at once. Each particle changes status at most twice, so there are finitely many event times. The procedure defines a history $\sigma(D)$, with $\sigma_i(D)=\infty$ when $i\notin D$ or $i$ is never infected in $D$.

\subsection{Causal histories}\label{sec:causal}

Let $\sigma$ be a history. It is \emph{contact-complete} if, for all $t\ge0$ and all particles $i,j$,
\[
 j \text{ is infectious at time } t \ \text{ and } \ j\sim_t i \quad\Longrightarrow\quad \sigma_i\le t .
\]
Contact-completeness says that infection spreads wherever it can. It does not say that infection has a cause: the history with $\sigma_i=0$ for every $i$ is contact-complete.

A \emph{transmission chain} to $(i,u)$ is a finite sequence of particles $0=j_0,j_1,\ldots,j_k=i$ and times $0=t_0\le t_1\le\cdots\le t_k\le u$ such that, for $1\le m\le k$, the particle $j_{m-1}$ is infectious throughout $[t_{m-1},t_m]$ and in contact with $j_m$ at time $t_m$, the particle $j_m$ is infectious at time $t_m$, and $j_k$ is infectious throughout $[t_k,u]$. For $k=0$ it is the root, infectious throughout $[0,u]$. Particles may repeat, several steps may take place at the same time, and a step may pass through a particle that was infected earlier. The final waiting segment $[t_k,u]$ allows a chain to describe the infectious ancestry of a particle at any time during its infectious period, which is needed when a chain is cut at an intermediate time. A history is \emph{exactly causal} if for every $i$ with $\sigma_i<\infty$ there is a transmission chain to $(i,\sigma_i)$. Since $i$ is not infectious before $\sigma_i$, such a chain reaches $i$ exactly at time $\sigma_i$; chains reaching $i$ at times that only approach $\sigma_i$ do not suffice. Exact causality also rules out infections that can be explained only by an infinite sequence of earlier infections. Such sequences are the main difficulty when finite subpopulations are passed to a limit (\cref{sec:limits}).

A \emph{causal history} is a history that is contact-complete and exactly causal. The epidemic restricted to a finite subpopulation $D$ is a causal history for the population $D$, with contact-completeness required among the particles of $D$.

\subsection{Contact graphs and the Gilbert threshold}\label{sec:graphs}

For a bounded closed interval $J\subset[0,\infty)$, the \emph{window contact graph} $G_J$ has the particles as vertices, with an edge between two distinct particles that are in contact at some time in $J$. An edge is \emph{persistent} on $J$ if the two particles are in contact throughout $J$. For a set $K$ of particles, $G_J\setminus K$ denotes the subgraph induced on the particles outside $K$. Almost surely only finitely many particles visit any bounded region during a bounded time interval (\cref{sec:comparison}); hence every particle has finite degree in every $G_J$, although $G_J$ may have infinite components.

The contact graph at time zero of the Poisson particles is the Gilbert graph of $\Xi$ with radius $r$. Let $\lc=\lc(d,r)$ be the infimum of the intensities for which this graph has an infinite component with positive probability. The contact graph of all particles at time zero adds the root and its incident edges; the \emph{initial contact component} of the root is its component in this graph.

\section{Main results}\label{sec:main}

Throughout this section $d\ge2$ and $r>0$. Every almost-sure statement is made for a fixed density $\lambda$ and a fixed removal rate $\alpha$; none is made simultaneously over removal rates.

\subsection{Well-posedness}\label{sec:main-wellposed}

\begin{theorem}[Well-posedness in two regimes]\label{thm:wellposed}
There is $\lambda_*=\lambda_*(d,r)\in(0,\infty)$ with the following property. Fix $0<\lambda<\lc$ or $\lambda\ge\lambda_*$, and fix $\alpha\in[0,\infty)$. Almost surely:
\begin{enumerate}[label=\textup{(\alph*)}]
\item there is exactly one causal history $\sigma$, and the particles with $\sigma_i=0$ are exactly those of the initial contact component of the root;
\item for every finite set $A\subset\N_0$ and every $T\in[0,\infty)$ there is a finite set $F\supseteq A\cup\{0\}$ of particles such that, for every finite $D\supseteq F$ and every $i\in A$, the status trajectory of $i$ on $[0,T]$ in the epidemic restricted to $D$ coincides with its status trajectory under $\sigma$;
\item for every particle $i$,
\begin{equation}\label{eq:envelopes}
 \sigma_i=\sup_{F}\ \inf_{D\supseteq F}\sigma_i(D)=\inf_{F}\ \sup_{D\supseteq F}\sigma_i(D),
\end{equation}
where $F$ and $D$ range over finite sets of particles containing $0$ and $i$. Along every sequence $(D_n)$ of finite sets containing $0$ that eventually contains each finite set, $\sigma_i(D_n)=\sigma_i$ for all large $n$ if $\sigma_i<\infty$, and $\sigma_i(D_n)\to\infty$ otherwise.
\end{enumerate}
\end{theorem}

We call a set $F$ as in part~(b) a \emph{determining set} for $A$ and $T$. One almost-sure event serves every $A$ and every $T$, and the determining set depends on the realization, on $A$ and on $T$. By \cref{sec:histories}, part~(b) says that $\sigma_i(D)$ and $\sigma_i$ are equal when either is at most $T$, that the removal times are equal when either is at most $T$, and that otherwise both exceed $T$. Part~(c) follows from part~(b); in particular $\sigma$ is a measurable function of the environment. Conversely, part~(b) holds as soon as the status trajectories agree eventually along every sequence of finite subpopulations that eventually contains each finite set: if no $F$ worked for some $A$ and $T$, one could choose $D_n\supseteq\{0,1,\ldots,n\}$ with a disagreement, and this sequence would eventually contain each finite set.

Part~(b) concerns finite sets of particles of the given population. It says nothing about particles added from outside that population, and it provides no procedure for recognizing a determining set from its own particles; we neither prove nor exclude that determining sets can be chosen as stopping sets.

We prove \cref{thm:wellposed} with the threshold $\lambda_*$ of \cref{thm:geometry} below, and $\lambda_*$ has this meaning throughout. It depends only on $d$ and $r$, not on $\alpha$, and it is sufficient rather than sharp. Since \cref{thm:geometry}(b) provides an infinite contact component for every $\lambda\ge\lambda_*$, necessarily $\lambda_*\ge\lc$, and the two regimes are disjoint.

\subsection{Contact geometry at high density}\label{sec:main-geometry}

The localization at high density uses the following property of the moving Poisson population. It involves neither infection nor clocks.

\begin{theorem}[Short-window contact geometry]\label{thm:geometry}
There is $\lambda_*=\lambda_*(d,r)\in(0,\infty)$ such that for each $\lambda\ge\lambda_*$ there are deterministic $h_0,h_1>0$, depending only on $d$, $r$ and $\lambda$, such that for the Poisson particles, without the root, almost surely:
\begin{enumerate}[label=\textup{(\alph*)}]
\item for every integer $k\ge0$ there is an infinite connected graph of edges that are persistent on $J_k=[kh_0,(k+1)h_0]$, with vertex set $S_k$, such that every component of $G_{J_k}\setminus S_k$ is finite;
\item the contact graph at time zero has a unique infinite component $\cC$, and, simultaneously for all real $s\ge0$, every component of $G_{[s,s+h_1]}\setminus\cC$ is finite.
\end{enumerate}
\end{theorem}

The set $\cC$ in part~(b) is fixed at time zero and is set aside for every later window, however far its particles have moved by then. This is the form needed after an infinite outbreak, where the particles set aside are those already infected, and they do not change from one window to the next. Adding the root changes the conclusions only by joining finitely many of the finite components, since the root has finite degree in each window contact graph.

\subsection{The first infinite outbreak}\label{sec:main-outbreak}

For the causal history $\sigma$ of \cref{thm:wellposed}, let
\[
 \tau=\inf\bigl\{t\ge0:\#\{i:\sigma_i\le t\}=\infty\bigr\},\qquad \inf\varnothing=\infty .
\]
Thus $\tau$ is the first time by which infinitely many particles have been infected. It concerns infections by a finite time, not the total number of infections. Below the Gilbert threshold $\tau=\infty$ almost surely, since only finitely many particles are infected by each finite time. By \cref{thm:wellposed}(a), the particles infected at time zero form the initial contact component of the root, so $\tau=0$ if this component is infinite. Conversely, if $\tau=0$ then infinitely many particles are infected at time zero, by \cref{thm:outbreak}(a) below at high density, and since $\tau=\infty$ below the Gilbert threshold. Hence $\tau=0$ exactly when the initial contact component of the root is infinite.

\begin{theorem}[The first infinite outbreak]\label{thm:outbreak}
Fix $\lambda\ge\lambda_*$ and $\alpha\in[0,\infty)$, and let $h_1$ be as in \cref{thm:geometry}.
\begin{enumerate}[label=\textup{(\alph*)}]
\item Almost surely, if $\tau<\infty$ then
\[
 \#\{i:\sigma_i<\tau\}<\infty\qquad\text{and}\qquad \#\{i:\sigma_i=\tau\}=\infty .
\]
\item Almost surely on $\{\tau<\infty\}$, with $K=\{i:\sigma_i\le\tau\}$, for every real $s\ge\tau$ every component of $G_{[s,s+h_1]}\setminus K$ is finite and is joined by edges to only finitely many particles of $K$.
\item Almost surely on $\{\tau<\infty\}$,
\[
 \#\{i:\sigma_i=\tau,\ \rho_i(\tau)>t\}=\infty\qquad\text{for every } t\in[\tau,\infty).
\]
\end{enumerate}
\end{theorem}

Parts~(a) and~(b) are properties of the construction on the probability-one event of \cref{thm:wellposed}. Part~(c) is a separate almost-sure statement, which follows from the construction and the independence of the future clocks of the particles infected at the stopping time $\tau$ (\cref{thm:markov}(d)); when $\alpha=0$ every particle infected at $\tau$ remains infectious forever. Part~(a) says that the number of infections cannot become infinite by accumulating along a sequence of times increasing to a finite limit. The theorem does not assert that $\tau<\infty$ whenever infinitely many particles are eventually infected, and it does not exclude later instants at which infinitely many further particles are infected simultaneously. By part~(b), the particles infected at such an instant after $\tau$ would lie in infinitely many distinct finite components of the window contact graph outside $K$; no infinite set of susceptible particles joined by contacts can be involved.

Part~(b) describes the dynamics after the outbreak. The particles of $K$ continue to move and change status, but their infectious periods are fixed by their infection times and their clocks. On every window of length $h_1$ after $\tau$, the remaining particles split into finite groups, and the only outside influence on a group comes from the infectious periods of finitely many particles of $K$.

\begin{corollary}[Survival at every removal rate]\label{cor:survival-all-rates}
Fix $\lambda\ge\lambda_*$ and $\alpha\in[0,\infty)$. With positive probability $\tau=0$, and almost surely on $\{\tau=0\}$ infinitely many particles are infectious at every time $t\ge0$.
\end{corollary}

Indeed, by \cref{thm:geometry}(b) the time-zero contact graph of the Poisson particles has an infinite component almost surely. Countably many translates of the ball of radius $r$ cover $\R^d$, so by stationarity a particle of this component lies within distance $r$ of the origin with positive probability. On that event the initial contact component of the root is infinite, so $\tau=0$, and \cref{thm:outbreak}(c) applies. Thus \cref{cor:survival-all-rates} is a direct consequence of percolation at time zero and of the persistence of the infinite cohort; the substance of \cref{thm:outbreak} lies in parts~(a) and~(b).

Infinite outbreaks also occur after time zero. Let $\lambda\ge\lambda_*$ and $\alpha\in[0,\infty)$, let $h_0$ be as in \cref{thm:geometry}(a), and put $t_0=h_0/2$. Then $\Pp(0<\tau\le t_0)>0$. Indeed, with positive probability no Poisson particle lies within distance $r$ of the origin at time zero. By \cref{thm:geometry}(a), almost surely the graph of edges between Poisson particles that are persistent on $[0,h_0]$ has an infinite component; let $j$ be the particle of smallest index lying in such a component, a measurable function of the Poisson particles. The path and the clock of the root are independent of the Poisson particles, so conditionally on the latter the root is within distance $r$ of $X_j(t_0)$ at time $t_0$ with positive probability, and its clock has no ring in $(0,t_0]$ with probability $e^{-\alpha t_0}$. These three events therefore occur together with positive probability. On their intersection with the events of \cref{thm:wellposed,thm:outbreak}, the initial contact component of the root is $\{0\}$, so $\tau>0$. Suppose that $\tau>t_0$, so that only finitely many particles are infected by time $t_0$. The root is infectious throughout $[0,t_0]$ and in contact with $j$ at time $t_0$, so $\sigma_j\le t_0$ by contact-completeness. Among the particles of the infinite persistent component containing $j$, the infection times at most $t_0$ therefore form a finite nonempty set; let $u\le t_0<h_0$ be the smallest, attained at a particle $i$. A neighbour of $i$ in this component is in contact with $i$ at time $u$, while $i$ is infectious, so its infection time is at most $u$, hence equal to $u$, and it is infectious at $u$. By induction along finite paths, every particle of the infinite component is infected at time $u\le t_0$, which contradicts $\tau>t_0$.

\subsection{Strong Markov dynamics}\label{sec:main-markov}

A \emph{labelled state} is a family $x=((y_i,e_i))_{i\in\N_0}$ in $\state=(\R^d\times\{\Sst,\Ist,\Rst\})^{\N_0}$, which carries the product topology. The epidemic defines the state process $(Z_t)_{t\ge0}$, whose $i$th coordinate is the position and status of particle $i$ at time $t$. A state is \emph{closed} if no infectious particle is within distance $r$ of a susceptible one.

To restart from a closed state $x$, let each particle move as $y_i$ plus a continuous increment path started at zero, and attach to each particle a set of rings in $(0,\infty)$ with finitely many rings in every interval $(0,T]$. A \emph{restart} assigns relative infection times $p_i\in[0,\infty]$, with $p_i=0$ for initially infectious particles and $p_i=\infty$ for initially removed ones. Initially infectious particles remain infectious until their first ring; a susceptible particle infected at time $p_i$ is removed at its first ring after $p_i$; initially removed particles neither transmit nor become infected. The restart is \emph{causal} if contact-completeness holds for all particles that are not initially removed, and every finite $p_i$ of an initially susceptible particle is reached exactly by a transmission chain that starts at time zero from an initially infectious particle. For $s\ge0$, the continuation of the epidemic after time $s$ is a restart from $Z_s$, driven by the Brownian increments after $s$ and the rings strictly after $s$, with relative infection times $\sigma_i-s$ for the particles susceptible at time $s$.

The state class of the next theorem is defined in \cref{sec:markov} by explicit sufficient conditions. A closed state $x$ belongs to $\adm$ when, for almost every realization of independent future increments and rate-$\alpha$ clocks, every particle has finitely many possible contacts on bounded time intervals and there is a causal restart from $x$ with one of three structural properties, each of which makes it unique and finitely determined. The kernel $P_t(x,\cdot)$ is the law at time $t$ of this restart. The class is not claimed to contain every state from which well-posed dynamics might be possible.

\begin{theorem}[Strong Markov dynamics]\label{thm:markov}
Fix $0<\lambda<\lc$ or $\lambda\ge\lambda_*$, and fix $\alpha\in[0,\infty)$. Let $(Z_t)$ be the state process of the causal history of \cref{thm:wellposed}.
\begin{enumerate}[label=\textup{(\alph*)}]
\item $(Z_t)$ is adapted to $(\F_t)$ and has right-continuous paths with left limits in $\state$.
\item Almost surely, simultaneously for every real $s\ge0$, the state $Z_s$ is closed and $(Z_{s+t})_{t\ge0}$ is the unique causal restart from $Z_s$ driven by the Brownian increments after $s$ and the rings strictly after $s$.
\item There are a Borel set $\adm\subset\state$ of closed states and Markov kernels $(P_t)_{t\ge0}$ on $\adm$, with $P_0(x,\cdot)=\delta_x$, $P_t(x,\adm)=1$ and $P_{s+t}=P_sP_t$, such that for every almost surely finite stopping time $S$ we have $Z_S\in\adm$ almost surely and
\[
 \Ee\bigl[f(Z_{S+t})\mid\F_S\bigr]=P_tf(Z_S)\quad\text{a.s., for bounded Borel } f \text{ and } t\ge0 .
\]
The same stopped identity holds for the restart from every fixed state of $\adm$, with respect to the completed right-continuous filtration generated by its driving Brownian motions and clocks.
\item Conditionally on $\F_S$, the times from $S$ to the next rings of the particles infectious at time $S$ are independent and exponential with rate $\alpha$, and infinite when $\alpha=0$; a ring at time $S$ itself belongs to the past. This holds also when infinitely many particles are infectious at time $S$.
\end{enumerate}
\end{theorem}

The theorem contains assertions of different kinds. Part~(b) is pathwise and holds simultaneously at every real time: on one event of probability one, the epidemic after any time $s$ is the unique causal restart from its state at $s$. That $Z_s$ is closed follows from contact-completeness. Part~(c) adds a Borel class $\adm$ of closed states that the process does not leave, and the kernel identity at each given almost surely finite stopping time, with an exceptional null set that may depend on the stopping time. Part~(d) concerns only the clocks. The state records positions and statuses but no clock information; since the clocks are memoryless, it is a sufficient description of the epidemic for its future. This matters most after an infinite outbreak. \Cref{thm:wellposed} constructs the epidemic from the root alone, whereas at the time $\tau$ the state has infinitely many infectious particles, and part~(b) shows that the epidemic is again determined by that state and the future increments and clocks. The survival statements need less than the full theorem: \cref{thm:outbreak}(c) and \cref{cor:temporal} use the construction, the adaptedness in part~(a) and the independence of the future clocks in part~(d), but not the kernels or the class $\adm$. We do not identify $\adm$ beyond the sufficient conditions of \cref{sec:markov}.

\subsection{Temporal survival}\label{sec:main-survival}

\begin{corollary}[Infection count and survival]\label{cor:temporal}
Fix $0<\lambda<\lc$ or $\lambda\ge\lambda_*$, and fix $\alpha\in(0,\infty)$. Let $N=\#\{i:\sigma_i<\infty\}$, and let $I_t=\{i:\sigma_i\le t<\rho_i(\sigma_i)\}$ be the set of particles infectious at time $t$. Almost surely,
\[
 N=\infty\quad\Longleftrightarrow\quad I_t\neq\varnothing\ \text{ for every } t\ge0 .
\]
Moreover $N=N_\alpha$ almost surely, including when $N$ is finite, where $N_\alpha$ is the infection-stopped count of \cref{def:stopped}.
\end{corollary}

The count $N_\alpha$, introduced in~\cite[Section~2.3]{SepehriAfsharSurvival}, describes survival without an infinite-volume process: for each $m\ge1$ the epidemic in the whole population is followed chronologically, with simultaneous infections added in a fixed order, until $m$ distinct particles have been infected, and $N_\alpha$ is the number of distinct particles reached by these explorations.

The equivalence is not automatic. A priori, infinitely many particles could be infected by a finite time and all of them removed shortly afterwards; at high density \cref{thm:outbreak}(c) excludes this.

\section{Strategy of the proofs}\label{sec:strategy}

\subsection{Comparison at the first disagreement}\label{sec:strategy-comparison}

Monotonicity is replaced by a direct comparison of two histories on the same environment, in two settings in which the comparison involves only finitely many particles (\cref{sec:comparison}). In the first, a finite set $F$ of particles, containing the root, carries infection times up to a time $a$, each reached by a chain within $F$, and before time $a$ these infection times obey the transmission rule against the whole population: at no time $t<a$ is a particle that is infectious at $t$ in contact with a particle, inside or outside $F$, that is susceptible at $t$. The set need not be contact-complete at time $a$ itself, which leaves room for an infinite outbreak at $a$. In the second setting, a finite set $Q$ is given together with a finite set $P$ containing every particle that can touch $Q$ during a window $[a,f]$, and the infectious periods of the particles of $P$ during the window are prescribed.

In either setting, suppose that two histories disagree about an infection among the finitely many particles concerned, and let $t$ be the earliest time at which they do. In the history with the earlier infection, follow its transmission chain. Before time $t$ the two histories agree on the relevant particles, so the particles along the chain have the same infection times and, by \cref{sec:histories}, the same removal times. At time $t$ the other history is contact-complete, so it must also infect along the chain, which contradicts the choice of $t$. Simultaneous steps at time $t$ are followed one at a time along the finite chain, and a particle is never used to transmit at the instant of its own removal. The conclusions are that every causal history on a population containing $F$ agrees with the given infection times on $F$ and has no other infections before $a$, and that two histories agreeing on $Q$ at time $a$ agree on $Q$ throughout $[a,f]$. The finiteness built into the hypotheses is what makes a first disagreement exist; we use no comparison principle for arbitrary infinite histories. These two comparisons are the common mechanism of the construction in both regimes of density; the regimes differ in how the finite sets to which they apply are found.

\subsection{Below the Gilbert threshold}\label{sec:strategy-subcritical}

Below $\lc$ the possible contacts are themselves local. Enlarge the ball of radius $r/2$ about each particle by its largest displacement during a time window of length $h$. A contact during the window forces the enlarged balls to intersect, and the enlarged balls form a Boolean model. By a result of van den Berg, Meester and White~\cite[Proposition~3.1]{DynamicBoolean}, for $\lambda<\lc$ and small $h$ this Boolean model does not percolate, so on a deterministic grid of windows of length $h$ the window contact graphs have only finite components. Ignoring removal turns every transmission chain into a chain of the epidemic without removal (SI) on the same paths. Starting from the root and adding, window by window, the finite components that meet the particles collected so far, we obtain a finite roster $R(a)$ for each horizon $a$, containing every particle reachable by an SI chain by time $a$, and hence every particle that any causal history, or any finite subpopulation, can infect by time $a$. Run the epidemic restricted to the roster. A particle outside the roster touched before time $a$ by one of its infectious particles would be reachable by an SI chain, so the infections of this finite epidemic before time $a$ satisfy the hypotheses of the first comparison. This fixes the infections before time $a$ of every causal history and of every finite subpopulation containing the roster. Comparing two horizons inside one finite subpopulation that contains both rosters makes these constructions consistent, and yields existence, uniqueness and determining sets (\cref{sec:subcritical}). The rosters give no rate of spread; a linear bound for the epidemic without removal, which follows from an estimate of Hartarsky and Lichev, is recorded separately.

\subsection{Limits of finite subpopulations}\label{sec:strategy-limits}

Above the Gilbert threshold the window contact graphs have infinite components, and there is no finite roster of this kind. At high density, finite components are recovered only relative to a suitable infinite set of particles: the infinite contact component at time zero, a persistent backbone, or the particles infected by the time of an infinite outbreak. Before such a set is available, we approximate by the finite subpopulations $\{0,1,\ldots,n\}$. Their infection times need not converge, so we work with their lower and upper limits, and put
\[
 \tau'=\inf\bigl\{t\ge0:\ \text{infinitely many lower limits are at most } t\bigr\}.
\]
A lower limit can lose its cause in two ways: the limiting contact may be lost, because it occurs exactly at a ring of the transmitting particle or at a time when two particles are exactly at distance $r$, or the approximating chains may use particles that escape to infinity. Almost surely the first failure does not occur, by properties of Brownian paths and independent clocks (\cref{sec:limits}).

The second failure is turned into a structure. An infection without a finite cause produces a backward ray: an infinite sequence of distinct uncaused particles with nonincreasing lower limits, each in contact with its predecessor at the predecessor's infection time. Before $\tau'$ every sublevel of the lower limits is finite and cannot contain such a ray. Every lower limit below $\tau'$ is therefore reached by a finite chain and equals the upper limit, and the first comparison settles the history strictly before $\tau'$, and completely when $\tau'=\infty$ (\cref{sec:limits} and \cref{app:limits}). The construction identifies $\tau'$ with the time $\tau$ of \cref{thm:outbreak}.

\subsection{Through the first infinite outbreak}\label{sec:strategy-outbreak}

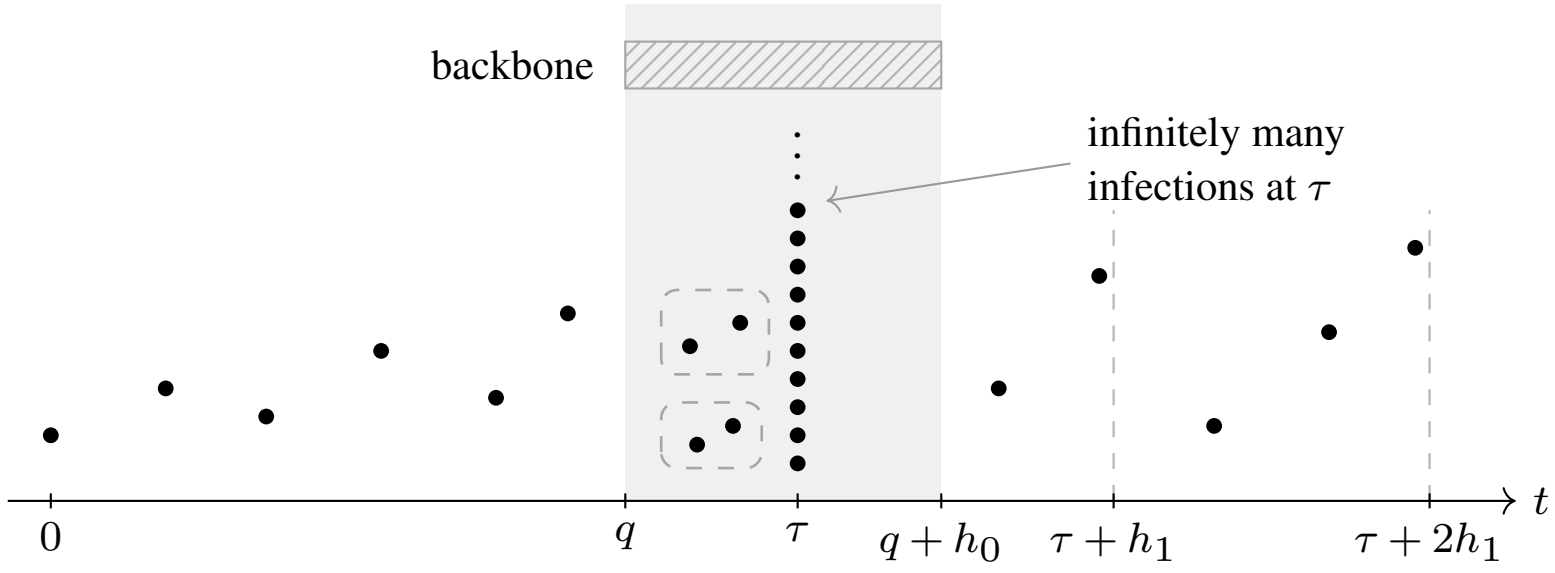
\begin{figure}[t]
\centering
\begin{tikzpicture}[x=0.95cm,y=0.62cm,
  inf/.style={circle,fill=black,inner sep=1.05pt},
  pocket/.style={draw,gray!70,dashed,rounded corners=3pt,line width=0.5pt}]
\fill[gray!12] (4.0,-0.2) rectangle (6.2,5.1);
\fill[pattern=north east lines,pattern color=gray!60] (4.0,4.2) rectangle (6.2,4.7);
\draw[gray!70] (4.0,4.2) rectangle (6.2,4.7);
\node[font=\scriptsize,anchor=east,align=right] at (3.9,4.45) {backbone};
\foreach \x/\y in {0/0.5,0.8/1.0,1.5/0.7,2.3/1.4,3.1/0.9,3.6/1.8} \node[inf] at (\x,\y) {};
\draw[pocket] (4.25,1.15) rectangle (5.0,2.05);
\node[inf] at (4.45,1.45) {}; \node[inf] at (4.8,1.7) {};
\draw[pocket] (4.25,0.15) rectangle (4.95,0.85);
\node[inf] at (4.5,0.4) {}; \node[inf] at (4.75,0.6) {};
\foreach \y in {0.2,0.5,...,3.2} \node[inf] at (5.2,\y) {};
\node at (5.2,3.65) {$\vdots$};
\draw[->,gray!80,line width=0.4pt] (7.1,3.4) -- (5.4,3.0);
\node[font=\scriptsize,anchor=west,align=left] at (7.1,3.45) {infinitely many\\ infections at $\tau$};
\foreach \x/\y in {6.6/1.0,7.3/2.2,8.1/0.6,8.9/1.6,9.5/2.5} \node[inf] at (\x,\y) {};
\foreach \x in {7.4,9.6} \draw[gray!60,dashed,line width=0.4pt] (\x,-0.2)--(\x,2.9);
\draw[->] (-0.3,-0.2)--(10.2,-0.2) node[right,font=\scriptsize] {$t$};
\foreach \x/\l in {0/0,4.0/q,5.2/\tau,6.2/q+h_0,7.4/\tau+h_1,9.6/\tau+2h_1}
  {\draw (\x,-0.28)--(\x,-0.12); \node[below,font=\scriptsize] at (\x,-0.25) {$\l$};}
\end{tikzpicture}
\caption{Chronology of the first infinite outbreak (schematic). Each dot is an infection, placed at its time; the vertical direction has no meaning. Finitely many particles are infected up to the time $q$. On the window $[q,q+h_0]$ containing $\tau$, the persistent backbone, with the finitely many particles infected by $q$ removed, receives no infection before $\tau$, and the infections in $(q,\tau)$ lie in finitely many finite components of the window contact graph off the backbone (dashed). At $\tau$ infinitely many particles are infected at once. Afterwards the epidemic is continued on successive windows of length $h_1$.}
\label{fig:outbreak}
\end{figure}

Suppose that $\tau'$ is finite and positive, and let $[q,q+h_0]$ be the window of \cref{thm:geometry}(a) with $q<\tau'\le q+h_0$. On this window there is an infinite backbone of particles joined by contacts that persist throughout the window. Delete from it the finitely many particles infected by time $q$. A finite-erasure lemma (\cref{sec:geometry}) shows that this leaves finitely many pieces, and that every component of the window contact graph off the remaining infinite pieces is still finite. No particle of these infinite pieces can be infected before $\tau'$: the earliest such infection would spread along persistent edges through an entire infinite piece at that instant, and infinitely many particles would be infected before $\tau'$. The backbone thus acts as a fuse that cannot be lit before $\tau'$. An infection in $(q,\tau')$ is reached by a chain which, after time $q$, stays in one of the finite components off the infinite pieces that contain a particle infected by $q$. There are finitely many such components, so only finitely many particles are infected before $\tau'$ (\cref{fig:outbreak}).

With a finite past, the infimum $\tau'$ is attained. Close the set of particles infectious at $\tau'$ under chains of contacts at time $\tau'$ through particles not yet infected; when $\tau'=0$ the closure starts from the root. The resulting set is infinite; otherwise, by continuity, no particle would be infected during a short interval after $\tau'$, and infinitely many lower limits could not lie just above $\tau'$. Each particle of this set is reached by its own finite chain, so a finite subpopulation containing the past and that chain already fixes its infection at exactly $\tau'$. The outbreak is infinite, but each of its members is determined by finitely many particles (\cref{sec:outbreak}).

To localize after $\tau'$ we need \cref{thm:geometry}(b) at the time $\tau'$. That theorem holds at each deterministic time, and its conclusion cannot simply be restarted at a time selected by the epidemic: the strong Markov property at $\tau'$ renews the future increments and clocks, but it says nothing about the configuration at $\tau'$ to which the geometry refers. Instead we use that $\tau'$ is computed by the finite chronological rule from finitely many whole particles, namely the past, the root and one chain into the outbreak. For a fixed rule of this kind, the multivariate Mecke formula~\cite[Theorem~4.4]{LastPenrose} expresses the expected number of selecting tuples for which the remaining particles violate the geometric property as an integral over inserted tuples. For a fixed inserted tuple the selected time is deterministic, and the remaining particles form a Poisson population, so the integrand vanishes. Summing over countably many rules shows that, almost surely, no actual selecting tuple violates the property. This transfers a property of probability one; it asserts nothing about the conditional law of the population given the tuple that is actually selected.

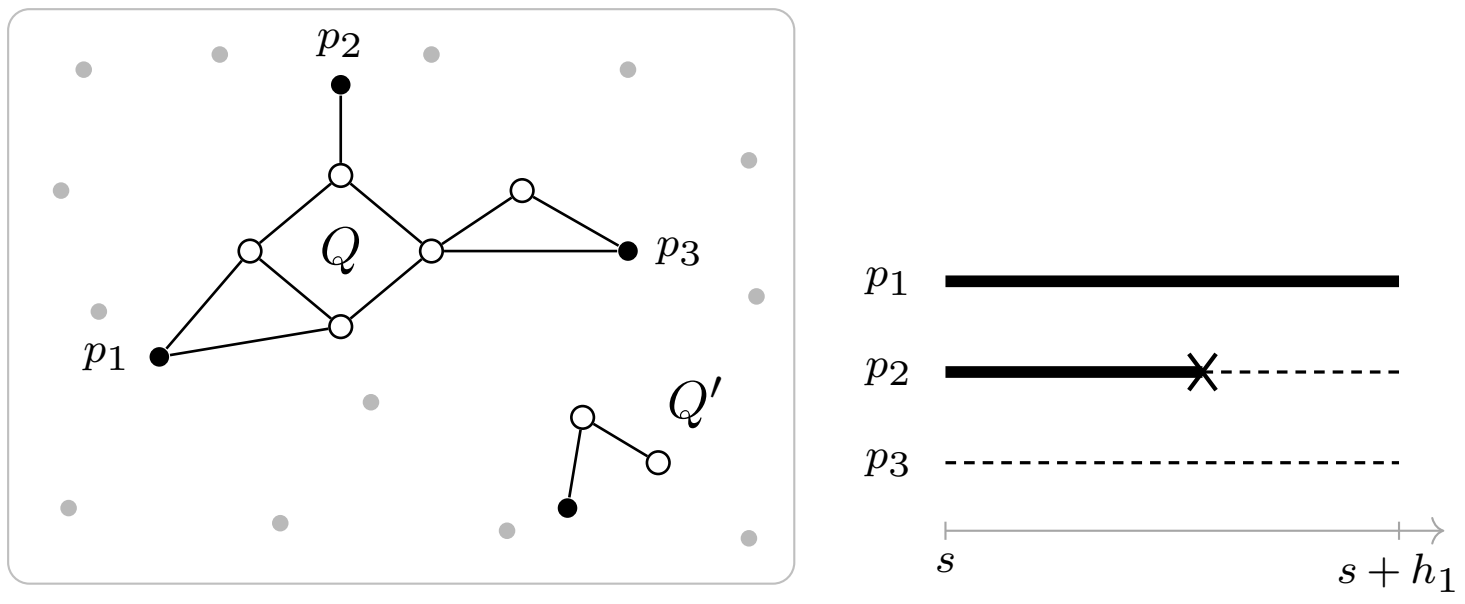
\begin{figure}[t]
\centering
\begin{tikzpicture}[
  k/.style={circle,fill=black,inner sep=1.3pt},
  kfaint/.style={circle,fill=gray!55,inner sep=1.1pt},
  q/.style={circle,draw=black,fill=white,inner sep=1.5pt,line width=0.5pt},
  e/.style={line width=0.5pt}]
\begin{scope}
  \draw[gray!50,rounded corners=4pt] (-0.2,-0.2) rectangle (5.0,3.6);
  \foreach \x/\y in {0.2/0.3,0.4/1.6,0.3/3.2,1.2/3.3,2.6/3.3,3.9/3.2,4.7/2.6,4.75/1.7,4.7/0.1,3.1/0.15,1.6/0.2,0.15/2.4,2.2/1.0}
    \node[kfaint] at (\x,\y) {};
  \node[q] (a) at (1.4,2.0) {}; \node[q] (b) at (2.0,2.5) {}; \node[q] (c) at (2.6,2.0) {};
  \node[q] (d) at (2.0,1.5) {}; \node[q] (f) at (3.2,2.4) {};
  \draw[e] (a)--(b) (b)--(c) (c)--(d) (d)--(a) (c)--(f);
  \node[k,label={[font=\scriptsize]left:$p_1$}] (p1) at (0.8,1.3) {};
  \node[k,label={[font=\scriptsize]above:$p_2$}] (p2) at (2.0,3.1) {};
  \node[k,label={[font=\scriptsize]right:$p_3$}] (p3) at (3.9,2.0) {};
  \draw[e] (p1)--(a) (p1)--(d) (p2)--(b) (p3)--(f) (p3)--(c);
  \node[font=\small] at (2.0,2.0) {$Q$};
  \node[q] (g) at (3.6,0.9) {}; \node[q] (h) at (4.1,0.6) {};
  \node[k] (p4) at (3.5,0.3) {};
  \draw[e] (g)--(h) (g)--(p4);
  \node[font=\small] at (4.35,1.0) {$Q'$};
\end{scope}
\begin{scope}[xshift=6.0cm,y=0.75cm]
  \foreach \y/\n in {2.4/$p_1$,1.6/$p_2$,0.8/$p_3$} \node[anchor=east,font=\scriptsize] at (-0.1,\y) {\n};
  \draw[black,line width=2.2pt] (0,2.4)--(3,2.4);
  \draw[black,line width=2.2pt] (0,1.6)--(1.7,1.6);
  \draw[black,line width=0.6pt,dash pattern=on 2pt off 1.5pt] (1.7,1.6)--(3,1.6);
  \draw[black,line width=0.8pt] (1.61,1.44)--(1.79,1.76) (1.61,1.76)--(1.79,1.44);
  \draw[black,line width=0.6pt,dash pattern=on 2pt off 1.5pt] (0,0.8)--(3,0.8);
  \draw[->,gray!70] (0,0.2)--(3.3,0.2);
  \draw[gray!70] (0,0.12)--(0,0.28) (3,0.12)--(3,0.28);
  \node[below,font=\scriptsize] at (0,0.15) {$s$};
  \node[below,font=\scriptsize] at (3,0.15) {$s+h_1$};
\end{scope}
\end{tikzpicture}
\caption{Localization after the outbreak (schematic). Left: on a window $[s,s+h_1]$ with $s\ge\tau$, a finite component $Q$ of the window contact graph outside $K$ (open circles) and its neighbours $p_1,p_2,p_3$ in $K$ (filled); a second component $Q'$ with its own neighbours. Edges join particles that come within distance $r$ during the window. Right: the infectious periods of $p_1,p_2,p_3$ during the window, fixed by their infection times and clocks; $p_2$ is removed at a ring during the window and $p_3$ was removed earlier. The evolution of $Q$ on the window is a finite epidemic driven by this input.}
\label{fig:localization}
\end{figure}

Applied with the selecting tuple erased, \cref{thm:geometry}(b) yields a unique infinite contact component $\cC_*$ of the remaining particles at time $\tau'$, outside which the window contact graphs after $\tau'$ have only finite components. Both $\cC_*$ and the erased particles lie in the set $K$ of particles infected by $\tau'$. Hence the window contact graphs outside $K$ are subgraphs of those outside $\cC_*$ and the erased particles, and their components are finite; no separate restoration of the erased particles is needed. This gives \cref{thm:outbreak}(b). The particles of $K$ continue to move, but their infectious periods are fixed by their infection times and clocks. On a window $[s,s+h_1]$ with $s\ge\tau'$, each finite component $Q$ outside $K$, together with its finitely many neighbours $P$ in $K$, is a finite problem with prescribed input, and the second comparison applies (\cref{fig:localization}). Finitely many windows reach any horizon, and the union of the finitely many determining sets involved is finite. Applied to an arbitrary causal history, the same comparisons, up to $\tau'$, at $\tau'$ and then window by window, give uniqueness (\cref{sec:outbreak}).

\subsection{The contact geometry}\label{sec:strategy-geometry}

\Cref{thm:geometry} is proved by a counting argument on a fine grid (\cref{sec:geometry} and \cref{app:bundles}). Cubes that contain a suitable particle percolate at high density, and their infinite cluster lies in $\cC$, respectively in the persistent backbone. A particle outside $\cC$, or a particle outside the backbone whose displacement during the window is small, is enclosed by a finite set of vacant cubes and grouped into a finite bundle with the other particles so enclosed; particles with large displacement are grouped instead by the cube in which they start. An infinite component off $\cC$ or off the backbone would contain arbitrarily long chains of distinct bundles in contact. The multivariate Mecke formula computes exactly a factorial count of such chains, witnessed by distinct inserted particles that respect the vacancy constraints. Relaxing those constraints afterwards gives an upper bound for chains of actual bundles, which decays geometrically in the length of the chain at high density.

\subsection{Dynamics and survival}\label{sec:strategy-markov}

For a restart from a closed state, three structural alternatives make the comparisons of \cref{sec:strategy-comparison} available: finitely many initially infected or removed particles and finitely many infections by each finite time; finite components of the window contact graph outside the initially infected or removed particles on all windows of some fixed length; or finitely many initially infected or removed particles followed by an attained first infinite outbreak, with finite components afterwards. When a restart satisfying one of them is cut at any real time, the continuation again satisfies at least one of them. This holds pathwise, so the restart property at all real times requires no intersection of uncountably many null events. Separately, the Brownian increments and rings after a stopping time are independent of the past and have their original joint law, for the whole countable population. A Borel test on pairs of states and future driving data defines $\adm$ and $P_t$, and conditioning the pathwise restart identity on the past gives \cref{thm:markov} (\cref{sec:markov} and \cref{app:labelling}). The survival statements are then consequences of the strong Markov property and the independent clocks (\cref{sec:markov}).

\section{The moving population and the comparison of histories}\label{sec:comparison}

This section collects two properties of the moving Poisson population and the deterministic comparison arguments on which every construction in the paper rests.

\subsection{Stationarity and local finiteness}\label{sec:population}

For stationarity it is convenient to let the Poisson particles move for all real times. Extend each path $X_i$, $i\ge1$, to negative times by an independent Brownian motion run backwards from $x_i$, and extend each clock to an independent Poisson process of rate $\alpha$ on $\R$. A Poisson particle is then a \emph{packet} $(w,Q)$ consisting of a continuous path $w:\R\to\R^d$ and a locally finite set $Q\subset\R$, and the Poisson particles form a Poisson process of packets with intensity
\[
 \mu_\alpha=\lambda\int_{\R^d}\mathbb W_x\otimes\mathbb Q_\alpha\,dx ,
\]
where $\mathbb W_x$ is the law of two-sided Brownian motion with $w(0)=x$ and $\mathbb Q_\alpha$ is the law of a Poisson process of rate $\alpha$ on $\R$. For $t\in\R$ let $\theta_t(w,Q)=(w(t+\cdot),Q-t)$ be the time shift of a packet~\cite[Chapters~4--5]{LastPenrose}.

\begin{lemma}[Stationarity]\label{lem:stationarity}
For every $t\in\R$, $(\theta_t)_*\mu_\alpha=\mu_\alpha$. Consequently the shifted Poisson particles form a Poisson process with intensity $\mu_\alpha$.
\end{lemma}

\begin{proof}
For times $t_0<\cdots<t_k$, integrating the position at time $t_0$ against Lebesgue measure gives the joint intensity of the positions at these times,
\[
 \lambda\,dx_0\prod_{j=1}^k p_{t_j-t_{j-1}}(x_{j-1},x_j)\,dx_j ,
\]
where $p_s$ is the Brownian transition density. This holds also when the times straddle zero, because Lebesgue measure is invariant and $p_s(x,y)=p_s(y,x)$. The expression depends on the times only through their differences, so the finite-dimensional intensities are shift-invariant, and by continuity of the paths so is the path intensity. The clock law is stationary and independent of the path. The second statement follows from the mapping theorem.
\end{proof}

\begin{lemma}[Local finiteness]\label{lem:local-finite}
For $0\le R<\infty$ and $0\le t<\infty$,
\[
 \mu_\alpha\bigl\{(w,Q):w(s)\in[-R,R]^d\text{ for some }s\in[0,t]\bigr\}
 \le\lambda\,\Ee\Bigl(2R+2\sup_{0\le s\le t}|W(s)|_\infty\Bigr)^d<\infty ,
\]
where $W$ is a standard Brownian motion started at the origin.
\end{lemma}

\begin{proof}
Write $w(s)=x+W(s)$. If the path meets $[-R,R]^d$ during $[0,t]$, then $x\in[-R-M,R+M]^d$ with $M=\sup_{s\le t}|W(s)|_\infty$. Integrating first over $x$ gives the bound, and $M$ has moments of all orders.
\end{proof}

Applying \cref{lem:local-finite} to integer radii and horizons, we obtain an event of probability one on which only finitely many particles, the root included, visit any bounded region of space during any bounded time interval. We call it the \emph{local-finiteness event}. On it, every particle has finite degree in every window contact graph $G_J$, and any finite set of particles has only finitely many contact partners during a bounded time interval. All almost-sure statements below are made on subevents of the local-finiteness event.

\emph{Contact tests.} Contacts are tested through distances on compact time intervals. Let $z\mapsto d_z$ be a Borel map from a standard Borel space into the continuous functions on $[0,\infty)$, for instance the distance between two particles as a function of their paths, and let $a(z)\le b(z)<\infty$ be Borel functions. By continuity,
\[
 \min_{a(z)\le u\le b(z)}d_z(u)=\inf_{q\in\mathbb Q\cap[0,1]}d_z\bigl(a(z)+q(b(z)-a(z))\bigr),
\]
so the event that a contact occurs during $[a(z),b(z)]$, namely that this minimum is at most $r$, is Borel; it includes tangencies and degenerate intervals. Restricting to rational points of $[a(z),b(z)]$ alone would miss a contact at a single irrational time. The first contact time in $[a(z),b(z)]$ is Borel, since it is at most $v$ exactly when a contact occurs during $[a(z),\min(v,b(z))]$; here and below an interval whose right endpoint is smaller than its left endpoint contains no contact, and its first contact time is $\infty$. A first contact time in an interval $[a(z),b(z))$ that is open on the right, such as an infectious interval, is handled by exhausting it by $[a(z),b(z)-1/m]$, and an infinite right endpoint by $[a(z),a(z)+m]$. Combined with next rings, finite minima and finite closures at equal times, this shows that the chronological epidemic of \cref{sec:finite} on a finite population is a Borel function of the paths and clocks of its particles, and that $\sigma_i(D)$ is a stopping time of $(\F_t)$: whether $\sigma_i(D)\le t$ depends only on the paths on $[0,t]$ and the rings in $(0,t]$.

\subsection{Transmission chains}\label{sec:chains}

We use transmission chains in a slightly more general form than in \cref{sec:causal}. Let $\sigma$ be a history on a population $\mathcal P\subseteq\N_0$, that is, $\sigma_i=\infty$ for $i\notin\mathcal P$. A \emph{chain} in $\sigma$ from $(j_0,s)$ to $(j_k,u)$, where $s\le u$, consists of particles $j_0,\ldots,j_k\in\mathcal P$ and times $s=t_0\le t_1\le\cdots\le t_k\le u$ such that $j_{m-1}$ is infectious throughout $[t_{m-1},t_m]$ and in contact with $j_m$ at time $t_m$, the particle $j_m$ is infectious at time $t_m$, and $j_k$ is infectious throughout $[t_k,u]$. A transmission chain to $(i,u)$ is a chain from $(0,0)$ to $(i,u)$.

Exact causality can equivalently be phrased through \emph{witness words}, which record waiting and passing as separate steps. A witness word is a finite sequence of particle--time pairs starting at $(0,0)$, in which each step either waits, from $(j,s)$ to $(j,t)$ with $s\le t$ inside the infectious interval of $j$, or passes, from $(j,t)$ to $(i,t)$ when $j\sim_t i$ and both particles are infectious at time $t$.

\begin{lemma}[Chains]\label{lem:chains}
Let $\sigma$ be a history.
\begin{enumerate}[label=\textup{(\alph*)}]
\item There is a transmission chain to $(i,u)$ if and only if there is a witness word ending at $(i,u)$.
\item If there is a chain from $(j,s)$ to $(i,u)$ and $s\le v\le u$, then some particle $k$ of the chain is infectious at time $v$, and there are chains from $(j,s)$ to $(k,v)$ and from $(k,v)$ to $(i,u)$.
\item A chain from $(j,s)$ to $(k,v)$ followed by a chain from $(k,v)$ to $(i,u)$ is a chain from $(j,s)$ to $(i,u)$.
\item In a chain, a particle transmits at time $t_m$ only if it is infectious at $t_m$; in particular it never transmits at its removal time, and a ring at its infection time does not affect it.
\end{enumerate}
\end{lemma}

\begin{proof}
Each particle has a single infectious interval, which is an interval of time. A chain step $m$ is therefore a wait of $j_{m-1}$ from $t_{m-1}$ to $t_m$ followed by a passage to $j_m$ at time $t_m$, and the final segment is a wait of $j_k$ up to $u$. Conversely, in a witness word, consecutive waits of one particle merge into a single wait, and a word ending in a passage receives a final wait of length zero. Simultaneous passages correspond to equal consecutive times $t_m$, and passages through already infectious particles are allowed in both formulations. This proves~(a). For~(b), take $m$ with $t_m\le v\le t_{m+1}$, where $t_{k+1}=u$; then $j_m$ is infectious throughout $[t_m,t_{m+1}]$, and the chain splits at $(j_m,v)$. Part~(c) is immediate, and~(d) restates the requirement that $j_{m-1}$ be infectious on the closed interval $[t_{m-1},t_m]$ together with $\rho_i(s)>s$.
\end{proof}

Throughout, ``chain'' refers to this definition, and we use~(b) and~(c) without further mention to cut a chain at an intermediate time and to concatenate chains.

\begin{lemma}[Finite subpopulations and time zero]\phantomsection\label{lem:finite-epidemic}
\begin{enumerate}[label=\textup{(\alph*)}]
\item For every finite $D\ni0$, the epidemic $\sigma(D)$ restricted to $D$ is contact-complete within $D$, and every particle $i$ with $\sigma_i(D)<\infty$ is reached by a transmission chain in $\sigma(D)$ through particles of $D$.
\item Let $\mathcal P\ni0$ be a set of particles, and let $\sigma$ be a history on $\mathcal P$ that is contact-complete within $\mathcal P$ and exactly causal. Then $\sigma_i=0$ exactly for the particles $i$ in the component of the root in the contact graph of $\mathcal P$ at time zero.
\end{enumerate}
\end{lemma}

\begin{proof}
(a) Each event time of the chronological construction changes the status of at least one particle: at a contact time the transmitting particle is not removed, because the contact precedes its removal. There are therefore at most $2|D|$ event times. A particle infected at an event time $t$ is reached at time $t$ by a finite chain of contacts at time $t$ from a particle that is infectious at $t$ after the removals at $t$. By induction over event times, that particle has a transmission chain, and waiting until $t$ and passing along the contacts gives one for the new particle. For contact-completeness, suppose $j$ is infectious at time $t$, $j\sim_t i$ and $i$ is susceptible at time $t$. Let $t'\le t$ be the last event time not after $t$. Then $j$ was infected at or before $t'$ and is not removed by $t$. If $t'=t$, the closure at $t$ infects $i$. If $t'<t$, the set of times in $(t',\rho_j(\sigma_j(D)))$ at which $j$ and $i$ are in contact is nonempty; its infimum is a contact time, by closedness of contact sets, and it is not $t'$, since otherwise the closure at $t'$ would have infected $i$. The next event time would therefore not exceed $t$, contradicting the choice of $t'$.

(b) The root is infectious at time zero, and $\rho_j(0)>0$ for every $j$. Contact-completeness at time zero therefore gives $\sigma_j=0$ for every neighbour of a particle with $\sigma=0$, and induction along finite paths gives $\sigma=0$ on the whole root component. Conversely, a transmission chain to $(i,0)$ has all its times equal to zero, so it is a path in the contact graph at time zero.
\end{proof}

\subsection{Comparison through a finite prefix}\label{sec:prefix}

Let $a\ge0$. A \emph{finite prefix at $a$} is a finite set $F\ni0$ together with infection times $p_i\in[0,a]$, $i\in F$, with $p_0=0$; we put $p_i=\infty$ for $i\notin F$ and regard $p$ as a history. We require that:
\begin{enumerate}[label=\textup{(P\arabic*)}]
\item every $i\in F$ is reached by a transmission chain in $p$ to $(i,p_i)$;
\item the transmission rule holds strictly before $a$ against the whole population: if $t<a$, $j\in F$ is infectious at time $t$ in $p$ and $j\sim_t i$ for some particle $i$, then $i\in F$ and $p_i\le t$.
\end{enumerate}
Nothing is required at time $a$ itself. If $j\in F$ is infectious at time $a$ and $j\sim_a k_1\sim_a k_2\sim_a\cdots\sim_a k_n$ is a finite chain of contacts at time $a$ through particles outside $F$, then assigning infection time $a$ to $k_1,\ldots,k_n$ produces a larger finite prefix at $a$: (P2) is unaffected, since the new particles are not infectious before $a$, and their transmission chains are obtained by waiting at $j$ until $a$ and passing along the contacts. We call this a \emph{terminal extension}.

\begin{lemma}[Comparison with a finite prefix]\label{lem:prefix}
Let $(F,p)$ be a finite prefix at $a$. Let $\mathcal P$ be a set of particles with $F\subseteq\mathcal P\subseteq\N_0$, and let $c$ be a history on $\mathcal P$ that is contact-complete within $\mathcal P$ and exactly causal. Then
\[
 c_i=p_i\quad\text{for } i\in F,\qquad c_i\ge a\quad\text{for } i\in\mathcal P\setminus F .
\]
\end{lemma}

\begin{proof}
Call $i\in F$ a discrepancy if $c_i\ne p_i$, and suppose that there are discrepancies. Since $F$ is finite and $p_i\le a$ on $F$, the number
\[
 t=\min\{\min(c_i,p_i):i\in F\text{ a discrepancy}\}
\]
is attained and satisfies $t\le a$. A particle of $F$ that is not a discrepancy has the same infection time, and hence the same infectious interval, in $c$ and in $p$. If $i\in F$ has $c_i\le t$ and $p_i\le t$, it is not a discrepancy, since otherwise both values would be at least $t$, hence equal to $t$.

Let $i$ be a discrepancy attaining $t$. Suppose first that $p_i=t<c_i$, and follow a transmission chain $0=j_0,\ldots,j_k=i$ in $p$ to $(i,t)$, with times $t_m$. All its particles lie in $F$, and $p_{j_m}\le t_m\le t$. We show by induction that $c_{j_m}=p_{j_m}$. This holds for the root. If it holds for $j_{m-1}$, then $j_{m-1}$ is infectious in $c$ throughout $[t_{m-1},t_m]$ and in contact with $j_m$ at time $t_m$, so contact-completeness of $c$ gives $c_{j_m}\le t_m\le t$. With $p_{j_m}\le t$, the particle $j_m$ is not a discrepancy. At $m=k$ this contradicts $c_i>t$.

Suppose next that $c_i=t<p_i$. Then $t<a$, since $p_i\le a$. Follow a transmission chain in $c$ to $(i,t)$. We show by induction that each of its particles lies in $F$ and is not a discrepancy. This holds for the root. If it holds for $j_{m-1}$, then $j_{m-1}$ is infectious in $p$ at time $t_m\le t<a$ and in contact with $j_m$, so (P2) gives $j_m\in F$ and $p_{j_m}\le t_m$; also $c_{j_m}\le t_m$, so $j_m$ is not a discrepancy. At $m=k$ this contradicts $c_i\ne p_i$. Hence $c=p$ on $F$.

Finally let $i\in\mathcal P\setminus F$ with $c_i<a$. A transmission chain in $c$ to $(i,c_i)$ starts at the root, which lies in $F$; let $j_m$ be its first particle outside $F$. Its predecessor $j_{m-1}\in F$ has the same infectious interval in $p$ as in $c$, and is in contact with $j_m$ at time $t_m\le c_i<a$ while infectious. By (P2), $j_m\in F$, a contradiction.
\end{proof}

\Cref{lem:prefix} applies in particular to $c=\sigma(D)$ for every finite $D\supseteq F$, by \cref{lem:finite-epidemic}(a), and to every causal history on $\N_0$. Only the finiteness of $F$ and of the chains is used, so the population $\mathcal P$ may be any set containing $F$. Since a terminal extension is again a prefix, it fixes the infection time of each newly added particle at exactly $a$ in every such $c$ whose population contains the extension.

\subsection{Comparison with prescribed boundary input}\label{sec:boundary}

The second comparison concerns a finite set of particles on a time window during which its only contacts with the rest of the population are with a finite set of particles whose infectious periods are given. Let $J=[a,f]$ with $f>a$, let $Q$ be a finite set of particles, and let $P$ be a finite set, disjoint from $Q$, that contains every particle outside $Q$ adjacent to $Q$ in $G_J$.

\emph{Boundary data} assign to each $k\in P$ a set $B_k\subseteq J$ of the form $B_k=J\cap[s_k,\rho_k(s_k))$ for some $s_k\in[0,\infty]$, that is, the restriction to $J$ of a possible infectious period of $k$; it may be empty. Let $\phi=(\phi_i)_{i\in Q}$ be infection times in $[0,\infty]$; under $\phi$, a particle $i\in Q$ is infectious on $[\phi_i,\rho_i(\phi_i))$. We say that $\phi$ is \emph{complete into $Q$ during $J$} if, whenever $t\in J$ and $i\in Q$ is in contact at time $t$ with a particle of $Q$ that is infectious at $t$ under $\phi$ or with a particle $k\in P$ with $t\in B_k$, then $\phi_i\le t$. A \emph{local chain} to $(i,u)$, with $i\in Q$ and $u\in(a,f]$, is a chain in the sense of \cref{sec:chains}, with the infectious intervals given by $\phi$, through particles of $Q$, which either starts at time $a$ from a particle of $Q$ infectious at $a$, or is preceded by a passage at a time $s\in J$ from a particle $k\in P$ with $s\in B_k$ to its first particle.

\begin{lemma}[Comparison with prescribed boundary input]\label{lem:window}
Let $J$, $Q$, $P$ and boundary data $(B_k)_{k\in P}$ be as above, and let $\phi$ and $\phi'$ be infection times on $Q$ such that
\begin{enumerate}[label=\textup{(\roman*)}]
\item $\phi$ and $\phi'$ give every particle of $Q$ the same status trajectory on $[0,a]$;
\item $\phi$ and $\phi'$ are complete into $Q$ during $J$;
\item for each of $\phi$ and $\phi'$, every particle of $Q$ whose infection time $u$ lies in $(a,f]$ is reached by a local chain to $(i,u)$.
\end{enumerate}
Then $\phi$ and $\phi'$ give every particle of $Q$ the same status trajectory on $[0,f]$.
\end{lemma}

\begin{proof}
For $u\in[0,\infty]$ let $c_f(u)=u$ if $u\le f$ and $c_f(u)=\infty$ otherwise. The status trajectory of $i$ on $[0,f]$ is determined by $c_f(\phi_i)$ and the clock of $i$, so it suffices to show that the set
\[
 \Delta_f=\{i\in Q:\ c_f(\phi_i)\ne c_f(\phi'_i)\}
\]
is empty. Suppose not, and put $t=\min\{\min(\phi_i,\phi'_i):i\in\Delta_f\}$; the minimum is over a finite set, and for $i\in\Delta_f$ at least one of $\phi_i,\phi'_i$ is at most $f$, so $t\le f$. By~(i), if one of $\phi_i,\phi'_i$ is at most $a$ then they are equal; hence $t>a$. If $j\in Q$ has $\phi_j\le t$ and $\phi'_j\le t$, then $j\notin\Delta_f$: otherwise $\min(\phi_j,\phi'_j)<t$. Such a particle has the same infectious interval under $\phi$ and $\phi'$.

Let $i\in\Delta_f$ attain $t$, and let $\psi\in\{\phi,\phi'\}$ be the one with $\psi_i=t$ and $\psi'$ the other. By minimality $\psi'_i\ge t$, and $\psi'_i\ne t$, so $\psi'_i>t$. Follow a local chain of $\psi$ to $(i,t)$. Its source is infectious under $\psi'$ at the starting time: a particle of $Q$ infectious at $a$ has the same status trajectory under both on $[0,a]$, hence the same infection time and infectious interval, and a particle $k\in P$ has the same set $B_k$ for both. Each subsequent particle $j$ of the chain is reached at a time $t_m\le t$ in $J$, so $\psi_j\le t_m$. By induction its predecessor is infectious under $\psi'$ throughout the relevant interval, so completeness of $\psi'$ into $Q$ gives $\psi'_j\le t_m\le t$; by the previous paragraph $\psi'_j=\psi_j$, and $j$ has the same infectious interval under both. At the end of the chain this gives $\psi'_i\le t$, a contradiction. Throughout, a particle is used to transmit only while infectious, never at the instant of its own removal, and contacts at time $f$ are included.
\end{proof}

There are two sources of infection times satisfying~(ii) and~(iii).

\emph{Histories.} Let $c$ be a history on a population $\mathcal P\supseteq Q\cup P$ that is contact-complete within $\mathcal P$ and exactly causal, and let $B_k=\{t\in J:k\text{ is infectious at }t\text{ under }c\}$ for $k\in P$, which has the required form with $s_k=c_k$. Then $c$ restricted to $Q$ is complete into $Q$ during $J$. It also has local chains: cut a transmission chain of $c$ to $(i,u)$, $u\in(a,f]$, at time $a$. If the remaining part ever passes from a particle outside $Q$ into $Q$, keep the part after the last such passage, whose source is adjacent to $Q$ in $G_J$ and hence belongs to $P$. Otherwise keep the whole remaining part, which starts at time $a$ from a particle of $Q$ infectious at $a$. Global exact causality is used only to produce these local chains; \cref{lem:window} itself requires only~(i)--(iii).

\emph{The local epidemic.} Suppose given, for each particle of $Q$, a status trajectory on $[0,a]$ that is compatible with its own clock, that is, an infection time $\phi_i\le a$ followed by removal at $\rho_i(\phi_i)$, or no infection by time $a$. Suppose that these records are \emph{contact-compatible at $a$}: no particle of $Q$ susceptible at time $a$ is in contact at time $a$ with a particle of $Q$ infectious at $a$ or with a particle $k\in P$ with $a\in B_k$. The \emph{local epidemic} on $Q$ during $J$ starts from these records and runs the chronological rule of \cref{sec:finite} on $Q$ during $(a,f]$, with the particles $k\in P$ acting as additional sources that transmit exactly at the times of $B_k$ and are never infected. Particles of $Q$ infected during $J$ are removed at their first ring after infection. Since each $B_k$ and each infectious interval is closed on the left, the set of times at which a given source is eligible and in contact with a given target, after the current time, is the intersection of a closed set with an interval closed on the left, so if it is nonempty its infimum is attained. The next event time is therefore a minimum over finitely many such times, removal times and endpoints of the sets $B_k$, and each event changes a status or an eligibility. The local epidemic is well defined, has finitely many events, is complete into $Q$ during $J$ (at time $a$ by contact-compatibility), and every infection it produces in $(a,f]$ is reached by a local chain. Either of $\phi,\phi'$ in \cref{lem:window} may therefore be the local epidemic. Records taken from a history $c$ as above are contact-compatible at $a$, by contact-completeness of $c$.

\subsection{Seeded prefixes}\label{sec:seeded}

The comparisons are also used for the restarts of \cref{sec:main-markov}, which may start from many infectious particles and contain initially removed ones. Fix a closed state and driving data as in \cref{sec:restart-structure}, and let $I_0$ and $R_0$ be the sets of initially infectious and initially removed particles. Particles outside $R_0$ are called \emph{eligible}. A \emph{causal restart on a population} $\mathcal P\supseteq I_0$ assigns $p_i=0$ to $i\in I_0$, $p_i=\infty$ to $i\in R_0$ and to $i\notin\mathcal P$, and is contact-complete within $\mathcal P$ for eligible receivers; and every finite $p_i$ with $i\notin I_0$ is reached at time $p_i$ by a chain that starts at time zero from a particle of $I_0$. Initially removed particles are fixed, inactive data: they are never infectious, so they do not occur on chains, and they are not infected.

Suppose $I_0$ is finite and let $a\ge0$. A \emph{seeded prefix at $a$} is a finite set $F$ of eligible particles with $I_0\subseteq F$, together with times $p_i\in[0,a]$ for $i\in F$, with $p_i=0$ for $i\in I_0$, such that
\begin{enumerate}[label=\textup{(S\arabic*)}]
\item every $i\in F\setminus I_0$ is reached at time $p_i$ by a chain in $p$ that starts at time zero from a particle of $I_0$;
\item if $t<a$, $j\in F$ is infectious at time $t$ in $p$, and $j\sim_t i$ for an eligible particle $i$, then $i\in F$ and $p_i\le t$.
\end{enumerate}
Terminal extensions are defined as in \cref{sec:prefix}, through eligible particles outside $F$.

\begin{lemma}[Comparison with a seeded prefix]\label{lem:seeded-prefix}
Let $(F,p)$ be a seeded prefix at $a$, let $\mathcal P\supseteq F$, and let $c$ be a causal restart on $\mathcal P$. Then $c_i=p_i$ for $i\in F$, and $c_i\ge a$ for every eligible $i\in\mathcal P\setminus F$.
\end{lemma}

\begin{proof}
The proof of \cref{lem:prefix} applies with the following changes. Discrepancies are taken among the eligible particles of $F$; the particles of $I_0$ are not discrepancies, since $c=p=0$ on $I_0$ and both use the infectious interval $[0,\rho_i(0))$. Every chain considered starts at time zero from a particle of $I_0\subseteq F$, which replaces the root in the inductions; (S1) and (S2) replace (P1) and (P2); and contact-completeness of $c$ is applied only to eligible receivers, which are the only particles on chains.
\end{proof}

\Cref{lem:window} needs no modification for restarts. When $Q$ consists of eligible particles, conditions~(ii) and~(iii) of that lemma hold, by the argument given for histories, both for causal restarts on populations $\mathcal P\supseteq Q\cup P$ and for the finite restarts on sets $D\supseteq Q\cup P$ defined in \cref{sec:restart-structure}; in the latter case the chains start from particles of $I_0\cap D$. Initially removed boundary particles have empty infectious intervals, so $B_k=\varnothing$ for them. This form requires no finiteness of $I_0$, and it is the one used when $I_0$ is infinite.

\section{Below the Gilbert threshold}\label{sec:subcritical}

Below the Gilbert threshold, the potential contacts during a sufficiently short time window form only finite clusters. We use this to find, for each horizon, a finite set of particles that contains every particle the epidemic could reach by that time. The comparison of \cref{sec:prefix} then does the rest.

\subsection{Short windows}\label{sec:short-windows}

We compare window contact graphs with a Boolean model. In the Boolean model with intensity $\lambda$ and radius law $\varrho$, closed balls with independent radii of law $\varrho$ are centred at the points of a Poisson process of intensity $\lambda$ on $\R^d$, independently of the points. For a deterministic radius, two closed balls of radius $r/2$ intersect exactly when their centres are at distance at most $r$, so the Boolean model with radius $r/2$ has an unbounded occupied component with positive probability exactly when the Gilbert graph with radius $r$ has an infinite component. Its percolation threshold is therefore $\lc$.

\begin{lemma}[Short windows below the Gilbert threshold]\label{lem:short-windows}
Let $0<\lambda<\lc$. There is a deterministic $h>0$ such that, almost surely, for every integer $k\ge0$ every component of $G_{[kh,(k+1)h]}$ is finite.
\end{lemma}

\begin{proof}
For a Boolean model with radius law $\varrho$, van den Berg, Meester and White~\cite{DynamicBoolean} consider the critical intensity $\lambda_T(\varrho)$ below which the expected volume of the occupied component of the origin is finite. For bounded radii it equals the percolation threshold $\lambda_c(\varrho)$: equality of $\lambda_T$ with the threshold $\lambda_H$ for almost surely finite volume is due to Menshikov and Sidorenko and is recorded in~\cite[p.~249]{DynamicBoolean}, and $\lambda_H=\lambda_c$ is~\cite[Proposition~1.2]{DynamicBoolean}. For the deterministic radius $\varrho=r/2$ we therefore have $\lambda<\lc=\lambda_T(r/2)$. For $h\ge0$ let $R(h)=r/2+\sup_{0\le u\le h}|W(u)|$, with $W$ a standard Brownian motion. The radius $r/2$ is bounded away from zero, Brownian motion is continuous at zero and has stationary increments, and $R(h)$ has moments of all orders. Under these hypotheses~\cite[Proposition~3.1]{DynamicBoolean} provides $h>0$ such that the Boolean model with intensity $\lambda$ and radius law $R(h)$ almost surely has no unbounded occupied component. Since $\Ee R(h)^d<\infty$, almost surely every bounded set meets only finitely many of its balls, so every connected component of the union of balls consists of finitely many balls.

Fix an integer $k\ge0$ and put $J=[kh,(k+1)h]$. Centre at $X_i(kh)$ the closed ball of radius $r/2+M_i$, where $M_i=\sup_{0\le u\le h}|X_i(kh+u)-X_i(kh)|$, for every Poisson particle $i$. By \cref{lem:stationarity}, the positions $X_i(kh)$ form a Poisson process of intensity $\lambda$, and the increments $X_i(kh+\cdot)-X_i(kh)$ are independent standard Brownian motions, independent of these positions. These balls are therefore a Boolean model with intensity $\lambda$ and radius law $R(h)$. If two particles are in contact at a time $kh+u\in J$, then
\[
 |X_i(kh)-X_j(kh)|\le|X_i(kh+u)-X_j(kh+u)|+M_i+M_j\le\Bigl(\frac r2+M_i\Bigr)+\Bigl(\frac r2+M_j\Bigr),
\]
so their balls intersect. Hence every component of $G_J$ restricted to the Poisson particles lies in the set of centres of one component of the union of balls, which is finite almost surely. On the local-finiteness event the root has finite degree in $G_J$, so adding it joins only finitely many finite components. Intersecting over the countably many $k$ proves the lemma.
\end{proof}

For Boolean models with random grains, the absence of percolation at sufficiently small intensity is characterized by moments of the grain radius~\cite[Theorems~2.1--2.2]{Gouere2008}, and under exponential tails the subcritical phase is sharp with exponentially decaying connection probabilities~\cite[Theorems~1.2 and~1.4]{DuminilCopinRaoufiTassion2020}. We need only the qualitative statement above for one short window, which a time shift carries to every window of the grid.

\subsection{Finite rosters}\label{sec:rosters}

An \emph{SI chain} to $(i,u)$ is a sequence of particles $0=j_0,\ldots,j_n=i$ and times $0=t_0\le t_1\le\cdots\le t_n\le u$ with $j_{m-1}\sim_{t_m}j_m$ for $1\le m\le n$. No condition on statuses is imposed: an SI chain is a chain of the epidemic without removal. If $\sigma$ is any history, a transmission chain in $\sigma$ to $(i,u)$ becomes an SI chain to $(i,u)$ when the conditions on infectious periods are dropped.

\begin{lemma}[Finite rosters]\label{lem:roster}
Let $0<\lambda<\lc$, and let $h$ be as in \cref{lem:short-windows}. On the event of that lemma, for every $T\ge0$ there is a finite set $R(T)\ni0$ that contains every particle $i$ for which there is an SI chain to $(i,T)$.
\end{lemma}

\begin{proof}
Write $J_k=[kh,(k+1)h]$. Put $R_0=\{0\}$, and let $R_{k+1}$ be the union of $R_k$ with all components of $G_{J_k}$ that meet $R_k$. Since $R_k$ is finite and the components are finite, each $R_k$ is finite, and $R_0\subseteq R_1\subseteq\cdots$. For $t\ge0$ let $k(t)$ be the least $k$ with $t\in J_k$. We show that if $j_0,\ldots,j_n$ with times $t_0,\ldots,t_n$ is an SI chain, then $j_m\in R_{k(t_m)+1}$ for every $m$. For $m=0$ this holds since $j_0=0\in R_1$. Suppose it holds for $m-1$, and write $k=k(t_m)$. Since $t_{m-1}\le t_m$, we have $k(t_{m-1})\le k$. If $k(t_{m-1})<k$, then $j_{m-1}\in R_k$, and $j_m$, which is joined to $j_{m-1}$ in $G_{J_k}$, lies in a component of $G_{J_k}$ meeting $R_k$. If $k(t_{m-1})=k$, then $j_{m-1}\in R_{k+1}$, so either $j_{m-1}\in R_k$, which is the previous case, or $j_{m-1}$ belongs to a component of $G_{J_k}$ meeting $R_k$, which also contains $j_m$. In each case $j_m\in R_{k+1}$. An SI chain to $(i,T)$ reaches $i$ at a time $t_n\le T$, so $R(T)=R_{k(T)+1}$ has the required property.
\end{proof}

Simultaneous contacts need no special treatment: chains at equal times are among the SI chains, and the proof does not use the order of contacts within a window.

\subsection{The construction}\label{sec:subcritical-construction}

\begin{theorem}[Construction below the Gilbert threshold]\label{thm:subcritical}
Let $0<\lambda<\lc$ and $\alpha\in[0,\infty)$. Almost surely there is a causal history $\sigma$ with the following properties.
\begin{enumerate}[label=\textup{(\alph*)}]
\item Every causal history on $\N_0$ equals $\sigma$.
\item For every $a>0$, the set $F_a=\{i:\sigma_i<a\}$ is contained in $R(a)$, and $F_a$ with the infection times $\sigma_i$, $i\in F_a$, is a finite prefix at $a$.
\item For every finite set $A$ and every $0\le T<a$, the set $F_a\cup A$ is a determining set for $A$ and $T$.
\end{enumerate}
In particular every sublevel $\{i:\sigma_i\le t\}$, $t<\infty$, is finite.
\end{theorem}

\begin{proof}
Work on the intersection of the event of \cref{lem:short-windows} with the local-finiteness event. For $a>0$ put
\[
 F_a=\{i\in R(a):\sigma_i(R(a))<a\},\qquad p^a_i=\sigma_i(R(a))\quad(i\in F_a).
\]

\emph{Step 1: $(F_a,p^a)$ is a finite prefix at $a$.} By \cref{lem:finite-epidemic}(a), each $i\in F_a$ is reached by a transmission chain in $\sigma(R(a))$ through particles of $R(a)$. Every particle on this chain is reached at a time at most $\sigma_i(R(a))<a$, so it belongs to $F_a$ with the same infection time and the same infectious interval, and the chain is a chain in $p^a$. This is (P1). For (P2), let $t<a$, let $j\in F_a$ be infectious at time $t$ and let $j\sim_t i$. If $i\in R(a)$, contact-completeness of $\sigma(R(a))$ within $R(a)$ gives $\sigma_i(R(a))\le t<a$, so $i\in F_a$ and $p^a_i\le t$. If $i\notin R(a)$, take a transmission chain to $(j,p^a_j)$ and drop the conditions on infectious periods; followed by waiting at $j$ until $t$ and the contact with $i$, it is an SI chain to $(i,t)$ with $t<a$. (It is not a transmission chain in $p^a$, since $i$ has no infection time there.) By \cref{lem:roster}, $i\in R(a)$, a contradiction.

\emph{Step 2: consistency.} Let $0<a<a'$ and $D=R(a)\cup R(a')$. By \cref{lem:finite-epidemic}(a) and \cref{lem:prefix}, applied to $\sigma(D)$ and to each of the two prefixes, $\sigma_i(D)=p^a_i$ for $i\in F_a$ and $\sigma_i(D)\ge a$ otherwise, and $\sigma_i(D)=p^{a'}_i$ for $i\in F_{a'}$ and $\sigma_i(D)\ge a'$ otherwise. Hence $F_a=\{i\in F_{a'}:p^{a'}_i<a\}$, and $p^a=p^{a'}$ on $F_a$. We may therefore define $\sigma_i=p^a_i$ if $i\in F_a$ for some $a>0$, and $\sigma_i=\infty$ otherwise. Then $F_a=\{i:\sigma_i<a\}\subseteq R(a)$ and $\sigma=p^a$ on $F_a$, which is~(b).

\emph{Step 3: $\sigma$ is causal.} Let $j$ be infectious at time $t$ under $\sigma$ and $j\sim_t i$. For $a>t$ we have $j\in F_a$, with the same infectious interval in $p^a$, so (P2) gives $\sigma_i=p^a_i\le t$. If $\sigma_i<\infty$, choose $a>\sigma_i$; a transmission chain in $p^a$ to $(i,\sigma_i)$ runs through particles of $F_a$, on which $\sigma=p^a$, so it is a transmission chain in $\sigma$. Finally $\sigma_0=0$.

\emph{Step 4: uniqueness and determining sets.} Let $c$ be a causal history on $\N_0$. By \cref{lem:prefix}, for every $a>0$ we have $c=\sigma$ on $F_a$ and $c_i\ge a$ off $F_a$. Letting $a\to\infty$ gives $c=\sigma$. For~(c), let $T<a$ and let $D\supseteq F_a\cup A$ be finite. By \cref{lem:prefix}, $\sigma_i(D)=\sigma_i$ for $i\in F_a$ and $\sigma_i(D)\ge a$ for $i\notin F_a$. Let $i\in A$. If $\sigma_i<a$, the two infection times coincide, and so do the removal times. If $\sigma_i\ge a$, then both infection times exceed $T$. In either case the status trajectories of $i$ on the closed interval $[0,T]$ coincide. The sublevel $\{\sigma\le t\}$ is contained in $F_a$ for every $a>t$.
\end{proof}

The roster $R(a)$ serves only to produce the prefix: once $F_a$ is known, every finite subpopulation containing it reproduces the history before time $a$. The windows are deterministic, so no probabilistic statement is made at times or sets selected by the epidemic.

\subsection{A linear envelope}\label{sec:envelope}

The finite rosters give no rate of spread. A linear bound on the region reachable by SI chains follows from an estimate of Hartarsky and Lichev for an isolated initial particle. We record it, with the extension to the root's whole initial contact component, whose argument follows~\cite[Proposition~8.1]{SepehriAfsharSurvival}, as a property of the process below the Gilbert threshold; it is not used in the construction. Let
\[
 H(t)=\overline{\bigl\{X_i(s):\ \text{there is an SI chain to }(i,s),\ s\le t\bigr\}}
\]
be the cumulative trace of the epidemic without removal up to time $t$. It depends only on the paths, and $H(s)\subseteq H(t)$ for $s\le t$. By the remark before \cref{lem:roster}, $X_i(\sigma_i)\in H(t)$ whenever $\sigma_i\le t$, for every causal history $\sigma$ and every finite epidemic $\sigma(D)$.

\begin{proposition}[Subcritical SI envelope]\label{prop:envelope}
If $0<\lambda<\lc$, there is a deterministic $V<\infty$ such that almost surely $H(t)\subseteq B(0,Vt)$ for all sufficiently large $t$.
\end{proposition}

\begin{proof}
\emph{The isolated initialization.} Hartarsky and Lichev~\cite[Appendix~A]{HartarskyLichev} consider the epidemic without removal with contact distance $1$, started from a particle at the origin; the other particles form a Poisson process of intensity $\lambda'$ on the complement of the unit ball about the origin, and all particles move as independent standard Brownian motions. A particle is infected at the first time at which it is reached, in our terminology, by an SI chain from the initial particle with positive contact times. By~\cite[Proposition~A.1]{HartarskyLichev}, if $\lambda'$ is strictly smaller than the critical intensity of the Gilbert graph with connection distance $1$, there are $c,C>0$ such that for all large $t$ the positions at time $t$ of the particles infected by time $t$ lie within distance $Ct$ of the origin, except on an event of probability at most $e^{-ct}$; the paragraph following~\cite[Remark~A.2]{HartarskyLichev} extends this to the positions at all times $t'\le t$, with $2Ct$ in place of $Ct$ and another constant $c'$. Under the Brownian scaling $x\mapsto x/r$, $t\mapsto t/r^2$, contact distance $r$ and intensity $\lambda$ become contact distance $1$ and intensity $\lambda r^d$, and $\lambda r^d<\lc(d,1)$ exactly when $\lambda<\lc(d,r)$. We call the scaled configuration, with an initial particle at $z$ and a Poisson process of intensity $\lambda$ on the complement of $\overline B(z,r)$, the \emph{isolated initialization at $z$}. Its initial particle almost surely has no other particle within distance $r$ at time zero, so every SI chain from it has positive contact times, and a particle reached by an SI chain at time $s$ is infected by time $s$. Hence there are deterministic $V_1,c_1>0$ such that, for all large $t$, the positions $X_i(s)$, $s\le t$, reachable by SI chains lie within distance $V_1t$ of $z$ except with probability $e^{-c_1t}$. By the Borel--Cantelli lemma at integer times, and since this set of positions increases with $t$, almost surely for all large real $t$ it lies in the closed ball of radius $V_1\lceil t\rceil$ about $z$; so does its closure, which therefore lies in $B(z,V_0t)$ with $V_0=2V_1$, for $t>1$.

\emph{Reduction to isolated initializations.} Let $\Xi$ be the Poisson process of packets, consisting of an initial position and a path, of the Poisson particles, and let $\Xi'$ be an independent copy, used only as auxiliary randomness. For a finite set $\eta$ of packets with initial positions $x_1,\ldots,x_k$, put $U(\eta)=\bigcup_z\overline B(z,r)$, the union over $z\in\{0,x_1,\ldots,x_k\}$, and call $\eta$ a \emph{cluster} if $\{0,x_1,\ldots,x_k\}$ is connected in the Gilbert graph with radius $r$. The initial contact component of the root is $\{0\}\cup\eta$ for the unique finite cluster $\eta\subseteq\Xi$ such that $\Xi\setminus\eta$ has no initial position in $U(\eta)$; it is finite almost surely since $\lambda<\lc$. For such $\eta$ and each $z\in\{0,x_1,\ldots,x_k\}$, the \emph{branch at $z$} consists of the particle at $z$ with its path, as initial particle, the particles of $\Xi\setminus\eta$ with initial positions outside $U(\eta)$, and the particles of $\Xi'$ with initial positions in $U(\eta)\setminus\overline B(z,r)$. Let $\mathcal E$ be the event that for the initial component some branch violates the eventual bound of the previous paragraph. By the multivariate Mecke formula~\cite[Theorem~4.4]{LastPenrose}, $\Pp(\mathcal E)$ is at most the sum over $k$ of integrals, over $k$ inserted packets forming a cluster, of the probability that $\Xi$ has no initial position in $U(\eta)$ and that the branch at some $z$ violates the bound. For fixed inserted positions, the first event depends only on the restriction of $\Xi$ to initial positions in $U(\eta)$, while the branches depend on its restriction to the complement, on $\Xi'$ and on the paths of the inserted particles and of the root. These are independent, and the particles of $\Xi$ outside $U(\eta)$ together with those of $\Xi'$ in $U(\eta)\setminus\overline B(z,r)$ form a Poisson process of intensity $\lambda$ on the complement of $\overline B(z,r)$, with independent Brownian paths. After integration over the path of the initial particle at $z$, the branch at $z$ is the isolated initialization at $z$, which violates the bound with probability zero. Hence $\Pp(\mathcal E)=0$. The auxiliary process $\Xi'$ serves only to identify the law of each branch.

\emph{Last visits.} Off $\mathcal E$, consider an SI chain from the root to $(i,s)$, and let $j_m$ be its last particle in the initial component, at initial position $z$. The remaining particles are Poisson particles outside the initial component, hence with initial positions outside $U(\eta)$, since a particle within distance $r$ of the component at time zero belongs to it; so they belong to the branch at $z$. Starting $j_m$ at time zero instead of at its arrival time only adds a waiting segment, since nothing is removed. So the remainder is an SI chain of the branch at $z$, and $H(t)$ is contained in the union of the closed traces of the finitely many branches. Taking the largest of the finitely many random times after which the branch bounds hold, and absorbing the offsets $|z|$, gives $H(t)\subseteq B(0,(V_0+1)t)$ for all large $t$, almost surely. The speed depends on $d$, $r$ and $\lambda$, but not on $\alpha$.
\end{proof}

The finite-component property of short windows does not by itself give a linear bound of this kind, and none is needed for \cref{thm:subcritical}.

\section{Limits of finite subpopulations}\label{sec:limits}

Above the Gilbert threshold the construction starts from the finite subpopulations $C_n=\{0,1,\ldots,n\}$, $n\ge0$. The results of this section, and of \cref{app:limits}, hold for every $\lambda>0$ and $\alpha\in[0,\infty)$; no assumption on the density is made before \cref{sec:construction}. Write $\sigma^{(n)}=\sigma(C_n)$ and define the lower and upper limits
\[
 \lo_i=\liminf_{n\to\infty}\sigma^{(n)}_i,\qquad \up_i=\limsup_{n\to\infty}\sigma^{(n)}_i ,
\]
and
\[
 \tau'=\inf\bigl\{t\ge0:\#\{i:\lo_i\le t\}=\infty\bigr\},\qquad \inf\varnothing=\infty .
\]
Since $\sigma^{(n)}_0=0$ for all $n$, $\lo$ is a history. By definition, $\{i:\lo_i\le t\}$ is finite for every $t<\tau'$. A finite lower limit $\lo_i$ is \emph{certified} if there is a transmission chain to $(i,\lo_i)$ in the history $\lo$, that is, with infectious intervals $[\lo_j,\rho_j(\lo_j))$.

The approximation by the particular sequence $(C_n)$ is compared with all finite subpopulations through the envelopes
\[
 L_i=\sup_F\ \inf_{D\supseteq F}\sigma_i(D),\qquad U_i=\inf_F\ \sup_{D\supseteq F}\sigma_i(D),
\]
where $F$ and $D$ range over finite sets of particles containing $0$ and $i$. These are countable extrema, and along every sequence $(D_n)$ of finite sets containing $0$ that eventually contains each finite set,
\[
 L_i\le\liminf_n\sigma_i(D_n)\le\limsup_n\sigma_i(D_n)\le U_i .
\]
In particular $L_i\le\lo_i\le\up_i\le U_i$. Once the history is constructed we show that $L=U$, which gives \cref{thm:wellposed}(c).

The difficulty with lower limits is that they may lose the cause of an infection. The next lemma shows that the only obstruction is a backward ray of uncaused infections, and that such rays cannot occur before $\tau'$. Parts~(i) and~(iii) are proved in \cref{sec:backward-rays}; part~(ii) is proved in \cref{app:limits}, together with the facts about Brownian paths and clocks at boundary contacts on which both proofs rest.

\begin{lemma}[Lower limits]\label{lem:lower-limits}
Let $\lambda>0$ and $\alpha\in[0,\infty)$. On an event of probability one the following hold.
\begin{enumerate}[label=\textup{(\roman*)}]
\item Every finite $\lo_i<\tau'$ is certified.
\item \textup{(Mixed closure.)} If $\lo_j<\infty$, $\up_j\le t<\rho_j(\lo_j)$ and $j\sim_t i$, then $\up_i\le t$. Every certified particle satisfies $\up_i=\lo_i$.
\item \textup{(Backward rays.)} If some finite $\lo_{i_0}$ is not certified, there are distinct particles $i_0,i_1,i_2,\ldots$ with uncertified lower limits $u_n=\lo_{i_n}$, nonincreasing in $n$, such that $i_{n+1}\sim_{u_n}i_n$ for every $n$.
\end{enumerate}
\end{lemma}

Part~(ii) mixes the two limits: an infectious particle whose upper limit has been reached forces its contacts to have upper limits at most the contact time. Part~(iii) is the structural form of a lost cause. A backward ray has nonincreasing lower limits that converge, and by local finiteness its particles leave every bounded region; this is the sense in which an uncaused infection comes from infinity.

\begin{corollary}[Prefixes before $\tau'$]\label{cor:prefix-before}
On the event of \cref{lem:lower-limits}, for every $a<\tau'$ the finite set $F_a=\{i:\lo_i\le a\}$, with the infection times $\lo_i$, is a finite prefix at $a$. Consequently, for every finite $D\supseteq F_a$, $\sigma_i(D)=\lo_i$ for $i\in F_a$ and $\sigma_i(D)\ge a$ for $i\in D\setminus F_a$.
\end{corollary}

\begin{proof}
$F_a$ is finite and contains the root. Each $i\in F_a$ is certified by \cref{lem:lower-limits}(i), and every particle on a certifying chain is reached at a time at most $\lo_i\le a$, so the chain runs through $F_a$; this is (P1). For (P2), let $t<a$, let $j\in F_a$ be infectious at time $t$ in $\lo$ and $j\sim_t i$. By \cref{lem:lower-limits}(ii), $\up_j=\lo_j\le t$, and mixed closure gives $\up_i\le t$. Hence $\lo_i\le t<a$, so $i\in F_a$ and $\lo_i\le t$. The last statement is \cref{lem:prefix}.
\end{proof}

\subsection{Backward rays}\label{sec:backward-rays}

We prove parts~(i) and~(iii) of \cref{lem:lower-limits}, on the local-finiteness event and the probability-one event of \cref{app:limits}, which also proves part~(ii).

Removal is decided by a particle's own clock: if a particle has the same infection time in two subpopulations, it has the same removal time in both. When a simultaneous cascade is traced backwards, we follow the order in which the chronological closure at that time added particles.

\begin{lemma}[Minimum entry into a finite set]\label{lem:min-entry}
Let $S$ be a nonempty finite set of particles, not containing the root, with $\lo_i<\infty$ for all $i\in S$, and let $m=\min_{i\in S}\lo_i$. There are $i\in S$ and $j\notin S$ such that
\[
 \lo_i=m,\qquad \lo_j\le m,\qquad j\sim_m i,\qquad m\le\limsup_n\rho_j\bigl(\sigma_j(C_n)\bigr).
\]
\end{lemma}

\begin{proof}
For large $n$ put $m_n=\min_{k\in S}\sigma_k(C_n)$. Finite minima commute with lower limits, so $\liminf_nm_n=m$; choose a subsequence along which $m_n\to m$ with $m_n$ finite. In $\sigma(C_n)$, trace the cause of a particle of $S$ infected at time $m_n$. Any earlier particle of $S$ on this ancestry is also infected at $m_n$, by minimality, so following the closure at time $m_n$ backwards we reach the first entrance into $S$: a particle $i_n\in S$ infected at $m_n$ by a particle $j_n\notin S$ that is infectious at $m_n$ and in contact with $i_n$ at that time. The order of the closure decreases along this backward trace, so it terminates.

All the times $m_n$ eventually lie in $[0,m+1]$, and the finitely many paths of $S$ have only finitely many contact partners during this interval. Passing to a further subsequence, $i_n=i$ and $j_n=j$ are fixed. Then $\sigma_i(C_n)=m_n\to m$ gives $\lo_i\le m$, and $\lo_i\ge m$ by definition of $m$. Also $\sigma_j(C_n)\le m_n$ gives $\lo_j\le m$, continuity gives $j\sim_m i$, and $m_n<\rho_j(\sigma_j(C_n))$ gives the last inequality.
\end{proof}

For a particle $i$ with $\lo_i<\infty$, call $j\ne i$ a \emph{weak parent} of $i$ if $\lo_j\le\lo_i$, $j\sim_{\lo_i}i$ and $\lo_i\le\limsup_n\rho_j(\sigma_j(C_n))$; \cref{lem:min-entry} produces weak parents. Suppose $\lo_i=u$ is uncertified and $j$ is a weak parent of $i$, so that $\lo_j\le u$, $j\sim_u i$ and $u\le\limsup_n\rho_j(\sigma_j(C_n))$. We claim that $j$ is uncertified. If $j$ were certified, then $\sigma_j(C_n)\to\lo_j$ by \cref{lem:lower-limits}(ii), and since $\rho_j$ is constant near $\lo_j$ by \eqref{eq:own-clock}, the last inequality reads $u\le\rho_j(\lo_j)$. If $u<\rho_j(\lo_j)$, a certifying chain of $j$ followed by waiting until $u$ and the contact with $i$ certifies $i$, a contradiction. If $u=\rho_j(\lo_j)$, then $u$ is a positive ring of $j$, so the contact at time $u$ is strictly inside the range, since rings do not fall at boundary contacts (\cref{app:limits}); by continuity $j\sim_t i$ for $t$ slightly below $u$, while $j$ is infectious and $\up_j=\lo_j\le t$, and mixed closure gives $\lo_i\le\up_i\le t<u$, again a contradiction.

Now direct an edge from each uncertified particle $i$ to each of its weak parents. Each weak parent of an uncertified particle is uncertified, has lower limit at most $\lo_i$, and is in contact with $i$ at time $\lo_i$; by local finiteness the resulting directed graph is finitely branching. Let $i_0$ be uncertified, and let $R$ be the set of particles reachable from $i_0$. If $R$ were finite, \cref{lem:min-entry} applied to $S=R$ would produce a weak parent outside $R$ of a particle of $R$ with minimal lower limit, which is impossible. So $R$ is infinite, and by K\H{o}nig's lemma there is an infinite simple directed path $i_0,i_1,\ldots$ from $i_0$. Its lower limits are nonincreasing, and $i_{n+1}\sim_{\lo_{i_n}}i_n$. This proves \cref{lem:lower-limits}(iii).

Finally, let $\lo_i<\tau'$ be finite. If it were uncertified, the backward ray from $i$ would consist of infinitely many distinct particles with lower limits at most $\lo_i<\tau'$, contradicting the finiteness of the sublevel at $\lo_i$. This proves \cref{lem:lower-limits}(i), without assuming in advance that the lower limits form a causal history.

\section{Contact geometry at high density}\label{sec:geometry}

This section proves \cref{thm:geometry} and two consequences used in \cref{sec:outbreak}: a finite set of particles can be deleted from the persistent backbone without destroying the finiteness of the complementary components, and a probability-one property of the Poisson population at deterministic times transfers to times computed by finite epidemics. Throughout, the root is not part of the population; by \cref{lem:local-finite} it has finite degree in every window contact graph, so adding it joins only finitely many components. For static explorations of a Boolean model relative to a fixed supercritical background see~\cite{LastPenroseZuyev2017,LastPenroseZuyev2024,LPZv3}; here we must also control contacts that become possible during a time interval.

\subsection{Cells, vacancies and bundles}\label{sec:cells}

Fix $r_-<r$ and $\eta>0$ with $r_-+2\eta<r$, and a cell size $\delta>0$ so small that any two points in the same cell or in cells adjacent in the nearest-neighbour sense are at distance at most $r_-$. The cells are the half-open cubes $\delta(z+[0,1)^d)$, $z\in\Z^d$. Colour the Poisson particles independently with two colours, $A$ and $B$, each with probability $1/2$. The colouring is auxiliary: the conclusions of \cref{thm:geometry} do not involve it, so they hold for the uncoloured population as soon as they hold for the coloured one. Its role is to separate the particles that decide occupancy from the particles that must be counted. Occupancy, and hence vacancy, is decided by particles of colour~$A$ alone, while the particles grouped into bundles below, and the particles witnessing contacts between bundles in \cref{sec:bundle-contacts}, may have either colour. A vacant cell contains no particle of colour~$A$ that decides occupancy, but it may contain other particles, which belong to bundles like every particle outside the infinite structure. In the counting of \cref{app:bundles} a vacancy constraint therefore restricts only the colour-$A$ particles of the vacant cells.

We use two notions of occupied cell, one for each part of the theorem.
\begin{itemize}
\item For part~(b), a cell is \emph{occupied} if it contains, at time zero, a particle of colour~$A$.
\item For part~(a), fix a window $[T,T+h]$. A particle is \emph{good} if $\sup_{0\le u\le h}|B_i(T+u)-B_i(T)|\le\eta$, and \emph{bad} otherwise. A cell is \emph{occupied} if it contains, at time $T$, a good particle of colour~$A$.
\end{itemize}
In both cases occupancy is decided by particles of colour~$A$ only, and occupancies of distinct cells are independent. Put $x=\lambda\delta^d$ and let $p(h)$ be the probability that a particle is good on a window of length $h$. The vacancy probabilities are
\[
 q=e^{-x/2}\quad\text{for part (b)},\qquad q=e^{-xp(h)/2}\quad\text{for part (a)}.
\]

If $q$ is small, the occupied cells have an infinite nearest-neighbour cluster~\cite{GrimmettPercolation}. Particles in adjacent occupied cells are at distance at most $r_-\le r$, so in part~(b) the particles of colour~$A$ in the occupied cells of the infinite cluster lie in an infinite component of the contact graph at time zero; this component is the unique infinite component $\cC$~\cite{MeesterRoy}. In part~(a) the good particles form an independent thinning of the population, hence a Poisson process at time $T$, and the occupied infinite cluster lies in its unique infinite component $S$ for the contact distance $r_-$. Two good particles within distance $r_-$ at time $T$ remain within distance $r_-+2\eta<r$ throughout the window, so the edges of $S$ are persistent. The construction of a persistent infinite subgraph by shrinking the range and thinning by displacement is the one of~\cite[proof of Theorem~1.4]{DynamicBoolean}.

A particle in an occupied cell of the infinite cluster lies in $\cC$, respectively, if it is good, in $S$: it is within distance $r_-$ of the occupying particle. Consider therefore a particle outside $\cC$ in part~(b), or a good particle outside $S$ in part~(a). Its cell is either vacant or belongs to a finite occupied cluster $F$. The exterior vertex boundary $D$ of $F$ consists of the cells outside $F$ that are adjacent to $F$ and joined to infinity by a nearest-neighbour path avoiding $F$. These cells are vacant, since an occupied cell adjacent to $F$ would belong to $F$, and $D$ is connected in the star sense, in which cells at lattice distance one in the maximum norm are adjacent~\cite{Timar}. The set $D$ spans $F$ in every coordinate: if $z\in F$ has the largest $i$th coordinate among the cells of $F$, then the cells $z+ke_i$, $k\ge1$, avoid $F$, so $z+e_i\in D$; the same holds for the smallest coordinate. A star-connected set of $|D|$ cells has coordinate spans at most $|D|-1$, since each star step changes every coordinate by at most one. Hence $F$ lies in the cube of lattice radius $|D|$ around any cell of $D$, in particular around its lexicographically least cell, which we call the \emph{anchor} of $D$. A particle in a vacant cell may use the star component of that cell instead. Thus every particle under consideration lies in the cube of lattice radius $|D|$ around the anchor of a finite vacant star-connected set $D$ of cells, its \emph{enclosing cube}.

There are at most $D_d^k$ star-connected sets of $k$ cells with a given anchor, for a constant $D_d$ depending on $d$, by a depth-first traversal of a spanning tree. The expected number of vacant star-connected sets of size $k$ whose enclosing cube contains a given cell is therefore at most $(2k+1)^d(D_dq)^k$. If $D_dq<1$ these numbers are summable over $k$, so almost surely there is no infinite vacant star component, and each cell is covered by the enclosing cubes of only finitely many vacant star components.

We now group particles into \emph{bundles}. Each particle outside $\cC$ in part~(b), and each good particle outside $S$ in part~(a), is assigned to the first, in a fixed enumeration, vacant star component whose enclosing cube contains it. In part~(a) the bad particles are grouped by their own cell at time $T$, regardless of occupancy. Bundles are finite and disjoint, although their enclosing cubes may overlap, and every particle outside $\cC$, respectively outside $S$, belongs to a bundle.

\subsection{Contacts between bundles}\label{sec:bundle-contacts}

We test contacts on a window $[T,T+h]$. In part~(b) the anchors remain those at time zero; in part~(a) we may take $T=0$ by \cref{lem:stationarity}. For a particle with Brownian motion $B$ put
\[
 R=\sup_{0\le u\le h}|B(T+u)-B(T)|,\qquad w=\Bigl(1+\frac{R}{r+\delta}\Bigr)^d,\qquad M_j=\Ee[w^j] .
\]
Consider two particles $i,j$ with paths held fixed, belonging to bundles with anchors $z_i,z_j$, and write their initial positions as $\delta z_i+o_i$ and $\delta z_j+o_j$. They are in contact during the window only if
\[
 \bigl|\delta(z_i-z_j)+(o_i-o_j)+\bigl(B_i(T)-B_j(T)\bigr)\bigr|\le r+R_i+R_j .
\]
Thus $\delta(z_i-z_j)$ lies in a ball of radius $r+R_i+R_j$ whose centre is determined by the offsets and by the displacements accumulated before the window. The number of lattice points in such a ball is bounded uniformly in its centre, so the number of anchor differences that allow a contact is at most
\begin{equation}\label{eq:anchor-contact}
 C_*\,w_iw_j,\qquad C_*=C_d\Bigl(\frac{r+\delta}{\delta}\Bigr)^d ,
\end{equation}
for a dimensional constant $C_d$. The uniformity in the centre is what allows part~(b) to use anchors fixed at time zero for all later windows.

An infinite component of $G_{[T,T+h]}\setminus\cC$, respectively $G_{[T,T+h]}\setminus S$, meets infinitely many bundles, since bundles are finite. In the graph on bundles in which two bundles are adjacent if some particle of one is in contact during the window with some particle of the other, every bundle has finite degree, by \cref{lem:local-finite}. An infinite component of this graph would contain simple paths of every length starting from a single bundle. We count such paths in \cref{app:bundles}. For a path of $n$ edges, each endpoint bundle uses one particle to witness its contact, and each internal bundle uses either one particle for both of its contacts or two distinct particles. The multivariate Mecke formula computes exactly the expected number of such witnessed paths formed by inserted particles, in which the inserted particles still respect the vacancy constraints; dropping these constraints, and allowing overlaps that actual bundles cannot have, gives an upper bound for the paths of actual bundles. The factorial count is explained in \cref{app:bundles}: distinct witnessing roles are filled by distinct particles, so that the Mecke formula applies to the count. The result, \cref{lem:bundle-bound}, is
\begin{equation}\label{eq:bundle-paths}
 \Ee W_n(z_0)\le C_*e_{\mathrm{end}}^2(C_*b_{\mathrm{int}})^{n-1},\qquad n\ge1 ,
\end{equation}
where $W_n(z_0)$ dominates the number of witnessed simple paths of $n$ edges starting from a bundle anchored at $z_0$, and the endpoint and internal coefficients $e_{\mathrm{end}}$ and $b_{\mathrm{int}}$ are given in \cref{lem:bundle-bound}.

For a vacant set $D$ of $k$ cells, the enclosing cube has volume $\delta^d(2k+1)^d$ and the vacancy probability is $q^k$, and no restriction is placed on the paths. In the notation of \cref{lem:bundle-bound} this gives $m_{s,j}=x(2k+1)^dM_j$. There are at most $D_d^k$ such shapes with a given anchor, and $(2k+1)^d\le(2k+1)^{2d}\le4^d(1+k)^{2d}$, so the contribution of vacant sets to $b_{\mathrm{int}}$ is at most
\begin{equation}\label{eq:hole-contribution}
 \sum_{k\ge1}(D_dq)^k\bigl(x(2k+1)^dM_2+x^2(2k+1)^{2d}M_1^2\bigr)\le C\,(x+x^2)\sum_{k\ge1}(D_dq)^k(1+k)^{2d},
\end{equation}
with $C=4^d(M_1^2+M_2)$. In part~(a) a bad cell has $|E_s|=\delta^d$, $v_s=1$ and paths restricted to bad ones, so $m_{s,j}=x\,\Ee[\1_{\mathrm{bad}}w^j]$, and the bad cells contribute
\begin{equation}\label{eq:bad-contribution}
 x\,\Ee\bigl[\1_{\mathrm{bad}}\,w^2\bigr]+x^2\bigl(\Ee[\1_{\mathrm{bad}}\,w]\bigr)^2 .
\end{equation}
The corresponding contributions to $e_{\mathrm{end}}$ are bounded in the same way.

\subsection{Proof of Theorem~\ref{thm:geometry}}\label{sec:geometry-proof}

The constants are chosen in the following order. The parameters $r_-$, $\eta$ and $\delta$ of \cref{sec:cells} depend only on $d$ and $r$, and they determine $C_*$ and $D_d$. Next, $H=r^2$ bounds the window lengths and fixes the moments below. Then $x_*$, and with it $\lambda_*$, depends only on $d$ and $r$. Finally, for each $\lambda\ge\lambda_*$, the window length $h_0$ depends on $\lambda$, while $h_1=H/2$.

For windows of length $h\le H$ the moments $M_1,M_2$ are bounded by their values at $h=H$. If $p(h)\ge1/2$, both vacancy probabilities are at most $e^{-x/4}$. Since the right-hand side of \eqref{eq:hole-contribution} with $q=e^{-x/4}$ decays exponentially in $x$, we can choose $x_*$ so large that for every $x\ge x_*$: the occupied cells percolate when $q\le e^{-x/4}$, $D_de^{-x/4}<1$, and $C_*$ times the right-hand side of \eqref{eq:hole-contribution} is less than $1/2$. Set $\lambda_*=x_*/\delta^d$; it depends only on $d$ and $r$. Now fix $\lambda\ge\lambda_*$, so that $x\ge x_*$. For part~(b) take $h=H$. For part~(a) choose $h_0\le H$ so small that $p(h_0)\ge1/2$ and $C_*$ times \eqref{eq:bad-contribution} is less than $1/2$; this is possible because $\Pp(\text{bad})\to0$ as $h\to0$ and $w^2$ at $h=H$ is integrable. Then $C_*b_{\mathrm{int}}<1$ in both constructions.

By \eqref{eq:bundle-paths}, $\Pp(W_n(z_0)\ge1)\to0$ as $n\to\infty$ for every anchor $z_0$. Since there are countably many anchors, almost surely no bundle is the start of simple paths of every length, and every component of $G_{[T,T+h]}\setminus\cC$, respectively of $G_{[T,T+h]}\setminus S$, lies in a finite union of finite bundles.

For part~(a), apply this to the windows $J_k=[kh_0,(k+1)h_0]$: by \cref{lem:stationarity} the population at time $kh_0$, with its future paths, has the same law as at time zero, and $S_k$ is the set $S$ constructed at time $kh_0$. For part~(b), apply it to the windows $[jH/2,jH/2+H]$, $j\ge0$, with the same set $\cC$ and the same anchors at time zero. Every interval $[s,s+h_1]$ with $h_1=H/2$ lies in one of these windows, and $G_{[s,s+h_1]}$ is a subgraph of the window contact graph of the larger window; hence every component of $G_{[s,s+h_1]}\setminus\cC$ is finite, simultaneously for all real $s\ge0$. The sets $\cC$ and $S_k$ are determined by the uncoloured positions and paths, and membership and component tests are measurable through countably many finite paths. The window lengths $h_0,h_1$ depend only on $d$, $r$ and $\lambda$. \qed

\subsection{Deleting a finite set from the backbone}\label{sec:erasure}

\begin{lemma}[Finite erasure]\label{lem:erasure}
Let $J$ be a bounded window on which $G_J$ is locally finite. Let $S$ be the vertex set of an infinite connected graph of edges persistent on $J$, such that every component of $G_J\setminus S$ is finite. For a finite set $E$ of particles, let $S^E$ be the union of all infinite components of the graph of persistent edges induced on $S\setminus E$. Then $S\setminus S^E$ is finite, and every component of $G_J\setminus S^E$ is finite.
\end{lemma}

\begin{proof}
If $E\cap S=\varnothing$, then $S^E=S$. Otherwise every component of the persistent graph on $S\setminus E$ contains a persistent neighbour of $E\cap S$, and there are finitely many of these, so there are finitely many components. The finite ones, together with $E\cap S$, form a finite set. Adding this finite set to $G_J\setminus S$ joins only finitely many of its finite components to each added vertex, by local finiteness. The set $S^E$ may be disconnected, but each of its vertices lies in an infinite connected graph of persistent edges.
\end{proof}

\subsection{Transfer to times computed by finite epidemics}\label{sec:transfer}

A probability-one property of the Poisson population at deterministic times does not automatically hold at random times chosen by the epidemic. The following lemma transfers it to times computed from finitely many whole particles, provided those particles are erased. A \emph{time function} of size $m$ is a measurable map $\mathsf T$ from the packet of the root and $m$ further packets, each consisting of an initial position, a Brownian path and a clock, to $[0,\infty)$. In \cref{sec:construction} it is the infection time of one of the $m$ particles in the epidemic restricted to these particles and the root.

\begin{lemma}[Transfer to finitely determined times]\label{lem:transfer}
Let $\mathcal E$ be a measurable property of a configuration of initial positions and Brownian paths that holds with probability one for the Poisson particles, without the root. Fix a countable family of time functions. Almost surely the following holds simultaneously for every time function $\mathsf T$ in the family and every tuple $(i_1,\ldots,i_m)$ of distinct Poisson particles: if $\mathsf t=\mathsf T(\text{root},i_1,\ldots,i_m)$, then the Poisson particles other than $i_1,\ldots,i_m$, with positions $X_j(\mathsf t)$ and future paths $X_j(\mathsf t+\cdot)-X_j(\mathsf t)$, have property $\mathcal E$.
\end{lemma}

\begin{proof}
Restrict the initial positions of the selected particles to bounded boxes and fix the size $m$ and the time function. By the multivariate Mecke formula~\cite[Theorem~4.4]{LastPenrose}, the expected number of tuples for which the residual configuration at time $\mathsf t$ violates $\mathcal E$ equals an integral, over inserted packets and the root, of the probability that the original Poisson process, observed at the time computed from the inserted packets, violates $\mathcal E$. For fixed inserted packets that time is deterministic, and by \cref{lem:stationarity} the Poisson particles at a deterministic time, with their future increments, have their original law. The integrand therefore vanishes, and so does the expected number of violating tuples. Countable unions over boxes, sizes and time functions complete the proof. The argument uses only that the time function depends on the erased packets and the root; it makes no assertion about the conditional law of the residual population given the tuple actually selected.
\end{proof}

\section{Through and after the first infinite outbreak}\label{sec:outbreak}

Let $\lo$, $\up$ and $\tau'$ be as in \cref{sec:limits}. The attainment lemma of \cref{sec:attainment} holds for every $\lambda>0$ and $\alpha\in[0,\infty)$; the high-density assumption $\lambda\ge\lambda_*$ is used from \cref{sec:construction} on, to show that the strict past is finite.

\subsection{Attainment}\label{sec:attainment}

When the strict past is finite, the first infinite sublevel of the lower limits is attained. For a finite set $F$ with infection times $p_i$, $i\in F$, call $j\in F$ \emph{live at $t$} if it is infectious at time $t$ under $p$.

\begin{lemma}[Attainment from a finite strict past]\label{lem:attainment}
Let $\lambda>0$ and $\alpha\in[0,\infty)$. On the event of \cref{lem:lower-limits}, suppose that $\tau'<\infty$ and that $\{i:\lo_i<\tau'\}$ is finite. Let $F=\{i:\lo_i<\tau'\}$ if $\tau'>0$ and $F=\{0\}$ if $\tau'=0$, with infection times $\lo_i$, $i\in F$. Let $K$ consist of $F$ together with all particles reached at time $\tau'$ by a finite chain of contacts $j\sim_{\tau'}k_1\sim_{\tau'}\cdots\sim_{\tau'}k_n$ from a particle $j\in F$ live at $\tau'$ through particles $k_1,\ldots,k_n\notin F$. Then:
\begin{enumerate}[label=\textup{(\alph*)}]
\item $F$ is a finite prefix at $\tau'$, and for each $k\in K\setminus F$ and each such chain to $k$, the corresponding terminal extension $F_k$ is a finite prefix at $\tau'$;
\item in every finite $D\supseteq F$, the particles $i$ with $\sigma_i(D)\le\tau'$ belong to $K$;
\item every $k\in K\setminus F$ has $\lo_k=\up_k=\tau'$ and is certified;
\item $K\setminus F$ is infinite.
\end{enumerate}
\end{lemma}

\begin{proof}
(a) For $\tau'=0$ the conditions of a prefix at $0$ hold trivially. For $\tau'>0$, (P1) follows from \cref{lem:lower-limits}(i). For (P2) let $t<\tau'$, $j\in F$ live at $t$ and $j\sim_t i$. Then $\up_j=\lo_j\le t$ by \cref{lem:lower-limits}(ii), and mixed closure gives $\lo_i\le\up_i\le t<\tau'$, so $i\in F$. Terminal extensions of prefixes are prefixes (\cref{sec:prefix}).

(b) Let $D\supseteq F$ be finite and $\sigma_i(D)\le\tau'$. By \cref{lem:prefix}, $\sigma=\lo$ on $F$ and $\sigma_i(D)\ge\tau'$ off $F$. If $i\notin F$, then $\sigma_i(D)=\tau'$. Follow a transmission chain of $\sigma(D)$ to $(i,\tau')$, and let $j$ be its last particle in $F$. All later particles lie outside $F$, have infection times in $D$ at least $\tau'$, and are reached at times at most $\tau'$; so they are infected at $\tau'$, and all later steps occur at time $\tau'$. The particle $j$ transmits at time $\tau'$, so it is infectious then in $\sigma(D)$, and since $\sigma_j(D)=\lo_j$ it is live at $\tau'$. Hence $i\in K$.

(c) Let $k\in K\setminus F$ with prefix $F_k$ as in~(a). For every $n$ with $C_n\supseteq F_k$, \cref{lem:prefix} gives $\sigma_k(C_n)=\tau'$. So $\lo_k=\up_k=\tau'$, and the chain defining $F_k$, preceded by a certifying chain of its starting particle, certifies $k$.

(d) Suppose $K$ is finite. Assign the infection times $\lo_i$ on $F$ and $\tau'$ on $K\setminus F$. By local finiteness, the set $N$ of particles outside $K$ adjacent to $K$ in $G_{[\tau',\tau'+1]}$ is finite. No particle of $N$ is in contact at time $\tau'$ with a particle of $K$ live at $\tau'$, since such a particle would belong to $K$ by the definition of $K$. By continuity there is $\varepsilon\in(0,1)$ such that no particle of $N$ is in contact with a particle of $K$ live at $\tau'$ during $[\tau',\tau'+\varepsilon]$. A particle of $K$ infectious at some $t\in[\tau',\tau'+\varepsilon)$ is live at $\tau'$, because all of $K$ is infected by $\tau'$. Hence $K$, with these infection times, is a finite prefix at $\tau'+\varepsilon$: (P1) holds by~(a), and (P2) holds before $\tau'$ by~(a) and on $[\tau',\tau'+\varepsilon)$ because the only possible contacts of live particles of $K$ outside $K$ are with $N$. By \cref{lem:prefix}, $\sigma_i(C_n)\ge\tau'+\varepsilon$ for all $i\notin K$ and all $n$ with $C_n\supseteq K$, so $\lo_i\ge\tau'+\varepsilon$ for $i\notin K$. The sublevel at $\tau'+\varepsilon/2$ is then contained in $K$, hence finite, which contradicts the definition of $\tau'$.
\end{proof}

\subsection{The construction}\label{sec:construction}

\begin{theorem}[Construction at high density]\label{thm:construction}
Let $\lambda\ge\lambda_*$ and $\alpha\in[0,\infty)$. Almost surely there is a causal history $\sigma$ with the following properties.
\begin{enumerate}[label=\textup{(\alph*)}]
\item For every finite set $A$ and every $T\in[0,\infty)$ there is a determining set $F\supseteq A\cup\{0\}$.
\item $L_i=U_i=\sigma_i$ for every $i$; in particular $\sigma=\lo=\up$.
\item Either every sublevel $\{i:\sigma_i\le t\}$, $t<\infty$, is finite, or $\tau<\infty$, $\{i:\sigma_i<\tau\}$ is finite and $\{i:\sigma_i=\tau\}$ is infinite.
\item If $\tau<\infty$, then with $K=\{i:\sigma_i\le\tau\}$, for every real $s\ge\tau$ every component of $G_{[s,s+h_1]}\setminus K$ is finite.
\end{enumerate}
\end{theorem}

\begin{proof}
We work on the intersection of the local-finiteness event, the event of \cref{lem:lower-limits}, the event of \cref{thm:geometry}, and the event of \cref{lem:transfer} for the following data. The property $\mathcal E$ is the countable form of \cref{thm:geometry}(b) proved in \cref{sec:geometry-proof}: the contact graph at time zero has a unique infinite component $\cC$, and for every integer $j\ge0$ every component of $G_{[jH/2,jH/2+H]}\setminus\cC$ is finite. It is measurable, since in a locally finite graph the existence, uniqueness and membership of an infinite component and the finiteness of components are countable conditions on finite paths, and each edge is a contact test on a compact interval. It implies that every component of $G_{[s,s+h_1]}\setminus\cC$ is finite for every real $s\ge0$, since every interval of length $h_1=H/2$ lies in one of the windows. The time functions are indexed by a size $m$ and an index $\ell\le m$: the time function returns the infection time of the $\ell$th particle of the tuple in the epidemic restricted to the root and the tuple, or zero if that particle is not infected. These are Borel functions of finitely many packets, by the contact tests of \cref{sec:population}.

The proof has two main steps beyond \cref{lem:attainment}. The first shows that the strict past is finite: on the window of \cref{thm:geometry}(a) containing $\tau'$, the persistent backbone, with the finitely many particles infected by the start of the window removed, cannot be infected before $\tau'$, and every earlier infection is confined to finitely many finite components off it. The second transfers \cref{thm:geometry}(b) to the time $\tau'$ by \cref{lem:transfer} and shows that the infinite component it provides lies in the set of particles infected by $\tau'$.

\emph{The case $\tau'=\infty$.} By \cref{cor:prefix-before}, for every $a$ the set $F_a=\{i:\lo_i\le a\}$ with the times $\lo$ is a finite prefix at $a$. We argue as in Steps~3 and~4 of the proof of \cref{thm:subcritical}, with $p^a=\lo$ on $F_a$ for all $a$. Let $\sigma=\lo$. If $j$ is infectious at time $t$ and $j\sim_t i$, then (P2) for any $a>t$ gives $\lo_i\le t$; certification is \cref{lem:lower-limits}(i). So $\sigma$ is causal. For $A$ and $T$, the set $F_a\cup A$ with $a>T$ is a determining set, by \cref{lem:prefix}, and every sublevel is finite.

\emph{Claim 1 (finite strict past). If $\tau'<\infty$, then $\{i:\lo_i<\tau'\}$ is finite.} If $\tau'=0$ the strict past is empty. Let $0<\tau'<\infty$, and let $q=kh_0$ be the grid time with $q<\tau'\le q+h_0$, $J=[q,q+h_0]$, and $S=S_k$ as in \cref{thm:geometry}(a). The set $E=\{i:\lo_i\le q\}$ is finite, since $q<\tau'$. Let $S^E$ be as in \cref{lem:erasure}; then every component of $G_J\setminus S^E$ is finite.

First, no particle of $S^E$ has lower limit less than $\tau'$. Suppose otherwise, and consider an infinite component of the persistent graph on $S\setminus E$ containing such a particle $v$. Its particles with lower limits at most $\lo_v$ form a finite set, so there is a smallest lower limit $m<\tau'$ in the component, attained at some particle $v_*$; and $m>q$, since the component avoids $E$. By \cref{lem:lower-limits}, $v_*$ is certified and $\up_{v_*}=m$. Let $v'$ be a neighbour of $v_*$ along a persistent edge. The two are in contact at time $m\in J$, and $v_*$ is infectious at $m$, so mixed closure gives $\lo_{v'}\le\up_{v'}\le m$, hence $\lo_{v'}=m$ by minimality, and a certifying chain of $v_*$ followed by the contact certifies $v'$. By induction along finite paths, every particle of the infinite component has lower limit $m<\tau'$, contradicting the finiteness of the sublevel at $m$.

Second, let $q<\lo_i<\tau'$. Cut a certifying chain of $i$ at time $q$: some particle $j$ of the chain is infectious at $q$, so $\lo_j\le q$ and $j\in E$. Every later particle of the chain has lower limit at most $\lo_i<\tau'$, so it is not in $S^E$, and consecutive particles are in contact at times in $[q,\lo_i]\subseteq J$. The remaining part of the chain therefore stays in the component of $G_J\setminus S^E$ containing $j$. These components are finite, and only finitely many of them meet the finite set $E$. Hence $\{i:\lo_i<\tau'\}$ is finite, which proves Claim~1.

\emph{The outbreak.} Suppose $\tau'<\infty$, and let $F$ and $K$ be as in \cref{lem:attainment}, which applies by Claim~1. Then $K\setminus F$ is infinite, its particles have $\lo=\up=\tau'$ and are certified, and in every finite $D\supseteq F$ only particles of $K$ are infected by time $\tau'$.

\emph{Claim 2 (localization after the outbreak). For every real $s\ge\tau'$, every component of $G_{[s,s+h_1]}\setminus K$ is finite.} Choose $k\in K\setminus F$ and a chain of contacts at time $\tau'$ from a live particle of $F$ to $k$, and let $D_*$ be the finite set consisting of $F$ and the particles of this chain. By \cref{lem:attainment}(a) and \cref{lem:prefix}, $\sigma_k(D_*)=\tau'$, so $\tau'$ is the value of one of the time functions on the root and the tuple $D_*\setminus\{0\}$. By \cref{lem:transfer}, the Poisson particles outside $D_*$, at time $\tau'$, have a unique infinite contact component $\cC_*$, and every component of their graph $G_{[s,s+h_1]}$ with $\cC_*$ removed is finite, for every real $s\ge\tau'$.

We show $\cC_*\subseteq K$. Consider the contact graph at time $\tau'$ on the particles of $F$ live at $\tau'$ together with $K\setminus F$. Every particle of $K\setminus F$ is joined in it to one of the finitely many live particles of $F$, so it has an infinite component. This graph is locally finite, so deleting the finite set $D_*$ leaves an infinite connected piece, which consists of particles of $K\setminus F$ outside $D_*$ and therefore lies in $\cC_*$. Any particle joined to this piece at time $\tau'$ by a path through particles outside $D_*\supseteq F$ is reached from a live particle of $F$ by a chain of contacts at time $\tau'$ through particles outside $F$, and so belongs to $K$. Hence $\cC_*\subseteq K$. Since $D_*\subseteq K$, every particle outside $K$ lies outside $D_*\cup\cC_*$, and $G_{[s,s+h_1]}\setminus K$ is a subgraph of the graph considered above. This proves Claim~2: for every real $s\ge\tau'$,
\begin{equation}\label{eq:windows}
 \text{every component of } G_{[s,s+h_1]}\setminus K \text{ is finite.}
\end{equation}
Each such component has finitely many neighbours in $K$, by local finiteness.

\emph{The history through $\tau'$.} Set $\sigma_i=\lo_i$ for $i\in F$ and $\sigma_i=\tau'$ for $i\in K\setminus F$. Before $\tau'$ this assignment satisfies the transmission rule by (P2) for $F$, and at time $\tau'$ a particle of $K$ live at $\tau'$ is in contact only with particles of $K$, by the definition of $K$. Every particle of $K$ is reached by a transmission chain. Each particle has a determining set through $\tau'$, that is, a finite set such that every finite subpopulation containing it reproduces the status trajectory of the particle on $[0,\tau']$: the prefix $F$ for particles of $F$, the terminal extension $F_k$ for $k\in K\setminus F$, and $F\cup\{i\}$ for $i\notin K$, which is not infected by time $\tau'$ by \cref{lem:attainment}(b). A set that fixes the infection time of a particle fixes its whole infectious interval, because removal is decided by the particle's own clock.

\emph{Window induction.} Let $a=\tau'+jh_1$ and $f=a+h_1$, $j\ge0$, and suppose that $\sigma$ has been defined on $[0,a]$, that is, for each particle we know whether $\sigma_i\le a$ and, if so, its value, in such a way that the transmission rule holds at all times up to $a$, every infection is reached by a transmission chain, and every particle has a determining set through $a$. Let $Q$ be a component of $G_{[a,f]}\setminus K$ and $P$ its finite set of neighbours in $K$. The infectious intervals of the particles of $P$ are known, since they were infected by $\tau'$. Run the local epidemic of \cref{sec:boundary} on $Q$ during $[a,f]$, with the states at time $a$ and the infectious intervals of $P$ as boundary data, and let it define $\sigma$ on $Q$ through $f$. Distinct components have no contacts during $[a,f]$, and particles of $K$ are already infected, so the transmission rule holds up to time $f$. Every new infection is reached by a local chain starting at time $a$ from a particle of $Q$ infectious at $a$ or by a passage from a particle of $P$; preceded by a transmission chain of that particle and a wait, it becomes a transmission chain. For a determining set through $f$ of the particles of $Q$, take the union of the determining sets through $a$ of the particles of $Q\cup P$, together with $Q\cup P$. In every finite $D$ containing it, $\sigma(D)$ has the same status trajectories on $Q$ through $a$ and the same infectious intervals on $P$ during $[a,f]$ as $\sigma$, so \cref{lem:window} shows that $\sigma(D)$ agrees with the local epidemic on $Q$ through $f$. Finitely many windows reach any finite horizon, so $\sigma$ is a causal history, and for $A$ and $T$ the union of the determining sets through a time $a\ge T$ of the particles of $A$ is a determining set for $A$ and $T$. This proves~(a), and~(d) is \eqref{eq:windows}.

\emph{Identification.} If $\sigma_i<\infty$, a determining set for $\{i\}$ and a horizon $T>\sigma_i$ fixes $\sigma_i(D)=\sigma_i$ for every finite $D$ containing it. If $\sigma_i=\infty$, then for every $T$ the infection times $\sigma_i(D)$ exceed $T$ for all $D$ containing a determining set. Hence $L_i=U_i=\sigma_i$, and in particular $\sigma=\lo=\up$, which is~(b). Consequently $\tau=\tau'$, and~(c) follows from the finiteness of the strict past and \cref{lem:attainment}(d), since $K=\{i:\sigma_i\le\tau\}$.
\end{proof}

\subsection{Uniqueness}\label{sec:uniqueness}

\begin{theorem}[Pathwise uniqueness]\label{thm:uniqueness}
On the event of \cref{thm:construction}, every causal history on $\N_0$ equals $\sigma$.
\end{theorem}

\begin{proof}
Let $c$ be a causal history. If all sublevels of $\sigma$ are finite, then for every $a$ the set $\{i:\sigma_i\le a\}$ with the times $\sigma$ is a finite prefix at $a$, and \cref{lem:prefix} gives $c=\sigma$ on it and $c\ge a$ elsewhere; letting $a\to\infty$ gives $c=\sigma$. Otherwise, \cref{lem:prefix} applied to the prefix $F$ and to each terminal extension $F_k$ of \cref{lem:attainment} gives $c=\sigma$ on $K$ and $c_i\ge\tau$ for $i\notin K$. A particle $i\notin K$ with $c_i=\tau$ would be reached by a transmission chain of $c$ whose last particle in $F$ is live at $\tau$ and whose remaining steps occur at time $\tau$ through particles outside $F$, which would put $i$ in $K$. So $c$ and $\sigma$ have the same status trajectories on $[0,\tau]$, also when $\tau=0$, and the same infectious intervals on $K$ for all time. On each window $[\tau+jh_1,\tau+(j+1)h_1]$, \cref{lem:window} applied to each component $Q$ of $G\setminus K$, with its neighbours in $K$ and their boundary data, which are the same under $c$ and $\sigma$ since $c=\sigma$ on $K$, identifies the status trajectories of $c$ on $Q$ through the end of the window, by induction on $j$.
\end{proof}

\subsection{Proofs of Theorem~\ref{thm:wellposed} and Theorem~\ref{thm:outbreak}(a),(b)}\label{sec:proof-main}

\begin{proof}[Proof of \cref{thm:wellposed}]
Below the Gilbert threshold, existence, uniqueness and determining sets are \cref{thm:subcritical}; for $\lambda\ge\lambda_*$ they are \cref{thm:construction,thm:uniqueness}. In both regimes the particles with $\sigma_i=0$ form the initial contact component of the root, by \cref{lem:finite-epidemic}(b). For part~(c), let $F$ be a determining set for $\{i\}$ and a horizon $T$. If $\sigma_i<\infty$ and $T>\sigma_i$, then $\sigma_i(D)=\sigma_i$ for every finite $D\supseteq F$; if $\sigma_i=\infty$, then $\sigma_i(D)>T$ for every such $D$, for every $T$. This gives \eqref{eq:envelopes}, and the statement about sequences follows because every sequence that eventually contains each finite set eventually contains $F$.
\end{proof}

\begin{proof}[Proof of \cref{thm:outbreak}(a),(b)]
Part~(a) is \cref{thm:construction}(c). Part~(b) is \cref{thm:construction}(d) together with local finiteness, which bounds the number of neighbours in $K$ of each finite component.
\end{proof}

\section{Restarts and the strong Markov property}\label{sec:markov}

In this section we prove \cref{thm:markov}, \cref{thm:outbreak}(c) and \cref{cor:temporal}. The restarts of \cref{sec:main-markov} are deterministic objects once a closed state and its driving data are fixed. We first give deterministic conditions under which a restart is unique and finitely determined, and under which these conditions survive a cut at any real time. Probability enters only afterwards, through the independence of future increments.

\subsection{Deterministic restarts}\label{sec:restart-structure}

Fix a closed state $x=((y_i,e_i))_{i\in\N_0}$ and \emph{driving data} $w=(W_i,Q_i)_{i\in\N_0}$, where each $W_i$ is a continuous path with $W_i(0)=0$ and each $Q_i$ is a \emph{valid clock}: a subset of $(0,\infty)$ with $\#(Q_i\cap(0,T])<\infty$ for every finite $T$. Particle $i$ moves as $y_i+W_i(t)$, and $\rho_i(s)$ is its first ring strictly after $s$; for a valid clock, $\rho_i(s)>s$ for every $s\ge0$, including $s=0$. (A set such as $\{1/n:n\ge1\}$ is locally finite in $(0,\infty)$ but has no first ring, and is excluded.) Let $I_0$ and $R_0$ be the sets of initially infectious and initially removed particles, and $K_0=I_0\cup R_0$. Window contact graphs are formed from all particles, including the removed ones. Causal restarts on a population and seeded prefixes are as in \cref{sec:seeded}; a causal restart from $x$ is a causal restart on $\N_0$.

For a finite set $D$ of particles, the \emph{finite restart} $p(D)$ runs the chronological rule of \cref{sec:finite} on $D$, with the particles of $I_0\cap D$ infectious from time zero until their first ring, and the particles of $R_0$ excluded from transmission and infection. As in \cref{lem:finite-epidemic}(a), $p(D)$ is contact-complete within $D$ for eligible receivers, and each of its infections is reached by a chain that starts at time zero from a particle of $I_0\cap D$; if $I_0\subseteq D$ it is a causal restart on $D$. A finite restriction of a closed state is not, in general, an epidemic started by a single root: it may have many initially infectious and removed particles, and the comparisons of \cref{sec:comparison} are used in the forms of \cref{sec:seeded}. Since the state is closed, no restart, finite or not, has new infections at time zero: a chain at time zero from an initially infectious particle would have to pass from an initially infectious particle to a susceptible one in contact with it.

\begin{lemma}[Deterministic restart structure]\label{lem:restart-structure}
Let $x$ be closed and $w$ driving data as above, and suppose that every particle has finite degree in $G_{[0,n]}$ for every integer $n\ge1$. Let $p$ be a causal restart from $x$ with the driving data $w$, and suppose that at least one of the following holds.
\begin{enumerate}[label=\textup{(\Alph*)}]
\item $K_0$ is finite, and $\{i:p_i\le t\}$ is finite for every $t<\infty$.
\item There is $h>0$ such that, for every real $s\ge0$, every component of $G_{[s,s+h]}\setminus K_0$ is finite.
\item $K_0$ is finite; the time $\theta=\inf\{t:\#\{i:p_i\le t\}=\infty\}$ is finite, $\{i:p_i<\theta\}$ is finite and $\{i:p_i=\theta\}$ is infinite; and, with $K=R_0\cup\{i:p_i\le\theta\}$, there is $h>0$ such that, for every real $s\ge\theta$, every component of $G_{[s,s+h]}\setminus K$ is finite.
\end{enumerate}
Then $p$ is the unique causal restart from $x$ with the driving data $w$. For every finite set $A$ and every $T<\infty$ there is a finite set $F$ such that every finite restart $p(D)$ with $D\supseteq F$ gives the particles of $A$ the same status trajectories on $[0,T]$ as $p$; in particular $p_i=\liminf_np_i(C_n)$ for every $i$. Moreover, for every real $s\ge0$, the continuation of $p$ after $s$ is a causal restart from the state of $p$ at time $s$, with the Brownian increments after $s$ and the rings strictly after $s$, and it satisfies at least one of \textup{(A)--(C)}.
\end{lemma}

\begin{proof}
In each case we show that every particle has, for every horizon $t$, a finite set $F$ such that all causal restarts from $x$ and all finite restarts $p(D)$ with $D\supseteq F$ give it the status trajectory of $p$ on $[0,t]$; we call $F$ a \emph{determining set for the particle through $t$}. This gives uniqueness and the determination statement, and the lower limit along $C_n$ follows. Particles of $R_0$ are removed throughout in every restart, so only eligible particles need to be considered.

\emph{Case~(A).} For $a>0$ let $F_a=I_0\cup\{i\text{ eligible}:p_i<a\}$, a finite set, with the infection times $p_i$. It is a seeded prefix at $a$: (S1) is the causality of $p$, and (S2) is its contact-completeness, since an eligible particle contacted before $a$ by an infectious particle is infected before $a$. A finite restart $p(D)$ with $D\supseteq F_a$ contains $I_0$ and is a causal restart on $D$. By \cref{lem:seeded-prefix}, every causal restart from $x$ and every such $p(D)$ agrees with $p$ on $F_a$ and has no other infections before $a$. For $T<a$ and a finite set $A$, the set $F_a\cup A$ is therefore a determining set for $A$ through $T$, and letting $a\to\infty$ gives uniqueness.

\emph{Case~(B).} The infectious periods of the particles of $K_0$ are fixed by the state and the driving data: a particle of $I_0$ is infectious on $[0,\rho_i(0))$, and a particle of $R_0$ never. No restart has new infections at time zero, so the status trajectories on $[0,0]$ of all particles agree in all restarts. We proceed by induction over the windows $J_k=[kh,(k+1)h]$. Each component $Q$ of $G_{J_k}\setminus K_0$ is finite, and every particle outside $Q$ adjacent to $Q$ in $G_{J_k}$ lies in $K_0$; by finite degree these particles form a finite set $P$. Their boundary data $B_j=J_k\cap[0,\rho_j(0))$ for $j\in I_0$ and $B_j=\varnothing$ for $j\in R_0$ are the same in all restarts. Suppose that each particle of $Q$ has a determining set through $kh$, and let $D$ contain $Q\cup P$ and these sets. The particles of $Q$ are eligible, so $p$ and $p(D)$, or $p$ and any causal restart, satisfy~(i)--(iii) of \cref{lem:window} on $Q$ during $J_k$, by the last paragraph of \cref{sec:seeded}, and therefore agree on $Q$ through $(k+1)h$. Hence the union of $Q\cup P$ with the determining sets through $kh$ of the particles of $Q$ is a determining set through $(k+1)h$ for every particle of $Q$. Since the components of $G_{J_k}\setminus K_0$ cover all eligible particles outside $K_0$, finitely many windows reach any horizon.

\emph{Case~(C).} Let $F=I_0\cup\{i\text{ eligible}:p_i<\theta\}$, with the times $p$; it is a seeded prefix at $\theta$, by the argument of case~(A). Note that $\theta>0$: there are no new infections at time zero, so $\{i:p_i=0\}=I_0$ is finite. We give determining sets through the closed horizon $\theta$. Let $c$ be a causal restart from $x$, or a finite restart on a set $D$ containing the set named below; in both cases \cref{lem:seeded-prefix} gives $c=p$ on $F$ and $c_i\ge\theta$ for eligible $i\notin F$.
\begin{itemize}
\item For $i\in F$, the set $F$ determines the status trajectory of $i$ on $[0,\theta]$.
\item Let $k$ be eligible with $p_k=\theta$. Follow a chain in $p$ that reaches $k$ at time $\theta$, starting at time zero from a particle of $I_0$, and let $j$ be its last particle in $F$. The later particles are eligible and outside $F$, so they have $p\ge\theta$, and they are reached by time $\theta$; hence they are infected at $\theta$, and the remaining steps are contacts at time $\theta$ from $j$, which is infectious at $\theta$. The corresponding terminal extension $F_k$ of $F$ is a seeded prefix at $\theta$, and \cref{lem:seeded-prefix} gives $c_k=\theta$ whenever the population of $c$ contains $F_k$. So $F_k$ determines the status trajectory of $k$ on $[0,\theta]$.
\item Let $i$ be eligible with $p_i>\theta$, that is, $i\notin K$. Take the set $F\cup\{i\}$. Suppose $c_i=\theta$. A chain of $c$ reaching $i$ at time $\theta$ has a last particle $j$ in $F$, which is infectious at $\theta$ under $c$ and hence under $p$; the remaining particles $k_1,\ldots,k_n=i$ are eligible, outside $F$, and infected at $\theta$ under $c$, and they are joined by contacts at time $\theta$. Completeness of $p$ along this chain gives $p_{k_1}\le\theta$, hence $p_{k_1}=\theta$, so $k_1$ is infectious at $\theta$ under $p$; by induction $p_i=\theta$, a contradiction. Hence $c_i>\theta$, and $F\cup\{i\}$ determines that $i$ is susceptible throughout $[0,\theta]$.
\end{itemize}
Thus every particle has a determining set through $\theta$, and in particular the infectious periods $[p_j,\rho_j(p_j))$ of the particles $j\in K$ are the same in all restarts whose population contains their determining sets through $\theta$. From $\theta$ on, the window induction of case~(B) applies with $K$ in place of $K_0$, with the windows $J'_k=[\theta+kh,\theta+(k+1)h]$, the boundary data $B_j=J'_k\cap[p_j,\rho_j(p_j))$ for $j\in K$, and the determining sets through $\theta$ as the induction base. At each window the union is taken over the determining sets of all particles of $Q\cup P$, including the sets $F_j$ of boundary particles $j\in K$ with $p_j=\theta$, as in the proof of \cref{thm:construction}.

\emph{Cuts.} Let $s\ge0$. Every finite $p_i>s$ is reached by a chain from a particle of $I_0$ at time zero. Some particle of the chain is infectious at time $s$: either the chain waits at a particle throughout an interval containing $s$, or it makes a passage at time $s$, both of whose particles are then infectious. Choosing the last such particle along the chain, the part of the chain after it is a chain from a particle infectious at $s$, after the shift by $s$. Contact-completeness is inherited. A particle infectious at time $s$ is removed at its first ring strictly after $s$, which is the first ring of the shifted clock; particles removed by time $s$ remain removed. The shifted clocks are again valid. Hence the continuation is a causal restart, and the state at time $s$ is closed by contact-completeness. Window contact graphs of the shifted data are window contact graphs of the original data, so degrees remain finite. In case~(A), the new set of initially infectious or removed particles is contained in $\{i:p_i\le s\}\cup R_0$, which is finite, and sublevels remain finite. In case~(B), the new set contains $K_0$, so the components outside it on later windows are subgraphs of finite components. In case~(C), suppose first $s<\theta$. The new set of initially infectious or removed particles is contained in $\{i:p_i\le s\}\cup R_0$ and is finite. The first infinite sublevel of the continuation is at $\theta-s$, with the infinite cohort $\{i:p_i=\theta\}$, and its strict past is finite; it need not be the same set as before, since particles removed by time $s$ now have relative infection time $\infty$. The terminal set is unchanged: the new initially removed particles are those of $R_0$ and those infected and removed by time $s$, which have $p<\theta$, so the new set $K$ equals $R_0\cup\{i:p_i\le\theta\}$. If $s\ge\theta$, the new set of initially infectious or removed particles contains $K$, and~(B) holds.
\end{proof}

\subsection{A Borel test}\label{sec:borel-test}

Let $\mathsf W$ be the set of driving data, that is, the countable product over $i\in\N_0$ of the continuous paths started at zero and the valid clocks of \cref{sec:restart-structure}. A valid clock is coded by the increasing sequence of its points, which is finite or tends to infinity, padded with $\infty$; this makes $\mathsf W$ a standard Borel space. Let $\nu_\alpha$ be the product law of independent standard Brownian motions and rate-$\alpha$ Poisson processes on $(0,\infty)$, the latter empty when $\alpha=0$.

For $(x,w)\in\state\times\mathsf W$, let $p(x,w)$ be the coordinatewise lower limit of the finite restarts $p(C_n)$ from the restrictions of $x$, with $p_i(C_n)=\infty$ when $i\notin C_n$, and let $\mathsf Z_t(x,w)$ be the state at time $t$ obtained from $x$, the driving data $w$ and the infection times $p(x,w)$. A finite restart is computed by finitely many first contact times, next rings and closures at equal times. By the contact tests of \cref{sec:population}, applied to intervals whose endpoints are Borel functions of the data, with strict bounds on removal times exhausted from below and infinite bounds handled separately, these are Borel functions of $(x,w)$. Hence $p(x,w)$ and $\mathsf Z_t(x,w)$ are jointly Borel in $(x,w,t)$.

Let $\mathsf H\subseteq\state\times\mathsf W$ be the set of pairs satisfying the following tests.
\begin{enumerate}[label=\textup{(H\arabic*)}]
\item\label{test:degree} The state $x$ is closed, and every particle has finite degree in $G_{[0,n]}$ for every integer $n\ge1$.
\item The field $p(x,w)$ is a causal restart from $x$.
\item The field $p(x,w)$ satisfies at least one of \textup{(A)--(C)} of \cref{lem:restart-structure}.
\end{enumerate}
In~(A) it suffices to test integer sublevels. In~(B) it suffices to test, for some integer $m\ge1$, the windows $[k/m,(k+2)/m]$, $k\ge0$: every interval of length $1/m$ lies in one of them, and conversely~(B) with $h\ge2/m$ implies the test. In~(C), $\theta$ is the infimum of the rational levels with infinite sublevel; we test finiteness of the strict past and infinitude of the cohort at $\theta$ itself, and then the windows of~(B) translated by $\theta$.

Exact causality is tested through chains, in the form of the witness words of \cref{sec:chains}. For a fixed pattern of waiting and passing steps and a fixed integer bound on the times, the set of admissible times is a compact simplex. On it, the conditions of a chain are closed for fixed data once each strict bound $v<u<\infty$ on an infectious interval is replaced by $v\le u-1/m$, and they depend jointly Borel on the data and the times. By the projection theorem for Borel sets with compact sections~\cite[Theorem~1]{BrownPurves1973}, the existence of such a chain is a Borel condition on the data, and countable unions over patterns, bounds and $m$ test exact causality. The same argument tests contact-completeness, which asks for the absence of a contact with an infectious particle strictly before the infection time of a receiver that is not initially removed. A potential edge on a compact window whose endpoints are Borel functions of the data is tested by the contact test of \cref{sec:population}; this covers the windows $[\theta+k/m,\theta+(k+2)/m]$ in~(C), whose endpoints involve the Borel function $\theta$. Reachability and finiteness of degrees, components and sublevels are countable conditions. Hence $\mathsf H$ is Borel.

On $\mathsf H$, the field $p(x,w)$ satisfies the hypotheses of \cref{lem:restart-structure}. Conversely, let $(x,w)$ satisfy~\ref{test:degree}, and suppose that some causal restart $p$ from $x$ with the driving data $w$ satisfies one of (A)--(C). By \cref{lem:restart-structure}, the finite restarts $p(C_n)$ stabilize to $p$, so $p(x,w)=p$ and $(x,w)\in\mathsf H$. For $(x,w)\in\mathsf H$ and $s\ge0$, the cut part of \cref{lem:restart-structure} and this converse show that the state at time $s$ with the shifted driving data again belongs to $\mathsf H$; the degree condition persists, since each shifted window $[0,n]$ lies in the original window $[0,\lceil s+n\rceil]$.

The degree condition cannot be dropped from the converse. Place infinitely many removed particles in a ball of diameter less than $r$ and no other particles. The restart without infections satisfies~(B), while every particle has infinite degree in every window contact graph.

Define
\begin{equation}\label{eq:stateclass}
 \adm=\bigl\{x\in\state:\nu_\alpha\{w:(x,w)\in\mathsf H\}=1\bigr\},\qquad
 P_tf(x)=\int f\bigl(\mathsf Z_t(x,w)\bigr)\,\nu_\alpha(dw),
\end{equation}
for bounded Borel $f$ on $\state$. By Fubini's theorem $\adm$ is Borel and $P_t$ is a Borel kernel. The class $\adm$ is defined for arbitrary closed states, whether or not they arise from the epidemic.

\subsection{Cuts of the epidemic and the strong Markov property}\label{sec:cuts}

Fix $0<\lambda<\lc$ or $\lambda\ge\lambda_*$, and $\alpha\in[0,\infty)$. On the event of \cref{thm:wellposed}, each infection time $\sigma_i$ is the limit of the infection times $\sigma_i(C_n)$, and these are stopping times of $(\F_t)$, as noted in \cref{sec:population}; so $\sigma_i$ is a stopping time, the filtration being right-continuous. The time $\rho_i(\sigma_i)$ is also a stopping time: the event $\{\rho_i(\sigma_i)\le t\}$ is the union over rational $q<t$ of $\{\sigma_i<q\}\cap\{Q_i\cap(q,t]\neq\varnothing\}$. Positions are continuous and adapted, and each particle changes status at most twice, at stopping times. Hence $(Z_t)$ is adapted and has right-continuous paths with left limits in the product topology, and $Z_S$ is $\F_S$-measurable for every finite stopping time $S$. For $s\ge0$ let $w^{(s)}$ consist of the increments $X_i(s+\cdot)-X_i(s)$ and the shifted rings $\{u-s:u\in Q_i,\ u>s\}$.

\begin{lemma}[Pathwise restart]\label{lem:pathwise-restart}
Almost surely, simultaneously for every real $s\ge0$, the state $Z_s$ is closed, $(Z_s,w^{(s)})\in\mathsf H$, and $Z_{s+t}=\mathsf Z_t(Z_s,w^{(s)})$ for all $t\ge0$.
\end{lemma}

\begin{proof}
At time zero, $Z_0$ records the root and its whole initial contact component as infectious, and the history $\sigma$ is a causal restart from $Z_0$. By the cut part of \cref{lem:restart-structure}, which uses only causality, its continuation after any $s\ge0$ is a causal restart from $Z_s$ with the driving data $w^{(s)}$, and $Z_s$ is closed. It remains to verify one of (A)--(C) for this continuation, and~\ref{test:degree}, which holds on the local-finiteness event. Below the Gilbert threshold, and at high density when $\tau=\infty$, all sublevels of $\sigma$ are finite, so~(A) holds. At high density with $\tau<\infty$: if $s<\tau$, then~(C) holds with $\theta=\tau-s$ and the set $K$ of \cref{thm:outbreak}(b), by \cref{thm:outbreak}(a),(b); if $s\ge\tau$, the particles infectious or removed at time $s$ include $K$, and~(B) holds with $h=h_1$ by \cref{thm:outbreak}(b). By the converse in \cref{sec:borel-test}, $(Z_s,w^{(s)})\in\mathsf H$, and by uniqueness in \cref{lem:restart-structure} the continuation equals the restart computed by $\mathsf Z$.
\end{proof}

\begin{lemma}[Future increments]\label{lem:future}
For every almost surely finite stopping time $S$, the driving data $w^{(S)}$ are independent of $\F_S$ and have law $\nu_\alpha$. The same holds for the restart from a fixed state, with respect to the completed right-continuous filtration generated by its driving data.
\end{lemma}

\begin{proof}
At a deterministic time $s$, the increments after $s$ and the rings after $s$ are independent of the initial positions, the paths up to $s$ and the rings up to $s$, and have law $\nu_\alpha$; this holds for cylinder functions and extends to the completed right-continuous filtration by approaching $s$ from above and testing against bounded past-measurable weights. For a bounded stopping time $S$, approximate it from above by stopping times $S_n\downarrow S$ with finitely many dyadic values. Partitioning on the values of $S_n$ gives the claim at $S_n$, and a bounded $\F_S$-measurable weight is $\F_{S_n}$-measurable. For finitely many coordinates and finitely many times, the increments and ring counts after $S_n$ converge to those after $S$, by continuity of the paths and right-continuity of the counting functions; a ring at time $S$ itself belongs to the past. Bounded continuous test functions and the monotone class theorem give the claim for the product $\sigma$-field. For an almost surely finite $S$, apply this to $S\wedge n$ on $\{S\le n\}$ and let $n\to\infty$.
\end{proof}

\begin{theorem}[Strong Markov restart]\label{thm:strong-markov-restart}
Fix $0<\lambda<\lc$ or $\lambda\ge\lambda_*$, and $\alpha\in[0,\infty)$. At every almost surely finite stopping time $S$, the continuation of the epidemic after $S$ is the unique causal restart from $Z_S$ with the driving data $w^{(S)}$. Almost surely $Z_S\in\adm$, and for every bounded Borel $f$ and $t\ge0$,
\[
 \Ee\bigl[f(Z_{S+t})\mid\F_S\bigr]=P_tf(Z_S)\qquad\text{a.s.}
\]
The kernels preserve $\adm$ and form a Markov semigroup on it, with $P_0(x,\cdot)=\delta_x$. The same stopped identity holds for the restart from every fixed $x\in\adm$. Conditionally on $\F_S$, the times from $S$ to the next rings of the particles infectious at $S$ are independent and exponential with rate $\alpha$, infinite when $\alpha=0$.
\end{theorem}

\begin{proof}
The first statement is \cref{lem:pathwise-restart} at $s=S$. By \cref{lem:future} and \cref{lem:pathwise-restart},
\[
 1=\Pp\bigl((Z_S,w^{(S)})\in\mathsf H\mid\F_S\bigr)=\nu_\alpha\{w:(Z_S,w)\in\mathsf H\}\qquad\text{a.s.},
\]
so $Z_S\in\adm$ almost surely, and conditioning $f(Z_{S+t})=f(\mathsf Z_t(Z_S,w^{(S)}))$ on $\F_S$ gives the stopped identity. For the residual lifetimes, take for every particle the time from $S$ to its first ring strictly after $S$. By \cref{lem:future} these times are independent of $\F_S$ and of each other, with tail $e^{-\alpha u}$, $u\ge0$, across the whole countable population. Restricting them to the $\F_S$-measurable set of particles infectious at $S$, and putting $\infty$ elsewhere, gives the conditional law of the residual lifetimes, also when infinitely many particles are infectious.

Let $x\in\adm$, and consider the restart from $x$ with driving data $w$ of law $\nu_\alpha$, and the completed right-continuous filtration $(\mathcal G_t)$ generated by the increments of $w$ up to time $t$ and its rings in $(0,t]$. For each $n$, the infection times $p_i(C_n)(x,w)$ of the finite restarts are stopping times of $(\mathcal G_t)$, by the contact tests of \cref{sec:population}: whether $p_i(C_n)\le t$ depends only on the driving data on $[0,t]$. Their lower limit $p_i(x,w)=\sup_m\inf_{n\ge m}p_i(C_n)(x,w)$ is a stopping time, since the filtration is right-continuous, and so is the first ring after it, as in the original experiment. Hence $t\mapsto\mathsf Z_t(x,w)$ is adapted to $(\mathcal G_t)$ and has right-continuous paths with left limits, and $\mathsf Z_S(x,w)$ is $\mathcal G_S$-measurable for every finite stopping time $S$. Almost surely $(x,w)\in\mathsf H$, and the cut part of \cref{lem:restart-structure} with the converse in \cref{sec:borel-test} gives the analogue of \cref{lem:pathwise-restart} at every real $s$: $(\mathsf Z_s(x,w),w^{(s)})\in\mathsf H$ and $\mathsf Z_{s+t}(x,w)=\mathsf Z_t(\mathsf Z_s(x,w),w^{(s)})$. Conditioning on $\mathcal G_S$ as above, using the second part of \cref{lem:future}, gives $\mathsf Z_S(x,w)\in\adm$ almost surely and the stopped identity from $x$; at deterministic times it gives $P_s(x,\adm)=1$ for every $s\ge0$. Since $x$ is closed, there are no new infections at time zero, so $P_0(x,\cdot)=\delta_x$. Conditioning at a deterministic time $s$ gives $P_{s+t}f(x)=P_s(P_tf)(x)$ for bounded Borel $f$.

In the original experiment, $Z_0$ already records the root's whole initial contact component as infectious. It is from this closed state that the kernel $P_0$ acts as the identity; the configuration before the closure at time zero, with only the root infectious, is not closed when the root has neighbours.
\end{proof}

\begin{proof}[Proof of \cref{thm:markov}]
Part~(a) was shown at the beginning of this subsection. Part~(b) is \cref{lem:pathwise-restart}, together with the uniqueness in \cref{lem:restart-structure}. Parts~(c) and~(d) are \cref{thm:strong-markov-restart}.
\end{proof}

\subsection{Survival and the infection count}\label{sec:survival-proofs}

\begin{proof}[Proof of \cref{thm:outbreak}(c)]
The infection times are stopping times, and, since there are countably many particles, the event that the sublevel at a rational time $q$ is infinite belongs to $\F_q$. Hence $\{\tau<t\}$ is the union over rational $q<t$ of these events, and $\tau$ is a stopping time by right-continuity. By \cref{thm:outbreak}(a), the cohort $\{i:\sigma_i=\tau\}$ is infinite on $\{\tau<\infty\}$. Fix integers $m,n\ge1$ and let $S=\tau\wedge m$. The set $\{i:\sigma_i=S\}$ is $\F_S$-measurable; on $\{\tau\le m\}$ it is the cohort, and its members are infectious at $S$. By \cref{thm:strong-markov-restart}, conditionally on $\F_S$ they remain infectious through $S+n$ independently, each with probability $e^{-\alpha n}>0$. Hence on $\{\tau\le m\}$ infinitely many of them do so, almost surely. Intersecting over $m$ and $n$: for finite $t\ge\tau$ choose $m\ge\tau$ and $n\ge t-\tau$. The argument includes $\tau=0$. When $\alpha=0$ the whole cohort remains infectious.
\end{proof}

The proof of \cref{cor:survival-all-rates} was given after its statement.

We now define the infection-stopped count of \cref{cor:temporal} directly. It was introduced in~\cite[Section~2.3]{SepehriAfsharSurvival} as a description of survival that does not presuppose an infinite-volume process. Work on the local-finiteness event, and fix $\alpha\in[0,\infty)$.

\begin{definition}[Infection-stopped explorations]\label{def:stopped}
For an integer $m\ge1$, the \emph{exploration with cutoff $m$} produces a finite set $A$ of particles with infection times $e_i$, $i\in A$, as follows. Initially $A=\{0\}$, $e_0=0$ and $t_0=0$. Before each step, and in particular immediately after the initialization, the exploration ends if $A$ has $m$ elements; thus the exploration with cutoff $1$ consists of the root alone. At a step with current set $A$ and current time $t_k$, let $t'$ be the least $t\ge t_k$ at which some particle $j\in A$ that is infectious at $t$, in the sense that $e_j\le t<\rho_j(e_j)$, is in contact with a particle outside $A$. If there is no such time, the exploration ends. Otherwise, let $L_0$ be the set of particles of $A$ infectious at $t'$, and for $\ell\ge1$ let $L_\ell$ be the set of particles outside $A\cup L_1\cup\cdots\cup L_{\ell-1}$ in contact at time $t'$ with a particle of $L_{\ell-1}$. Add the particles of $L_1,L_2,\ldots$ to $A$ one at a time, with infection time $t'$, in this order and in increasing order of labels within each $L_\ell$. The exploration ends as soon as $A$ has $m$ elements, even if the current layer is not exhausted; if instead no particle is left, set $t_{k+1}=t'$ and continue.
\end{definition}

On the local-finiteness event the exploration is well defined. The set $A$ is finite at every step. For $j\in A$ and a particle $i\notin A$, the set of times in $[t_k,\rho_j(e_j))$ at which $j$ and $i$ are in contact is the intersection of a closed set with an interval closed on the left, so if it is nonempty its infimum is attained. The time $t'$ is the infimum of these first contact times over the countably many pairs $(j,i)$; since only finitely many particles are in contact with the finite set $A$ during $[t_k,t_k+n]$, for each $n$, this infimum is a minimum whenever it is finite. The contact graph at time $t'$ is locally finite, so each $L_\ell$ is finite. After a step that adds all of $L_1,L_2,\ldots$, no particle of $A$ infectious at $t'$ is in contact with a particle outside $A$ at time $t'$, so the next time is strictly larger. Particles added at time $t'$ are infectious at $t'$, since $\rho_i(t')>t'$, so the closure at equal times proceeds through them. Each step adds at least one particle, so the exploration ends after at most $m-1$ steps, either because $A$ has $m$ elements or because no infectious particle of $A$ is ever again in contact with a particle outside $A$. The steps are computed from first contact times on intervals with Borel endpoints, next rings, countable minima and finite closures, so by the contact tests of \cref{sec:population} the output is a Borel function of the environment.

The explorations are compatible: the rule consults the cutoff only to decide whether to end, so for $m<m'$ the exploration with cutoff $m'$ adds the same particles, in the same order and with the same infection times, as the exploration with cutoff $m$ until the latter ends. The sets produced are therefore nested, and an infinite closure at equal times reaches every cutoff at the same time $t'$. Let $N_\alpha$ be the number of distinct particles in the union of the sets $A$ produced by the explorations with cutoffs $m\ge1$, a measurable function of the environment. Thus $N_\alpha=\infty$ exactly when every cutoff is reached, and $N_\alpha=k<\infty$ exactly when the explorations with cutoffs larger than $k$ end with $k$ particles and no further contact. The order within a closure at equal times matters only for which particles of a closure are reached first. Any other fixed rule that adds the particles of a closure at time $t'$ one at a time, each in contact at $t'$ with a particle infectious at $t'$ that is already in $A$, gives the same count: the proof below shows that a step that exhausts its closure adds exactly the particles infected at $t'$, and a step that does not exhaust it reaches the cutoff. The partial records at a cutoff may differ between such rules, but the count does not.

\begin{proof}[Proof of \cref{cor:temporal}]
Let $\alpha>0$. Almost surely every clock has rings at arbitrarily late times. If $N<\infty$, each of the finitely many infected particles is eventually removed, so $I_t=\varnothing$ for large $t$. Suppose $N=\infty$ and let $t\ge0$. If every sublevel of $\sigma$ is finite, there are infections after time $t$; a transmission chain to such an infection contains a particle infectious at time $t$, as in the cut part of \cref{lem:restart-structure}, so $I_t\ne\varnothing$. Otherwise $\tau<\infty$, which by \cref{thm:wellposed,thm:subcritical} happens only at high density. If $t<\tau$, a transmission chain to an infection at time $\tau$ contains a particle infectious at time $t$; if $t\ge\tau$, \cref{thm:outbreak}(c) gives $I_t\ne\varnothing$.

We show $N=N_\alpha$. Fix $m$ and consider the exploration with cutoff $m$. We claim that at the beginning of each step, $\{i:\sigma_i<t_k\}\subseteq A\subseteq\{i:\sigma_i\le t_k\}$ and $e=\sigma$ on $A$. This holds initially. Assume it at a step, and let $i\notin A$ with $\sigma_i<\infty$. Follow a transmission chain of $\sigma$ to $(i,\sigma_i)$; let $j$ be its last particle in $A$, and $k_1$ the next particle, reached by a passage at time $u$ during which $j$ is infectious. Then $\sigma_{k_1}\le u\le\sigma_i$, and $\sigma_{k_1}\ge t_k$ since $k_1\notin A$. As $e_j=\sigma_j$ and the clocks are the same, $j$ is infectious at $u$ in the exploration, and $u\ge t_k$. Hence the time $t'$ of the step exists and $t'\le u\le\sigma_i$. This shows that $\sigma_i\ge t'$ for every $i\notin A$. If $\sigma_i=t'$, then $u=t'$, and all later particles of the chain lie outside $A$ and are reached at time $t'$, so they are infected at $t'$ and the remaining steps are contacts at time $t'$; thus $i$ belongs to some $L_\ell$. Conversely, by contact-completeness of $\sigma$ and induction on $\ell$, every particle of $L_\ell$ has $\sigma\le t'$, hence $\sigma=t'$, and is infectious at $t'$. So the particles added at this step have $\sigma=t'$, and if all of $L_1,L_2,\ldots$ are added, the new set is exactly $\{i:\sigma_i\le t'\}$ and contains $\{i:\sigma_i<t'\}$. This proves the claim. If the step finds no time $t'$, the argument shows that there is no $i\notin A$ with $\sigma_i<\infty$.

Consequently each exploration produces a set of particles infected in $\sigma$. If $N_\alpha=\infty$, every cutoff is reached, so $N\ge m$ for every $m$ and $N=\infty$. If $N_\alpha=k<\infty$, the exploration with cutoff $k+1$ ends with no further contact and $k$ particles, and then these are all the particles infected in $\sigma$, so $N=k$.
\end{proof}

\begin{appendix}
\section{Boundary facts and mixed closure}\label{app:limits}

This appendix proves \cref{lem:lower-limits}(ii), together with the facts about paths and clocks used in \cref{sec:backward-rays}. We work on the local-finiteness event. All intersections below, over particles, finite subpopulations and integer horizons, are countable.

\subsection{Clocks at infection times and at boundary contacts}

\emph{A particle's own clock does not ring at its lower limit.} Fix a particle $j$. In each finite subpopulation, the infection time of $j$ does not depend on the clock of $j$: before $j$ is infected its rings have no effect. Hence the vector $(\sigma_j(C_n))_n$, and with it $\lo_j$, is a function of the initial positions, the paths and the other clocks. Conditionally on these, $Q_j$ is still a Poisson process, which charges no fixed time. Therefore
\begin{equation}\label{eq:own-clock}
 \lo_j\notin Q_j\qquad\text{whenever }\lo_j<\infty .
\end{equation}

\emph{Infection times are stopping times.} By the contact tests of \cref{sec:population}, each $\sigma_i(D)$ is a stopping time, and so are the countable infima and suprema $\lo_i$ and $\up_i$, since the filtration is right-continuous.

\emph{Boundary contacts are entered immediately.} If at a finite stopping time two distinct particles are at distance exactly $r$, then by the strong Markov property their relative Brownian motion, a Brownian motion with doubled variance, enters the closed ball of radius $r$ at arbitrarily small later times, because the sphere is regular for the ball~\cite{RevuzYor}. Applying this at $\up_j$ and intersecting over pairs: almost surely, for all $j$ with $\up_j<\infty$ and all $i\ne j$ with $|X_i(\up_j)-X_j(\up_j)|=r$, the particles $i$ and $j$ are in contact at times in $(\up_j,\up_j+\varepsilon)$ for every $\varepsilon>0$.

\emph{Rings do not fall at boundary contacts.} For each pair of distinct particles, the set of positive times at which their distance is exactly $r$ has Lebesgue measure zero, by Fubini's theorem and the Gaussian law of their difference at each fixed time. The paths are independent of each clock, and a Poisson process charges no fixed Lebesgue-null set. Hence almost surely no ring of any particle occurs at a positive time at which any two distinct particles are at distance exactly $r$. In other words, a contact at the time of a positive ring is strictly inside the range.

\subsection{Mixed closure}

We prove \cref{lem:lower-limits}(ii). Suppose $\lo_j=c<\infty$, $\up_j\le t<\rho_j(c)$ and $j\sim_t i$. By local finiteness of $Q_j$ and \eqref{eq:own-clock}, there is an interval $(c-\delta,\rho_j(c))$ without rings of $j$, and $\rho_j(c)>t$. If $\up_j<t$, then for all large $n$ the infection time $\sigma_j(C_n)$ lies in $(c-\delta,t)$, so $j$ is still infectious at time $t$ in $\sigma(C_n)$, and contact-completeness gives $\sigma_i(C_n)\le t$ once $C_n\ni i$; hence $\up_i\le t$. If $\up_j=t$ and $|X_i(t)-X_j(t)|<r$, the contact persists on a neighbourhood of $t$ by continuity, and the same argument gives $\sigma_i(C_n)\le t+\varepsilon$ for every small $\varepsilon>0$ and large $n$. If $\up_j=t$ and the distance is exactly $r$, the contacts at times in $(t,t+\varepsilon)$ from the previous subsection, taken before the next ring of $j$, give the same bound. In all cases $\up_i\le t$.

For the second statement, follow a certifying chain $0=j_0,\ldots,j_k=i$ in $\lo$, with times $t_m$. We show by induction that $\up_{j_m}\le t_m$. The root has infection time zero in every $C_n$. If $\up_{j_{m-1}}\le t_{m-1}\le t_m$, then $j_{m-1}$ is infectious in $\lo$ at time $t_m$, that is $t_m<\rho_{j_{m-1}}(\lo_{j_{m-1}})$, and mixed closure gives $\up_{j_m}\le t_m$. This covers simultaneous steps and steps through particles infected earlier. At the end, $\lo_i\le\up_i\le t_k\le\lo_i$, because the chain reaches $i$ at time $\lo_i$.

\section{The bundle path estimate}\label{app:bundles}

This appendix proves the bound \eqref{eq:bundle-paths} used in \cref{sec:geometry}. We use the notation of \cref{sec:cells,sec:bundle-contacts}. The contacts along a path of bundles are witnessed by particles, and the count is factorial: distinct witnessing roles are filled by distinct particles. The multivariate Mecke formula then computes its expectation exactly, with the vacancy constraints in place, and the upper bound comes from relaxing these constraints afterwards. A vacant star-connected set is anchored at its lexicographically least cell, and the sum below runs over all finite star-connected shapes $D$ containing the origin. Its enclosure is the cube of lattice radius $|D|$ about the anchor, of volume $\delta^d(2|D|+1)^d$. Actual vacant star components are disjoint, but their enclosures may overlap; each covered particle has been assigned to the first covering component in a fixed order. In part~(b) of \cref{thm:geometry} cells refer to positions at time zero, also when contacts are tested on a later window. In part~(a), by stationarity, the left endpoint of the window is time zero.

\emph{Packets and parents.} As in \cref{sec:population}, the packet of a particle records all of its data. Here $\Pi$ is the Poisson process of coloured packets $p=(y,\omega,c)$, where $y$ is the initial position, $\omega$ consists of the Brownian path and the clock, and $c\in\{A,B\}$ is the colour, with intensity
\[
 \mu(dp)=\lambda\,dy\,\nu(d\omega)\,\tfrac12(\delta_A+\delta_B)(dc).
\]
A \emph{parent} is either a hole, given by a shape $D$ and an anchor $z$, or, in part~(a), a bad cell $z$. For a hole, let $A_{D,z}$ be the set of packets starting in its enclosure, and let $V_{D,z}$ be the set of packets of colour $A$ starting in its vacant cells, required in part~(a) to be good. For a bad cell, $A_{\mathrm b,z}$ is the set of packets starting in the cell with a bad path, and $V_{\mathrm b,z}=\varnothing$. In part~(a) a hole bundle contains only good particles, but $A_{D,z}$ places no restriction on the path; this enlargement only increases the count. For a bad cell the restriction to bad paths is kept, as an indicator in the intensity.

\emph{Witnessed paths.} Fix a path of $n\ge1$ edges through parents with prescribed kinds and anchors $z_0,\ldots,z_n$, the first anchor $z_0$ being given. At each endpoint parent choose one packet. At each internal parent choose either one packet serving both incident edges, or two ordered distinct packets, one for the incoming and one for the outgoing edge. Write $\kappa$ for this assignment of witnessing roles, $\mathcal I_\kappa$ for the set of packet slots it uses, and $j(\ell)$ for the parent of slot $\ell$. Distinct slots carry distinct packets, and a shared role is one slot used for two edges. Let $\chi_\kappa(\mathbf p)$ be the product of the $n$ contact indicators on the window, and define the factorial witness count
\begin{equation}\label{eq:witness-count}
 W_\kappa=\sum_{\mathbf p\in\Pi_{\ne}^{\mathcal I_\kappa}}\chi_\kappa(\mathbf p)\prod_{\ell\in\mathcal I_\kappa}\1_{A_{j(\ell)}}(p_\ell)\prod_{j=0}^n\1_{\{\Pi(V_j)=0\}},
\end{equation}
where $\Pi_{\ne}^{\mathcal I_\kappa}$ denotes tuples of distinct points of $\Pi$ indexed by $\mathcal I_\kappa$. Let $W_n(z_0)$ be the sum of $W_\kappa$ over role assignments, parent kinds and anchors $z_1,\ldots,z_n$ with pairwise disjoint vacant regions. Every simple path of actual bundles of $n$ edges starting at a bundle anchored at $z_0$ contributes at least one to $W_n(z_0)$, for each choice of particles witnessing its contacts: those particles lie in the prescribed packet regions, and distinct hole bundles have disjoint vacant cells. The sum also allows a vacant shape to be part of a larger vacant component, and a particle in an overlap of enclosures to be counted for each of them; these relaxations only increase it. Distinctness across slots and the vacancy conditions are still present in \eqref{eq:witness-count}.

\begin{lemma}[Bundle path bound]\label{lem:bundle-bound}
For a fixed deterministic window, let $w$ be as in \cref{sec:bundle-contacts}. For each parent kind $s$, a shape or a bad cell, let $v_s$ be its vacancy probability, $E_s$ its enclosure or cell at anchor zero, and $\mathsf H_s$ its set of allowed paths and clocks. Put
\[
 m_{s,j}=\lambda|E_s|\int_{\mathsf H_s}w^j\,d\nu,\qquad e_{\mathrm{end}}=\sum_sv_sm_{s,1},\qquad b_{\mathrm{int}}=\sum_sv_s\bigl(m_{s,2}+m_{s,1}^2\bigr).
\]
If these coefficients are finite, then
\[
 \Ee W_n(z_0)\le C_*e_{\mathrm{end}}^2(C_*b_{\mathrm{int}})^{n-1},\qquad n\ge1 .
\]
For holes $v_s=q^{|D|}$, with $q$ as in \cref{sec:cells}, and $\mathsf H_s$ is the whole space of paths and clocks. For bad cells $v_s=1$, $|E_s|=\delta^d$ and $\mathsf H_s$ is the set of bad paths, with any clock.
\end{lemma}

\begin{proof}
Fix admissible parent data and a role assignment, and put $V=\bigcup_{j=0}^nV_j$. The multivariate Mecke formula for marked Poisson processes~\cite[Theorem~4.4]{LastPenrose} gives the exact identity
\begin{equation}\label{eq:mecke-exact}
 \Ee W_\kappa=e^{-\mu(V)}\int\1_{\{\mathbf p\text{ pairwise distinct}\}}\,\chi_\kappa(\mathbf p)\prod_{\ell\in\mathcal I_\kappa}\1_{A_{j(\ell)}\cap V^c}(p_\ell)\,\mu(dp_\ell).
\end{equation}
Indeed, once the packets $\mathbf p$ are inserted, the vacancy event requires both that the original Poisson process avoid $V$, which has probability $e^{-\mu(V)}$ independently of the inserted packets, and that every inserted packet avoid $V$. The distinctness indicator has no effect on the integral, since the intensity is diffuse, but it records that distinct original particles are counted. For admissible parent data the vacant regions are disjoint, so $e^{-\mu(V)}=\prod_jv_{s_j}$, each parent being charged once, also when two slots use it.

Up to this point the computation is exact. We now pass to an upper bound. With $\prod_jv_{s_j}$ extracted, drop the avoidance indicators of the inserted packets and the distinctness indicator. By nonnegativity we may then sum over all anchor choices, including those with overlapping vacant regions, each term carrying the product of the individual vacancy probabilities. The colour integrates to one, and each bad slot keeps its restriction to bad paths.

Translate each packet position to the zero-anchored region of its parent and fix all offsets and whole paths. With $z_0$ fixed, the remaining anchors are in bijection with the differences $z_j-z_{j-1}$, and the contact indicator of edge $j$ depends only on its own difference, because translating both anchors by the same vector preserves the contact. This remains true when two edges share an internal packet, whose path is held fixed in both indicators. By \eqref{eq:anchor-contact}, the sum of each contact indicator over its difference is at most $C_*w_{\mathrm{out}}w_{\mathrm{in}}$, uniformly in the centre determined by the offsets and the positions at the start of the window. By Tonelli's theorem, the successive anchor sums give $C_*^n$ times one weight at each endpoint and two incident weights at each internal parent.

Integrating an endpoint packet of kind $s$ gives $m_{s,1}$. A shared internal packet gives $m_{s,2}$, since its path contributes $w^2$; two distinct internal packets give, after the relaxation, $m_{s,1}^2$. Their sum accounts for both role choices. Multiplying by $v_s$ and summing over the kind at each parent gives $e_{\mathrm{end}}$ at each endpoint and $b_{\mathrm{int}}$ at each internal parent. The result is $C_*^ne_{\mathrm{end}}^2b_{\mathrm{int}}^{n-1}$.
\end{proof}

\section{Formal verification}\label{app:labelling}

The accompanying Lean development is available at commit
\href{https://github.com/amirsepehri/brownian-sir-lean/tree/7ed861a18b01c0aa15fb359e45beea3da48807f8}
{\texttt{7ed861a}} (release \texttt{trilogy-verification-v1}).
The
\href{https://github.com/amirsepehri/brownian-sir-lean/blob/7ed861a18b01c0aa15fb359e45beea3da48807f8/BrownianSIR/PaperII.lean}
{Paper II import}
collects the formal development; the repository includes the
source code, fixed toolchain and build instructions.
The recorded axiom dependencies of the indexed declarations
are \texttt{propext}, \texttt{Classical.choice} and
\texttt{Quot.sound}.
Mathematical hypotheses appear in the theorem types rather
than in this list of axioms.

\emph{Principal results.}
Table~\ref{tab:crosswalk-ii} gives the main entry points into
the formal proofs, with links to their declarations.
Some conclusions are obtained by combining formal results
or identifying equivalent mathematical representations.
The
\href{https://github.com/amirsepehri/brownian-sir-lean/blob/7ed861a18b01c0aa15fb359e45beea3da48807f8/verification/index.json}
{statement inventory}
is indexed by the numbering of
\href{https://arxiv.org/abs/2612.10591v1}{arXiv:2612.10591v1},
while Table~\ref{tab:crosswalk-ii} uses the present numbering.

\begin{table}[htbp]
\centering\small
\setlength{\tabcolsep}{4pt}
\renewcommand{\arraystretch}{1.18}
\begin{tabular}{@{}p{0.25\linewidth}p{0.71\linewidth}@{}}
\hline
Result & Principal Lean declarations \\
\hline

Theorem~3.1\newline
Well-posedness &
\href{https://github.com/amirsepehri/brownian-sir-lean/blob/7ed861a18b01c0aa15fb359e45beea3da48807f8/BrownianSIR/PublicationTwoRegimes.lean#L117}
{\texttt{originalModel\_two\_regime\_\allowbreak{}causal\_records}} \\

Theorem~3.2\newline
Contact geometry &
\href{https://github.com/amirsepehri/brownian-sir-lean/blob/7ed861a18b01c0aa15fb359e45beea3da48807f8/BrownianSIR/PublicationRateFreeCausality.lean#L15}
{\texttt{publication\_rate\_free\_\allowbreak{}high\_density\_geometry}}
\newline
\href{https://github.com/amirsepehri/brownian-sir-lean/blob/7ed861a18b01c0aa15fb359e45beea3da48807f8/BrownianSIR/BrownianInitialGiantWindowsEvent.lean#L403}
{\texttt{brownianInitialGiantWindowsEvent\_\allowbreak{}transport\_faithful}} \\

Theorem~3.3(a),(b)\newline
Infinite outbreaks and confinement &
\href{https://github.com/amirsepehri/brownian-sir-lean/blob/7ed861a18b01c0aa15fb359e45beea3da48807f8/BrownianSIR/PublicationD3Native.lean#L10}
{\texttt{publication\_D3\_\allowbreak{}high\_density\_structure}}
\newline
\href{https://github.com/amirsepehri/brownian-sir-lean/blob/7ed861a18b01c0aa15fb359e45beea3da48807f8/BrownianSIR/PotentialContactWindowHalo.lean#L147}
{\texttt{rootedGood\_\allowbreak{}potentialContactWindowBoundary\_finite}} \\

Theorem~3.5\newline
Strong Markov dynamics &
\href{https://github.com/amirsepehri/brownian-sir-lean/blob/7ed861a18b01c0aa15fb359e45beea3da48807f8/BrownianSIR/PublicationD4Native.lean#L92}
{\texttt{originalModel\_two\_regime\_\allowbreak{}intrinsic\_strongMarkov}}
\newline
\href{https://github.com/amirsepehri/brownian-sir-lean/blob/7ed861a18b01c0aa15fb359e45beea3da48807f8/BrownianSIR/PublicationD4FamilyStrongMarkov.lean#L161}
{\texttt{admissible\_family\_strongMarkov}}
\newline
\href{https://github.com/amirsepehri/brownian-sir-lean/blob/7ed861a18b01c0aa15fb359e45beea3da48807f8/BrownianSIR/PublicationD4ResidualLives.lean#L97}
{\texttt{original\_completed\_stopped\_\allowbreak{}live\_residual\_record}} \\

Theorem~3.3(c) and Corollary~3.6\newline
Persistence and survival &
\href{https://github.com/amirsepehri/brownian-sir-lean/blob/7ed861a18b01c0aa15fb359e45beea3da48807f8/BrownianSIR/PublicationTemporalSurvival.lean#L101}
{\texttt{originalModel\_two\_regime\_\allowbreak{}temporal\_survival}} \\

\hline
\end{tabular}
\caption{Entry points to the formal proofs of the principal
results.}
\label{tab:crosswalk-ii}
\end{table}

\emph{Mathematical inputs.}
The formal construction below the percolation threshold uses
an independently proved upper bound on the spread of infection
without removal, rather than the short-window Boolean model
argument based on van den Berg, Meester and White.
The formal development also establishes the required lattice
boundary connectivity and uniqueness of the infinite Gilbert
component when it exists.
Measurability of the restart and the admissible state class
is established without invoking the Brown--Purves theorem.
None of these published results is an external premise of
the formal two-regime well-posedness and strong Markov theorems.

The directed-limit identities in Theorem~3.1(c) follow from
finite-horizon stabilization, and the path regularity in
Theorem~3.5(a) follows coordinatewise.
The positive-probability assertions concerning infinite
outbreaks at time zero and at strictly positive times are
deductions in the written proof.

\emph{Mathematical representation.}
The formal development represents the population by a root
and a countable array of optional slots, with status codes
for absent, susceptible, infectious and removed particles.
Absent slots take no part in contact or degree tests;
removed particles continue to move and remain in the
contact geometry.
Identifying the particles with the occupied slots, or
restricting to configurations in which every slot is occupied,
preserves the contact relations, transmission chains and
finite-population dynamics.

In conditions~(B) and~(C) of \cref{lem:restart-structure},
finiteness of the components outside $K$ is equivalent
to the existence, for each particle outside $K$, of a
finite set containing that particle and closed under
neighbours outside $K$.
The formal and written geometric conditions therefore
agree. Together with finite determination, this identifies
the restart maps in the two representations.

The formal clocks are locally finite integer-valued counting
measures, whose strictly positive atoms give the future
rings. Poisson clocks are almost surely simple, so projecting
the driving law onto the occupied slots gives precisely
$\nu_\alpha$, including the empty clocks when $\alpha=0$.
The admissibility tests agree on these inputs.

The formal filtration additionally observes pre-zero driving
data and the data of unused slots.
The strong Markov identity for the manuscript filtration
$(\F_t)$ follows by conditioning the formal stopped identity
on the smaller stopping-time $\sigma$-field, since the state
at the stopping time and its transition kernel are measurable
with respect to that field.
\end{appendix}

\section*{Statement on AI use}

AI-assisted tools were used in the development of mathematical
arguments, preparation of the manuscript, and formalization
in Lean. The accompanying formal verification is described
in Appendix~C. The authors take full responsibility for
the mathematical arguments, accuracy, and final text.

\section*{Statements and Declarations}
\emph{Funding.} The authors received no funding for this work.

\emph{Competing interests.} The authors have no competing interests to declare.

\emph{Data availability.} No datasets were generated or analysed in this work. The Lean sources are available in the public repository identified in Appendix~C.


\begin{thebibliography}{99}
\bibitem{BrownPurves1973}
L.~D. Brown and R.~Purves (1973). \href{https://doi.org/10.1214/aos/1176342510}{Measurable selections of extrema}. \emph{Ann. Statist.} \textbf{1}, 902--912.
\bibitem{DauvergneSly}
D.~Dauvergne and A.~Sly (2026). \href{https://doi.org/10.1002/cpa.70054}{The SIR model in a moving population: propagation of infection and herd immunity}. \emph{Comm. Pure Appl. Math.} \textbf{79}, 2375--2429.
\bibitem{DuminilCopinRaoufiTassion2020}
H.~Duminil-Copin, A.~Raoufi and V.~Tassion (2020). \href{https://doi.org/10.5802/ahl.43}{Subcritical phase of $d$-dimensional Poisson--Boolean percolation and its vacant set}. \emph{Ann. Henri Lebesgue} \textbf{3}, 677--700.
\bibitem{DurreUniqueness}
M.~D\"urre (2006). \href{https://doi.org/10.1214/ECP.v11-1229}{Uniqueness of multi-dimensional infinite volume self-organized critical forest-fire models}. \emph{Electron. Commun. Probab.} \textbf{11}, 304--315.
\bibitem{FerrariFernandezGarcia}
P.~A. Ferrari, R.~Fern\'andez and N.~L. Garcia (2002). \href{https://doi.org/10.1016/S0304-4149(02)00180-1}{Perfect simulation for interacting point processes, loss networks and Ising models}. \emph{Stochastic Process. Appl.} \textbf{102}, 63--88.
\bibitem{Gouere2008}
J.-B. Gou\'er\'e (2008). \href{https://doi.org/10.1214/07-AOP352}{Subcritical regimes in the Poisson Boolean model of continuum percolation}. \emph{Ann. Probab.} \textbf{36}, 1209--1220.
\bibitem{GrimmettPercolation}
G.~Grimmett (1999). \href{https://doi.org/10.1007/978-3-662-03981-6}{\emph{Percolation}}, 2nd ed. Springer.
\bibitem{GrimmettLi}
G.~R. Grimmett and Z.~Li (2022). \href{https://doi.org/10.1214/22-EJP804}{Brownian snails with removal: epidemics in diffusing populations}. \emph{Electron. J. Probab.} \textbf{27}, paper 78.
\bibitem{HartarskyLichev}
I.~Hartarsky and L.~Lichev (2023). \href{https://doi.org/10.1214/23-ECP551}{Brownian snails with removal die out in one dimension}. \emph{Electron. Commun. Probab.} \textbf{28}, paper 45.
\bibitem{KestenSidoravicius}
H.~Kesten and V.~Sidoravicius (2005). \href{https://doi.org/10.1214/009117905000000413}{The spread of a rumor or infection in a moving population}. \emph{Ann. Probab.} \textbf{33}, 2402--2462.
\bibitem{LastPenrose}
G.~Last and M.~Penrose (2017). \href{https://doi.org/10.1017/9781316104477}{\emph{Lectures on the Poisson Process}}. Cambridge University Press.
\bibitem{LastPenroseZuyev2017}
G.~Last, M.~D. Penrose and S.~Zuyev (2017). \href{https://doi.org/10.1214/16-AAP1241}{On the capacity functional of the infinite cluster of a Boolean model}. \emph{Ann. Appl. Probab.} \textbf{27}, 1678--1701.
\bibitem{LastPenroseZuyev2024}
G.~Last, M.~D. Penrose and S.~Zuyev (2024). \href{https://doi.org/10.1214/23-AAP2043}{Correction: On the capacity functional of the infinite cluster of a Boolean model}. \emph{Ann. Appl. Probab.} \textbf{34}, 3370--3374.
\bibitem{LPZv3}
G.~Last, M.~D. Penrose and S.~Zuyev (2024). \href{https://arxiv.org/abs/1601.04945v3}{On the capacity functional of the infinite cluster of a Boolean model}. Corrected author version, arXiv:1601.04945v3.
\bibitem{MeesterRoy}
R.~Meester and R.~Roy (1996). \href{https://doi.org/10.1017/CBO9780511895357}{\emph{Continuum Percolation}}. Cambridge University Press.
\bibitem{Penrose2007Measures}
M.~D. Penrose (2007). \href{https://doi.org/10.1214/EJP.v12-429}{Gaussian limits for random geometric measures}. \emph{Electron. J. Probab.} \textbf{12}, 989--1035.
\bibitem{PenroseSystems}
M.~D. Penrose (2008). \href{https://doi.org/10.1214/07-PS112}{Existence and spatial limit theorems for lattice and continuum particle systems}. \emph{Probab. Surv.} \textbf{5}, 1--36.
\bibitem{RathSwartTerpai}
B.~R\'ath, J.~M. Swart and T.~Terpai (2021). \href{https://doi.org/10.1214/21-AOP1507}{Frozen percolation on the binary tree is nonendogenous}. \emph{Ann. Probab.} \textbf{49}, 2272--2316.
\bibitem{RevuzYor}
D.~Revuz and M.~Yor (1999). \href{https://doi.org/10.1007/978-3-662-06400-9}{\emph{Continuous Martingales and Brownian Motion}}, 3rd ed. Springer.
\bibitem{SepehriAfsharSurvival}
A.~Sepehri and M.~Afshar (2026). \href{https://arxiv.org/abs/2612.10581v1}{Survival, propagation, and herd immunity in Brownian SIR epidemics}. Preprint, arXiv:2612.10581v1. Cited by the numbering of version~1.
\bibitem{SwartIPS}
J.~M. Swart (2026). \href{https://doi.org/10.1017/9781009843485}{\emph{A Course in Interacting Particle Systems}}. Cambridge University Press.
\bibitem{Timar}
\'A.~Tim\'ar (2013). \href{https://doi.org/10.1090/S0002-9939-2012-11333-4}{Boundary-connectivity via graph theory}. \emph{Proc. Amer. Math. Soc.} \textbf{141}, 475--480.
\bibitem{DynamicBoolean}
J.~van den Berg, R.~Meester and D.~G. White (1997). \href{https://doi.org/10.1016/S0304-4149(97)00044-6}{Dynamic Boolean models}. \emph{Stochastic Process. Appl.} \textbf{69}, 247--257.
\end{thebibliography}
\end{document}